\documentclass[11pt]{article}
\usepackage[a4paper,top=25mm,bottom=25mm,left=28mm,right=28mm]{geometry}
\usepackage{amsmath,amssymb,amsthm,mathtools,booktabs,tabularx,array,tikz,microtype}
\usepackage{xcolor}
\usepackage{float,needspace}
\usepackage[hidelinks]{hyperref}
\hypersetup{pdftitle={Sharp Thresholds for Global Boundedness in the Dieckerhoff–Zehnder Equation},pdfauthor={Sixian Lai},pdfsubject={Manuscript for the Journal of Differential Equations},pdfkeywords={Duffing equation, global boundedness, escaping orbits, regularity thresholds, invariant curves, twist theorem}}
\newtheorem{theorem}{Theorem}
\newtheorem{prop}{Proposition}[section]
\newtheorem{lemma}[prop]{Lemma}
\theoremstyle{definition}\newtheorem*{definition}{Definition}
\theoremstyle{remark}\newtheorem*{remark}{Remark}
\newcommand{\T}{\mathbb T}\newcommand{\R}{\mathbb R}
\newcommand{\Z}{\mathbb Z}\newcommand{\e}{\mathrm e}
\newcommand{\norm}[1]{\left\lVert#1\right\rVert}
\newcommand{\dd}{\,\mathrm d}
\newcommand{\lip}{C^{0,1}}
\newcommand{\ph}{\varphi}
\newcommand{\eps}{\varepsilon}
\newcommand{\Var}{\operatorname{Var}}
\definecolor{inkblue}{HTML}{204D67}
\definecolor{ochre}{HTML}{A05027}

\tikzset{proofbox/.style={draw=inkblue!70,rounded corners=1pt,align=center,inner sep=4pt,font=\footnotesize},proofedge/.style={->,>=stealth,draw=inkblue!85}}

\numberwithin{figure}{section}
\hypersetup{bookmarksdepth=2}
\allowdisplaybreaks[2]
\title{\bfseries Sharp Thresholds for Global Boundedness\\ in the Dieckerhoff--Zehnder Equation}
\author{Sixian Lai\\[3pt]
  \small Nanjing University\\
  \small Gulou Campus, 22 Hankou Road, Gulou District\\
  \small Nanjing, Jiangsu 210093, China\\
  \small \href{mailto:laisixian@foxmail.com}{\texttt{laisixian@foxmail.com}}}
\date{}
\begin{document}
\maketitle
\vspace{-1.75\baselineskip}
\begin{abstract}
We prove that every solution of the Duffing equation
\[
 \ddot{x}+x^{2n+1}+\sum_{i=0}^{d}p_i(t)x^i=0,
 \qquad p_i\in C^0(\mathbb{R}/\mathbb{Z}),
\]
is globally bounded whenever \(d\le d_n:=1+\lfloor n/2\rfloor\).
At the very next degree, we construct a coefficient \(p\) for which the equation
\[
 \ddot{x}+x^{2n+1}+p(t)x^{d_n+1}=0,
 \qquad p\in C^0(\mathbb{R}/\mathbb{Z}),
\]
admits escaping solutions. More generally, for each degree \(i\ge2\) we identify the regularity classes that guarantee boundedness and those that contain a coefficient with an escaping solution. This classification covers the \(L^p\) scale for low-degree coefficients and the Hölder scale \(C^\gamma\) for higher-degree coefficients, including all endpoint cases.
\end{abstract}
{\small\noindent\textbf{Keywords.} Duffing equation, global boundedness, escaping orbits, regularity thresholds, invariant curves, twist theorem.\par}
\setlength{\abovedisplayskip}{9pt plus 2pt minus 4pt}
\setlength{\belowdisplayskip}{9pt plus 2pt minus 4pt}

\section{Introduction and main results}
Consider the polynomial oscillator
\begin{equation}\label{eq:duff}
  \ddot x+x^{2n+1}+\sum_{i=0}^{2n}p_i(t)x^i=0,\qquad
  p_i(t+1)=p_i(t),\qquad n\in\mathbb N,\quad n\ge1 .
\end{equation}
All coefficients are real-valued functions on \(\T=\R/\Z\). Let \(E(t)=E(x(t),\dot x(t))\), where
\[
 E(x,y)=\tfrac12 y^2+\tfrac1{2n+2}x^{2n+2}.
\]
A solution is \emph{globally bounded} if it exists on \(\R\) and \(\sup_{t\in\R}E(t)<\infty\). It is \emph{escaping} if it exists on \(\R\) and \(E(t)\to\infty\) as \(t\to+\infty\). The time-one map is the Poincar\'e map from \(t=0\) to \(t=1\). With integrable time coefficients we use Carath\'eodory solutions.

In 1966, Littlewood gave an example of a periodically forced superlinear oscillator with an unbounded solution \cite{littlewood-example}. In 1968 he asked under what conditions on \(g\) and the periodic forcing \(p\) every solution of \(\ddot x+g(x)=p(t)\) remains bounded \cite[Problem~29]{littlewood-problems}. In 1976, Morris found invariant curves enclosing every initial point for the forced cubic oscillator \cite{morris}. In 1987, Dieckerhoff and Zehnder extended this approach to \eqref{eq:duff} with smooth coefficients \cite{dz}. In 1992, Liu proved boundedness for every \(n\ge1\) when the perturbation is \(p_1(t)x+p_0(t)\) with both coefficients continuous and periodic \cite{liu}. Yuan \cite{yuan-tori} and, independently, Wang and You \cite{wy} showed that all solutions of the full polynomial equation are bounded if \(p_i\in C^2\) for \(n+1\le i\le 2n\) and \(p_i\in C^1\) for \(0\le i\le n\).\footnote{With the same assumptions for \(i\ge2\), Theorem~\ref{th:bound} below also gives boundedness for continuous \(p_0,p_1\).} In 2000, Yuan allowed coefficients of bounded variation through degree \(n\), assuming also that \(p_i'\) is Lipschitz for \(n\le i\le2n\) \cite[Theorem~1]{yuan}.

In 1997, Levi and You constructed a polynomial oscillator with a piecewise constant periodic coefficient and two types of global unbounded motion \cite[Corollaries~2 and~5]{levi-you}. One solution returns to a fixed disk between excursions to arbitrarily high energy. Another satisfies \(E(t)\to\infty\) as \(t\to+\infty\). In 2000, Wang constructed a solution that blows up in finite time for a single continuous coefficient of degree \(n+2\le i\le2n\) \cite{wang-unbounded}. Lai subsequently determined the sharp Hölder threshold for finite-time blow-up in the single-term equation \cite[Theorems~1 and~2]{lai}. For \(i\le n+1\), continuity ensures global existence. For \(i\ge n+2\), every solution exists for all time if \(p_i\in C^{\lambda_i}\), where \(\lambda_i=(i-n-1)/n\). For each \(0<\gamma<\lambda_i\), some \(p_i\in C^\gamma\) gives finite-time blow-up.

We ask when a solution that exists for all time can escape. For continuous coefficients, we find the first degree at which this can happen. More generally, we determine in each degree which Lebesgue or Hölder classes guarantee boundedness for every solution and which admit a coefficient with an escaping solution. This settles the longstanding regularity question for the Dieckerhoff--Zehnder equation in these two scales, including their endpoints.

\subsection{Boundedness and escape by degree}
\begin{theorem}[Sharp degree threshold for continuous coefficients]\label{th:degree}
Let \(n\ge1\) and \(d_n=1+\lfloor n/2\rfloor\). For \(0\le d\le d_n\), assume in \eqref{eq:duff} that \(p_0,\ldots,p_d\in C^0(\T)\) and \(p_i=0\) for \(i>d\). Then every solution is globally bounded. At degree \(d_n+1\) there exists a coefficient \(p_{d_n+1}\in C^0(\T)\) such that, with all other coefficients zero, \eqref{eq:duff} has an escaping solution.
\end{theorem}

Theorem~\ref{th:degree} assumes that the coefficients are continuous. We now ask how much regularity is needed in each degree to guarantee boundedness.

Put \(\beta_i=(i-1)/n-1/2\). For \(2\le i\le 1+n/2\), write
\[
 q_i=\frac{2}{1-2\beta_i}=\frac{n}{n+1-i}.
\]
We write \(L^{\sigma,\infty}\) for weak \(L^\sigma\), defined by
\(\sup_{\lambda>0}\lambda\,|\{t:|p(t)|>\lambda\}|^{1/\sigma}<\infty\). We use \(C^\gamma=C^{0,\gamma}\) for \(0<\gamma<1\), \(\lip\) for Lipschitz functions, and \(C^{1,\alpha}\) for functions with first derivative in \(C^\alpha\). For \(1<\beta<2\) we also write \(C^\beta=C^{1,\beta-1}\).
\begin{theorem}[Boundedness]\label{th:bound}
Assume that the coefficient in each degree \(0\le i\le2n\) satisfies the corresponding condition below.
\begin{enumerate}\setlength{\itemsep}{1pt}
\item For \(i=0,1\), assume \(p_i\in L^1(\T)\).
\item For \(2\le i\le1+n/2\), assume \(p_i\in L^{q_i}(\T)\).
\item If \(1+n/2<i<1+3n/2\), assume \(p_i\in C^{\gamma_i}\) for some \(\beta_i<\gamma_i<1\).
\item If \(i=1+3n/2\), assume \(p_i\in\lip\).
\item If \(i>1+3n/2\), assume \(p_i\in C^{1,\alpha_i}\) for some \(\beta_i-1<\alpha_i<1\).
\end{enumerate}
Then every solution of \eqref{eq:duff} is globally bounded. In particular, within the scale of continuous coefficients \(C^0\) suffices throughout \(0\le i\le 1+n/2\). The equality degrees \(1+n/2\) and \(1+3n/2\) occur only for even \(n\).
\end{theorem}

The next theorem shows that, for each \(i\ge2\), these thresholds are sharp in the corresponding Lebesgue or H\"older scale.

\begin{theorem}[Escaping trajectories]\label{th:escape}
For each degree \(i\) listed below, there is a real 1-periodic coefficient \(p_i\) in the indicated class with the following property. On every sufficiently large energy oval, some initial point gives an escaping solution of
\[
 \ddot x+x^{2n+1}+p_i(t)x^i=0
\]
with \(E(t)\asymp t^{2+2/n}\) as \(t\to+\infty\).
\begin{enumerate}\setlength{\itemsep}{1pt}
\item For \(2\le i\le1+n/2\), one may take \(p_i\in L^{q_i,\infty}\setminus L^{q_i}\). Given \(1\le s<q_i\) and \(\varepsilon>0\), one may choose the coefficient with \(\|p_i\|_s<\varepsilon\).

\item For \(1+n/2<i<1+3n/2\), one may take \(p_i\in C^{\beta_i}\).
\item For \(i=1+3n/2\), one may take a single \(p_i\) belonging to \(C^\gamma\) for every \(0<\gamma<1\).
\item For \(1+3n/2<i\le2n\), one may take \(p_i\in C^{1,\beta_i-1}\).
\end{enumerate}
\end{theorem}

\begin{figure}[H]
\centering
\begin{tikzpicture}[x=.353cm,y=1.52cm,font=\footnotesize]
\draw[->] (0,-.10)--(33.4,-.10) node[right] {\(i\)};
\draw[->] (-.5,-.10)--(-.5,2.32) node[above right,inner sep=2pt] {time regularity exponent};
\foreach \v in {0,1,2}{\draw (-.7,\v)--(-.5,\v) node[left=3pt]{\v};}
\foreach \v in {0,9,16,17,25,32}{\draw (\v,-.10)--(\v,-.17);}
\foreach \v in {0,9,17,25,32}{\node[below] at (\v,-.18){\v};}
\draw[black!80,densely dashed,thick] (0,1)--(16,1) (17,2)--(32,2);
\draw[ochre,dash dot,thick] (0,0)--(17,0)--(32,.9375);
\draw[inkblue,very thick] (0,0)--(9,0)--(32,1.4375);
\foreach \v in {0,...,9}{\fill[inkblue] (\v,0) circle[radius=1.55pt];}
\foreach \v in {10,...,32}{\pgfmathsetmacro{\s}{(\v-1)/16-.5}\draw[inkblue,fill=white](\v,\s) circle[radius=1.55pt];}
\fill[inkblue] (25,1) circle[radius=1.85pt];
\draw[inkblue,very thick] (1.0,2.13)--(3.2,2.13) node[right,black] {boundedness threshold};
\draw[ochre,dash dot,thick] (1.0,1.82)--(3.2,1.82) node[right,black] {global continuation};
\draw[black!80,densely dashed,thick] (1.0,1.51)--(3.2,1.51) node[right,black] {Wang--You, Yuan};
\end{tikzpicture}
\caption{Time regularity for \(n=16\), by degree \(i\). On the boundedness curve a filled dot includes equality and an open dot admits escape at equality. At \(i=25\) equality means Lipschitz. The dots at height zero also allow \(L^1\) for \(i=0,1\) and \(L^{16/(17-i)}\) for \(2\le i\le9\). The other curves show Lai's sharp threshold for global existence with a single continuous coefficient \cite[Theorems~1 and~2]{lai} and the boundedness assumptions used by Wang and You \cite{wy} and by Yuan \cite{yuan-tori}.}\label{fig:degree}
\end{figure}
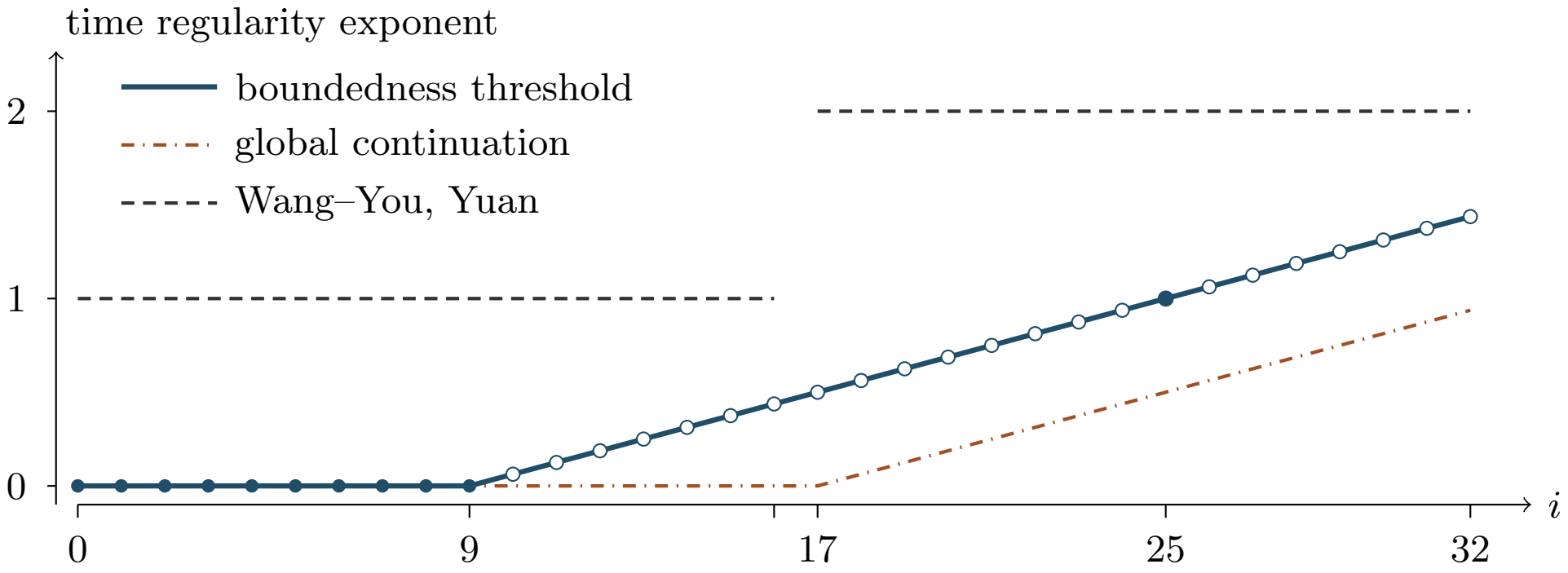

Theorem~\ref{th:escape} gives continuous coefficients that admit escape. How common is boundedness in the space of all continuous coefficient vectors?
\begin{theorem}[Continuous coefficient vectors]\label{th:generic}
In the product uniform topology on \(X=C(\T;\R)^{2n+1}\), there is a dense \(G_\delta\) set of coefficient vectors for which every solution of \eqref{eq:duff} is globally bounded.
\end{theorem}

\begin{proof}[Deduction of Theorem~\ref{th:degree} from Theorems~\ref{th:bound} and~\ref{th:escape}]
Every continuous function on \(\T\) belongs to \(L^q\) for \(1\le q<\infty\). Thus the coefficients through degree \(d_n\) satisfy Theorem~\ref{th:bound} when all higher terms vanish. For escape, take \(i=d_n+1\). Then
\[
 0<\beta_i=\frac{1+\lfloor n/2\rfloor}{n}-\frac12\le\frac12 .
\]
Theorem~\ref{th:escape} gives an escaping solution with a single coefficient in \(C^{\beta_i}(\T)\subset C^0(\T)\).
\end{proof}

\begin{remark}
For the examples in Theorem~\ref{th:escape}, every Jordan curve enclosing the origin and meeting a sufficiently high energy level contains an escaping initial point (Appendix~\ref{app:curves}).

At \(i=n+1\), boundedness holds above exponent \(1/2\), while some coefficients in \(C^{1/2}\) admit escape. Within this critical class, local \(C^2\) regularity on an open set of full measure suffices for boundedness. Proposition~\ref{p:critical-smooth} gives the same conclusion at every positive noninteger threshold.
\end{remark}

\subsection{A common Fourier scale for boundedness}
To state the common-scale criterion, we separate the low and high time frequencies of each coefficient. Put \(r_i=(i-1)/n\). Fix a smooth even real cutoff \(\chi_0\) equal to one on \([-1/2,1/2]\) and supported in \([-1,1]\). At scale \(R\) write \(Q_{i,R}\) for the smooth part of \(p_i\) and \(e_{i,R}\) for its tail. Thus
\[
 Q_{i,R}=S_Rp_i=\sum_{m\in\Z}\chi_0(2m/R)\widehat p_i(m)\e^{2\pi imt},
 \qquad e_{i,R}=p_i-Q_{i,R}.
\]
The smooth parts enter \(A(R)\), and the Fourier tails enter \(B_0(R)\):
\begin{align}
 A(R)&=\sum_{i=2}^n R^{r_i-1}\norm{Q_{i,R}}_\infty+
        \sum_{i=n+1}^{2n}R^{r_i-2}\norm{Q'_{i,R}}_\infty,\label{eq:A}\\
 B_0(R)&=\sum_{i=2}^{2n}R^{\beta_i}\norm{e_{i,R}}_2.\label{eq:B}
\end{align}
All norms of time functions are on \(\T\).

Theorem~\ref{th:four} is the criterion proved in Section~\ref{sec:pos}. The continuous low-degree terms in Theorem~\ref{th:degree} satisfy it directly: for \(2\le i\le d_n\), \(r_i\le1/2\), \(\|Q_{i,R}\|_\infty\le C\|p_i\|_\infty\), and \(R^{\beta_i}\|e_{i,R}\|_2\le\|e_{i,R}\|_2\to0\). When \(q_i<2\), Proposition~\ref{p:lp-positive} truncates \(p_i\) according to its size and includes the resulting estimates in the choice of the common annulus. Theorem~\ref{th:generic} follows by Baire category. The frequency estimate also identifies the exponents in Theorem~\ref{th:escape}, whose escaping solutions are constructed in Section~\ref{sec:neg}.
\begin{theorem}[Common Fourier scales]\label{th:four}
Assume \(p_0,p_1\in L^1\) and \(p_i\in L^2\) for \(2\le i\le2n\). If \(A(R_j)+B_0(R_j)\to0\) along a single sequence \(R_j\to\infty\), every solution of \eqref{eq:duff} exists on \(\R\) and is bounded in the phase plane.
\end{theorem}

\begin{remark}
The time frequencies of \(Q_{i,R}\) lie in \(|m|\le R/2\), away from resonance with the oscillator on the candidate annuli. In the frozen coordinates, integration by parts bounds the radial displacement from the smooth terms in terms of \(A(R)\). The remainder \(e_{i,R}\) contains the frequencies that can resonate. When \(B_0(R)\) is small on the same scale, averaging gives one annulus on which the combined contribution of these remainders is small.
\end{remark}

\begin{remark}
The quantity \(B_0(R)\) measures the whole Fourier tail of each coefficient, with a weight depending on its degree. A finer estimate could treat the frequencies near resonance separately and use oscillation to control the far tail. This could weaken the Fourier condition for individual coefficients, while the regularity thresholds in Theorem~\ref{th:bound} are already sharp by Theorem~\ref{th:escape} for \(i\ge2\).
\end{remark}

\subsection{Why the threshold gains half a derivative}\label{s:improve}
The unperturbed oscillator rotates faster on higher energy ovals. To enclose every initial point, we need invariant curves only along a sequence of ovals tending to infinity. This freedom lets us average the radial displacement over incoming frequencies \(R\le v\le2R\).

A perturbation of degree \(i\) enters the radial equation with a factor of order \(R^{r_i}\). Its oscillatory time integral gains a factor \(R^{-1/2}\) in root mean square over \(v\). Thus the contribution of its Fourier tail to the averaged estimate is bounded by a constant times
\[
 R^{r_i}\,R^{-1/2}\|e_{i,R}\|_2=R^{\beta_i}\|e_{i,R}\|_2.
\]
This is the extra half-order of decay in \eqref{eq:B}. Section~\ref{s:strategy} derives it first for the free orbit. For the transformed equations we integrate the squared estimate in time, include the value at \(t=1\), and select one frequency annulus for all degrees (Proposition~\ref{p:band}). For continuous coefficients, this half-order gain is sharp among uniform power bounds, as the example in Section~\ref{s:strategy} and its Fourier asymptotics in Appendix~\ref{app:cusp} show.

For the escaping examples, we choose the coefficient so that on each high annulus one initial angle gives a large enough frequency gain to reach the next annulus and another gives a loss. An arc covering a full turn contains both angles, so its image crosses a higher annulus. Points of higher frequency turn faster, and this shear makes the part of the image in the higher annulus cover a full turn again. As in the nested-interval argument of Levi and You \cite[Section~2.2]{levi-you}, iteration selects a single initial point whose orbit reaches every successive annulus (Section~\ref{s:iterate}).

\subsection{Action, frequency, and a single Fourier response}\label{s:action}
On an energy oval of level \(E>0\), the rescaling \(x=E^{1/(2n+2)}X_0,\ y=E^{1/2}Y_0\) reduces the oval to the unit-energy curve. Its enclosed area therefore scales as \(I=c_* E^{(n+2)/(2n+2)}\), where \(c_*\) is the area at unit energy. Use \(I\) as the action and take the conjugate angle \(\theta\) modulo one full turn. The energy as a function of action and the frequency (turns per unit time) are
\[
 H_0(I)=d I^{(2n+2)/(n+2)},\qquad \mu=H_0'(I)=c_n E^{n/(2n+2)},
 \qquad d=c_*^{-(2n+2)/(n+2)},
\]
where \(c_n=(2n+2)/((n+2)c_*)\).
The displacement has the form \(x=I^{1/(n+2)}X(\theta)\), where \(X\) is a smooth 1-periodic function. Integrating the perturbation in \eqref{eq:duff} with respect to \(x\) gives the Hamiltonian
\[
 H(I,\theta,t)=H_0(I)+\sum_{i=0}^{2n}p_i(t)I^{(i+1)/(n+2)}g_i(\theta),
 \qquad g_i=X^{i+1}/(i+1).
\]
To use frequency as the radial coordinate, invert \(\mu=H_0'(I)\) to obtain \(I(\mu)=\kappa\mu^{(n+2)/n}\) with \(\kappa>0\). In these variables the Hamiltonian is
\[
 \mathcal H(\mu,\theta,t)=H_0(I(\mu))+
 \sum_{i=0}^{2n}p_i(t)\kappa^{(i+1)/(n+2)}\mu^{(i+1)/n}g_i(\theta),
\]
and Hamilton's equations become
\[
 \dot\mu=-a(\mu)\mathcal H_\theta,\qquad
 \dot\theta=a(\mu)\mathcal H_\mu,\qquad
 a(\mu)=1/I'(\mu)=\frac{n}{(n+2)\kappa}\mu^{-2/n}.
\]
The area form is \(a(\mu)^{-1}\dd\mu\wedge\dd\theta\). A single perturbation of degree \(i\) has power \(\mu^{(i+1)/n}\) in \(\mathcal H\). Multiplying by \(a(\mu)\) gives its radial power \(\mu^{(i-1)/n}\); differentiating the Hamiltonian in \(\mu\) for the angular equation lowers the power by one. For a single perturbation we drop the subscript from \(r_i\) and write
\begin{equation}\label{eq:single}
 \dot\mu=\mu^r p(t)f(\theta),\qquad
 \dot\theta=\mu+\mu^{r-1}p(t)g(\theta),\qquad r=(i-1)/n .
\end{equation}
Here \(p=p_i\), \(g\) is a constant multiple of \(g_i\), and \(f\) is a nonzero multiple of \(g_i'\), so \(\int_\T f=0\). On a free orbit of frequency \(v\) and initial angle \(u\), the \(k\)-th angular harmonic of the reference radial primitive is
\[
 f_k\,\e^{2\pi iku} v^r\int_0^t p(s)\e^{2\pi ikvs}\dd s.
\]
The next two sections use this integral to construct invariant curves (Section~\ref{sec:pos}) and to select escaping initial angles (Section~\ref{sec:neg}).

\section{Selected annuli and boundedness}\label{sec:pos}
We prove the common-scale criterion of Theorem~\ref{th:four} by finding invariant curves at arbitrarily high frequencies. Section~\ref{s:strategy} explains the half-order gain on a free orbit. Sections~\ref{s:scale} and~\ref{s:canonical} fix the Fourier cutoff and construct action-angle coordinates for the oscillator with the smooth higher-degree coefficients held fixed. In Section~\ref{s:band} we control the reference displacement in \(L^2(0,1)\) and at \(t=1\). Averaging these bounds over the possible centers gives one annulus for all degrees. Section~\ref{s:map} uses the time-one map on this annulus and Ortega's twist theorem to prove Theorem~\ref{th:four}, then proves the two propositions used in that argument. Section~\ref{s:endp} deduces the regularity conditions in each degree, including the two integer endpoints (Theorem~\ref{th:bound}). Section~\ref{s:category} proves boundedness on a dense \(G_\delta\) set of continuous coefficient vectors (Theorem~\ref{th:generic}).

\subsection{Idea of the proof of boundedness}\label{s:strategy}
Consider first a single low-degree term with \(p_i\in L^2\). On the free orbit \(\theta=u+vt\), Plancherel applied to \(p_i\mathbf1_{[0,t]}\) gives, for \(k\ne0\),
\[
 \left(\frac1R\int_R^{2R}\left|\int_0^t p_i(s)\e^{2\pi ikvs}\dd s\right|^2\dd v\right)^{1/2}
 \le (|k|R)^{-1/2}\|p_i\|_2 .
\]
The radial factor is of order \(R^{(i-1)/n}\), so the bound \(R^{(i-1)/n-1/2}\|p_i\|_2\) tends to zero for every \(2\le i<1+n/2\). For a coefficient in \(L^{q_i}\) with \(2\le i<1+n/2\), we use this estimate on the set \(|p_i|\le R^{1/q_i}\) and integrate the force directly on its complement. Proposition~\ref{p:lp-positive} gives both estimates on the common annulus.

At and above \(i=1+n/2\), the power \(R^{(i-1)/n-1/2}\) in the averaged estimate no longer tends to zero. We therefore split \(p_i=Q_{i,R}+e_{i,R}\). The same estimate applied to the Fourier tail gives its contribution to \(B_0(R)\). At the endpoint \(i=1+n/2\), this contribution is simply \(\|e_{i,R}\|_2\to0\).

For \(i\le n\), we integrate the smooth part \(Q_{i,R}\) by parts in time. For \(i\ge n+1\), a bounded smooth coefficient can already change the angular speed by order one, since \(R^{(i-1)/n-1}\) no longer decays. We therefore freeze the higher coefficients at the values \(Q_{i,R}(t)\) and pass to the action-angle variables of the frozen oscillator. The frozen Hamiltonian then depends only on the action. Write \(\Omega_R(v,t)\) for its angular speed. Restoring the time dependence of \(Q_{i,R}\) contributes the terms containing \(Q'_{i,R}\) to \eqref{eq:K}.

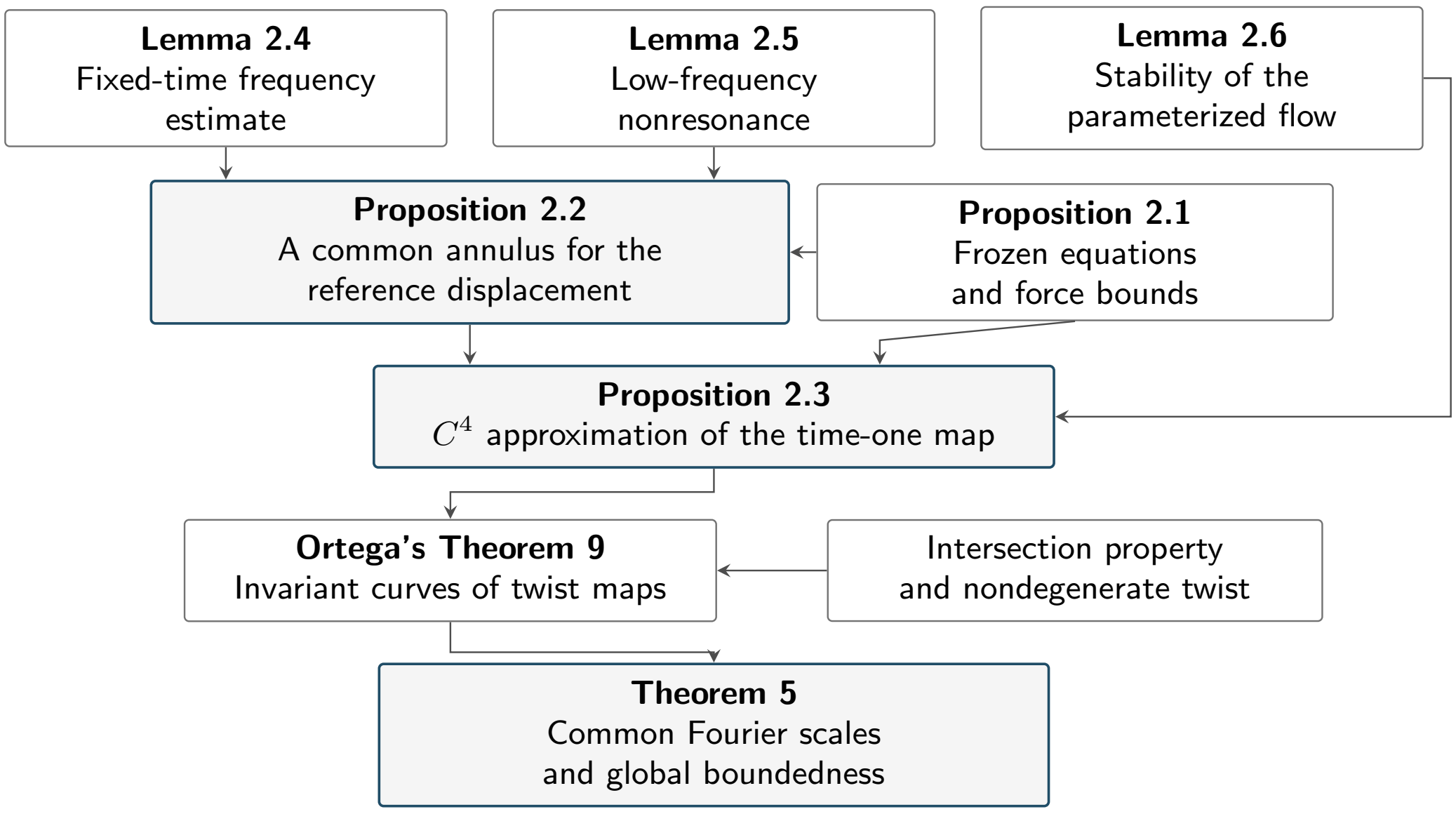
\begin{figure}[H]\centering
\begin{tikzpicture}[x=1bp,y=-1bp,font=\sffamily\fontsize{9}{10.7}\selectfont,align=center]
\draw[draw=black!55,line width=.45bp] (121.23,3.42)--(5.68,3.42).. controls (5.02,3.42) and (4.48,3.96) .. (4.48,4.62)--(4.48,38.63).. controls (4.48,39.29) and (5.02,39.83) .. (5.68,39.83)--(121.23,39.83).. controls (121.89,39.83) and (122.43,39.29) .. (122.43,38.63)--(122.43,4.62).. controls (122.43,3.96) and (121.89,3.42) .. (121.23,3.42);
\draw[draw=black!55,line width=.45bp] (251.63,3.42)--(136.07,3.42).. controls (135.41,3.42) and (134.88,3.96) .. (134.88,4.62)--(134.88,38.63).. controls (134.88,39.29) and (135.41,39.83) .. (136.07,39.83)--(251.63,39.83).. controls (252.29,39.83) and (252.82,39.29) .. (252.82,38.63)--(252.82,4.62).. controls (252.82,3.96) and (252.29,3.42) .. (251.63,3.42);
\draw[draw=black!55,line width=.45bp] (382.02,2.60)--(266.47,2.60).. controls (265.81,2.60) and (265.27,3.14) .. (265.27,3.80)--(265.27,39.45).. controls (265.27,40.11) and (265.81,40.65) .. (266.47,40.65)--(382.02,40.65).. controls (382.68,40.65) and (383.22,40.11) .. (383.22,39.45)--(383.22,3.80).. controls (383.22,3.14) and (382.68,2.60) .. (382.02,2.60);
\filldraw[draw=inkblue,line width=.68bp,fill=black!4] (212.65,49.09)--(44.65,49.09).. controls (43.99,49.09) and (43.46,49.63) .. (43.46,50.29)--(43.46,85.94).. controls (43.46,86.60) and (43.99,87.14) .. (44.65,87.14)--(212.65,87.14).. controls (213.31,87.14) and (213.85,86.60) .. (213.85,85.94)--(213.85,50.29).. controls (213.85,49.63) and (213.31,49.09) .. (212.65,49.09)--cycle;
\draw[draw=black!55,line width=.45bp] (358.04,49.91)--(222.64,49.91).. controls (221.98,49.91) and (221.45,50.45) .. (221.45,51.11)--(221.45,85.12).. controls (221.45,85.78) and (221.98,86.32) .. (222.64,86.32)--(358.04,86.32).. controls (358.70,86.32) and (359.24,85.78) .. (359.24,85.12)--(359.24,51.11).. controls (359.24,50.45) and (358.70,49.91) .. (358.04,49.91);
\filldraw[draw=inkblue,line width=.68bp,fill=black!4] (283.52,98.51)--(104.18,98.51).. controls (103.52,98.51) and (102.99,99.04) .. (102.99,99.70)--(102.99,124.40).. controls (102.99,125.06) and (103.52,125.60) .. (104.18,125.60)--(283.52,125.60).. controls (284.18,125.60) and (284.71,125.06) .. (284.71,124.40)--(284.71,99.70).. controls (284.71,99.04) and (284.18,98.51) .. (283.52,98.51)--cycle;
\draw[draw=black!55,line width=.45bp] (193.26,139.61)--(53.61,139.61).. controls (52.95,139.61) and (52.41,140.15) .. (52.41,140.81)--(52.41,165.50).. controls (52.41,166.16) and (52.95,166.70) .. (53.61,166.70)--(193.26,166.70).. controls (193.92,166.70) and (194.46,166.16) .. (194.46,165.50)--(194.46,140.81).. controls (194.46,140.15) and (193.92,139.61) .. (193.26,139.61);
\draw[draw=black!55,line width=.45bp] (355.21,139.65)--(225.48,139.65).. controls (224.82,139.65) and (224.28,140.19) .. (224.28,140.85)--(224.28,165.46).. controls (224.28,166.12) and (224.82,166.65) .. (225.48,166.65)--(355.21,166.65).. controls (355.87,166.65) and (356.40,166.12) .. (356.40,165.46)--(356.40,140.85).. controls (356.40,140.19) and (355.87,139.65) .. (355.21,139.65);
\filldraw[draw=inkblue,line width=.68bp,fill=black!4] (282.10,178.11)--(105.60,178.11).. controls (104.94,178.11) and (104.40,178.65) .. (104.40,179.31)--(104.40,214.88).. controls (104.40,215.54) and (104.94,216.07) .. (105.60,216.07)--(282.10,216.07).. controls (282.76,216.07) and (283.30,215.54) .. (283.30,214.88)--(283.30,179.31).. controls (283.30,178.65) and (282.76,178.11) .. (282.10,178.11)--cycle;
\draw[draw=black!70,line width=.45bp] (63.45,40.07)--(63.45,46.45);
\fill[black!70] (63.45,48.72)--(65.26,45.10)--(63.45,46.45)--(61.64,45.10)--cycle;
\draw[draw=black!70,line width=.45bp] (193.85,40.07)--(193.85,46.45);
\fill[black!70] (193.85,48.72)--(195.66,45.10)--(193.85,46.45)--(192.04,45.10)--cycle;
\draw[draw=black!70,line width=.45bp] (221.21,68.11)--(216.48,68.11);
\fill[black!70] (214.22,68.11)--(217.84,69.92)--(216.48,68.11)--(217.84,66.30)--cycle;
\draw[draw=black!70,line width=.45bp] (128.65,87.51)--(128.65,95.87);
\fill[black!70] (128.65,98.13)--(130.46,94.51)--(128.65,95.87)--(126.84,94.51)--cycle;
\draw[draw=black!70,line width=.45bp] (290.34,86.56)--(238.18,91.64)--(238.18,95.87);
\fill[black!70] (238.18,98.13)--(239.99,94.51)--(238.18,95.87)--(236.37,94.51)--cycle;
\draw[draw=black!70,line width=.45bp] (383.46,21.62)--(390.75,21.62)--(390.75,112.05)--(287.35,112.05);
\fill[black!70] (285.09,112.05)--(288.70,113.86)--(287.35,112.05)--(288.70,110.24)--cycle;
\draw[draw=black!70,line width=.45bp] (193.85,125.97)--(193.85,132.18)--(123.44,132.18)--(123.44,137.11);
\fill[black!70] (123.44,139.37)--(125.24,135.75)--(123.44,137.11)--(121.63,135.75)--cycle;
\draw[draw=black!70,line width=.45bp] (224.04,153.15)--(196.96,153.15);
\fill[black!70] (194.70,153.15)--(198.31,154.96)--(196.96,153.15)--(198.31,151.34)--cycle;
\draw[draw=black!70,line width=.45bp] (123.44,166.94)--(123.44,174.98)--(193.85,174.98)--(193.85,175.48);
\fill[black!70] (193.85,177.74)--(195.66,174.12)--(193.85,175.48)--(192.04,174.12)--cycle;
\node[inner sep=0pt] at (63.45,21.60) {\textbf{Lemma~\ref{l:fixed}}\\Fixed-time frequency\\estimate};
\node[inner sep=0pt] at (193.85,21.60) {\textbf{Lemma~\ref{l:low}}\\Low-frequency\\nonresonance};
\node[inner sep=0pt] at (324.24,21.60) {\textbf{Lemma~\ref{lem:odeflow}}\\Stability of the\\parameterized flow};
\node[inner sep=0pt] at (128.65,68.10) {\textbf{Proposition~\ref{p:band}}\\A common annulus for the\\reference displacement};
\node[inner sep=0pt] at (290.34,68.10) {\textbf{Proposition~\ref{p:frozen}}\\Frozen equations\\and force bounds};
\node[inner sep=0pt] at (193.85,112.10) {\textbf{Proposition~\ref{p:period}}\\\(C^4\) approximation of the time-one map};
\node[inner sep=0pt] at (123.44,153.10) {\textbf{Ortega's Theorem 9}\\Invariant curves of twist maps};
\node[inner sep=0pt] at (290.34,153.10) {Intersection property\\and nondegenerate twist};
\node[inner sep=0pt] at (193.85,197.20) {\textbf{Theorem~\ref{th:four}}\\Common Fourier scales\\and global boundedness};
\end{tikzpicture}
\caption{Proof of the common-scale criterion. We integrate the fixed-time estimate in time, add the terminal bound, and average over centers to select one annulus. The frozen force bounds and the stability estimate transfer the displacement estimates to the time-one map.}\label{fig:band-choice}
\end{figure}

Since \(\partial_v\Omega_R=1+o(1)\), the oscillatory phase still yields the half-derivative gain. We integrate the squared estimate in time and add its value at \(t=1\). Averaging over centers then gives a single band common to all terms. The bound at \(t=1\) controls the outgoing frequency, while the time integral controls the error in approximating the perturbed orbit by the reference orbit. Figure~\ref{fig:band-choice} shows how the two propositions yield Theorem~\ref{th:four}.

The factor \(R^{-1/2}\) is sharp as a uniform algebraic gain for continuous coefficients. For a smooth cutoff equal to one near \(0^+\) and supported away from \(1\), put
\[
 p(t)=\chi(t)t^a\cos(t^{-b}),\qquad
 s=\tfrac12+\frac{a+1/2}{b+1},\qquad a,b>0 .
\]
Set \(p(0)=0\) and extend \(p\) periodically. This coefficient is continuous on \(\T\) and smooth except at \(t=0\). As \(t\downarrow0\), its oscillations become faster and their amplitude tends to zero. When \(s<1\), the modulus of its full-period Fourier transform is asymptotic to \(C_{a,b}\xi^{-s}\), with \(C_{a,b}>0\). Fixing \(a\) and increasing \(b\) brings \(s\) as close to \(1/2\) as desired (Appendix~\ref{app:cusp}). For \(n=16,\ i=15,\ a=1/32,\ b=1/2\), the Fourier factor has order \(v^{-41/48}\) at each fixed nonzero harmonic. Its radial multiplier \(v^{7/8}\) leaves a response of order \(v^{1/48}\). Sections~\ref{s:iterate} and~\ref{s:cusp-return} construct an escaping orbit for this coefficient. At the critical exponent \(3/8\), Sections~\ref{s:pulses} and~\ref{s:kick} use a geometric sequence of oscillatory functions with quadratic phase.

\subsection{Truncation at a fixed scale}\label{s:scale}
We work on \(R/2<\mu<3R\) so that a trajectory starting near \([R,2R]\) has room to move for one period. The smoothing scale \(R\) stays fixed as \(\mu\) varies. On this domain \(|x|\lesssim R^{1/n}\) and \(E\asymp R^{(2n+2)/n}\), so \(|x|^{i+1}/E\lesssim R^{r_i-2}\). The total size of the smooth higher terms relative to the free Hamiltonian is therefore bounded by a constant times
\[
 \eta_R=\sum_{i=n+1}^{2n}R^{r_i-2}\norm{Q_{i,R}}_\infty.
\]
For a periodic \(q\), \(\norm q_\infty\le|\widehat q(0)|+\norm{q'}_1\). Since \(r_i\le 2-1/n\), we obtain \(\eta_R\le C R^{-1/n}\sum_{i=n+1}^{2n}\|p_i\|_1+A(R)=o(1)\). This is the small parameter of the frozen Hamiltonian. Terms \(p_0,p_1\) enter later: their radial exponents are \(-1/n\) and \(0\), respectively.

\subsection{The periodic canonical change of variables}\label{s:canonical}
Fix \(\xi=(\xi_{n+1},\ldots,\xi_{2n})\) and keep only the smooth higher terms. The resulting autonomous Hamiltonian is
\[
 H^h(I,\theta,\xi)=H_0(I)+\sum_{i=n+1}^{2n}\xi_i I^{(i+1)/(n+2)}g_i(\theta).
\]
On a high-energy oval write \(I=L(E,\theta,\xi)\). Its mean \(J=\int_\T L(E,\theta,\xi)\dd\theta\) is the enclosed area, so we can take \(J\) as the new action. Inverting this relation gives the energy \(h(J,\xi)\). To construct the angle conjugate to the new action, take the zero-mean periodic solution of
\[
 W_\theta=L(h(J,\xi),\theta,\xi)-J.
\]
Then \(J\theta+W\) is a generating function, and \(I=J+W_\theta\), \(\ph=\theta+W_J\). Put \(\xi_i=Q_{i,R}(t)\) and again write \(\mu=H_0'(J)\). The exact new Hamiltonian \(K\) has the terms
\begin{equation}\label{eq:K}
 h(J,\xi)+\sum_{i\le n}p_i D_i+\sum_{i>n}e_{i,R}D_i+
                   \sum_{i>n}Q'_{i,R}W_{\xi_i}.
\end{equation}
Here \(D_i=x^{i+1}/(i+1)\), and the last three terms are evaluated in the inverse coordinates. Set
\begin{equation}\label{eq:time-envelope}
 \ell_R(t)=\sum_{i=0}^n R^{r_i-1}|p_i(t)|
 +\sum_{i=n+1}^{2n}\big(R^{r_i-1}|e_{i,R}(t)|+R^{r_i-2}|Q'_{i,R}(t)|\big).
\end{equation}

\begin{definition}[Spatial \(C^j\) norm]
Let \(D\) be a domain in phase coordinates \((z,\theta)\). For an integer \(j\ge0\) and fixed \(t\), put
\[
 \|U(\cdot,\cdot,t)\|_{C^j(D)}
 =\max_{a+b\le j}\ \sup_{(z,\theta)\in D}
   |\partial_z^a\partial_\theta^b U(z,\theta,t)|.
\]
A subscript such as \(C^j_{\rho,\ph}\) specifies the coordinates in which the derivatives are taken.
\end{definition}

The estimates below are uniform along the sequence of scales in Theorem~\ref{th:four}.
\begin{prop}[Frozen equations, in the form used below]\label{p:frozen}
In the periodic canonical coordinates \((J,\ph)\), use \(\mu=H'_0(J)\) for the frequency of the unperturbed Hamiltonian \(H_0\). The frozen equations on \(R/2<\mu<3R\) are
\[
 \dot\mu=F_R(\mu,\ph,t),\qquad \dot\ph=\Omega_R(\mu,t)+G_R(\mu,\ph,t).
\]
Here \(\Omega_R\asymp R\) and \(\partial_\mu\Omega_R=1+o(1)\). For all \(a,b\ge0\), uniformly on the shell and almost everywhere in \(t\),
\[
 |\partial_\mu^a(\Omega_R-\mu)|\le C_a\eta_R R^{1-a},\qquad
 R^{-1}|\partial_\mu^a\partial_\ph^b F_R|+
 |\partial_\mu^a\partial_\ph^b G_R|\le C_{a,b}R^{-a}\ell_R(t).
\]
After the scalar time coefficient and its radial power have been factored out of each force term, its amplitude \(B\), written in \((\rho,\ph)=(\mu/R,\ph)\), satisfies
\[
 \sup_t\|B(t)\|_{C^m_{\rho,\ph}}\le C_m,\qquad
 \int_0^1\|\partial_t B(t)\|_{C^m_{\rho,\ph}}\dd t\le C_m A(R)
 \quad(m\ge0).
\]
The same bounds hold for \(\Omega_R/R\).
\end{prop}
\begin{proof}
Construct the transformation on \(R/3<\mu<4R\). Scale \(I=R^{(n+2)/n}v\) and \(E=R^{(2n+2)/n}z\). The implicit equation for \(v\) differs from the free one by smooth terms with parameters \(\xi_i R^{r_i-2}\). On a compact enlargement of the shell the derivative in \(v\) is bounded away from zero. The implicit function theorem, applied also to the mean action and the angle map, gives uniform bounds for the scaled spatial derivatives of the transformation and its inverse. Both are time periodic. The scaled action changes by \(O(\eta_R)\), so both coordinate descriptions cover \(R/2\le\mu\le3R\) for large \(R\). Write \(\zeta_i=R^{r_i-2}Q_{i,R}(t)\). In the scaled variables the generating correction has the form \(R^{(n+2)/n}\widetilde W(\rho,\theta,\zeta)\). Hence \(W_{\xi_i}=R^{(i+1-n)/n}\widetilde W_{\zeta_i}\), whereas \(D_i\) has scale \(R^{(i+1)/n}\). The radial equation multiplies their angular derivatives by a factor of order \(R^{-2/n}\). This gives the powers \(R^{r_i-1}\) and \(R^{r_i}\), respectively. The angular equation has one additional frequency derivative and gains \(R^{-1}\).

Each remaining amplitude is a smooth function \(B(\rho,\ph,\zeta)\) on a fixed compact set, including after the inverse angle change. Since \(\partial_\mu=R^{-1}\partial_\rho\), for all \(a,b\ge0\)
\[
 \partial_t\partial_\rho^a\partial_\ph^b B
 =\sum_{i>n} R^{r_i-2}Q'_{i,R}(t)\,
       \partial_{\zeta_i}\partial_\rho^a\partial_\ph^b B .
\]
The right-hand side has integral norm at most \(C_{a,b}A(R)\). Multiplying the spatial bounds by the scalar coefficients gives the asserted estimates for \(F_R,G_R\). Finally \(\Omega_R/R=\rho\) at \(\zeta=0\). The mean-value formula in \(\zeta\), also after \(a\) derivatives in \(\rho\), gives the factor \(\eta_R\) in the first estimate.
\end{proof}

\subsection{A common annulus for the reference displacement}\label{s:band}
Fix a scale \(R\) and use the frequency and angle of Proposition~\ref{p:frozen}. For a fixed initial frequency \(\mu_0\) and a reference initial angle \(\beta\in\T\), put
\begin{equation}\label{eq:reference-displacement}
\begin{aligned}
 \Phi(\mu_0,t)&=\int_0^t\Omega_R(\mu_0,s)\dd s,\\
 \Delta_{\rm ref}(\mu_0,\beta,t)&=\int_0^t F_R(\mu_0,\beta+\Phi(\mu_0,s),s)\dd s.
\end{aligned}
\end{equation}
Thus \(\Delta_{\rm ref}\) measures the accumulated radial force along an orbit whose frequency is held at \(\mu_0\). We reserve \(\ph_0\) for the initial angle of the actual solution. For \(M\in[R,2R]\) write
\[
 D_M(d)=\{(\mu_0,\beta): |\mu_0-M|<d,\ \beta\in\T\},\qquad
 \mathcal N_M(t)=\|\Delta_{\rm ref}(\cdot,\cdot,t)\|_{C^6(D_M(8))}.
\]

\begin{prop}[A common annulus for the reference displacement]\label{p:band}
Assume \(p_0,p_1\in L^1(\T)\) and \(p_i\in L^2(\T)\) for \(2\le i\le2n\). Suppose \(A(R)=o(1)\) and \(B_0(R)=O(1)\) along a sequence \(R\to\infty\), where \(A\) and \(B_0\) are given by \eqref{eq:A} and \eqref{eq:B}. For each sufficiently large \(R\) in this sequence there is \(M\in[R,2R]\) such that
\begin{equation}\label{eq:l2H}
 \left(\mathcal N_M(1)^2+\int_0^1\mathcal N_M(t)^2\dd t\right)^{1/2}
 \le C\{A(R)(1+A(R))+B_0(R)\}+o(1).
\end{equation}
On the same annulus \(\|\mathcal N_M\|_\infty=o(R)\). In particular, if \(B_0(R)\to0\), then \(\mathcal N_M(1)+\|\mathcal N_M\|_2=o(1)\).
\end{prop}

\subsection{The time-one map and invariant curves}\label{s:map}
\begin{prop}[\(C^4\) approximation of the time-one map]\label{p:period}
Consider \(\dot\mu=F_R(\mu,\ph,t)\), \(\dot\ph=\Omega_R(\mu,t)+G_R(\mu,\ph,t)\) on \(R/2<\mu<3R\), where the angle \(\ph\) is taken modulo one. Assume the coefficients have the spatial derivatives used below, continuous in space and locally bounded by integrable functions of time for each fixed \(R\). Suppose that on the wide annulus
\begin{align}
 |\partial_\mu^j\Omega_R|&\le C_j R^{1-j} &&(1\le j\le6),\label{eq:omega-derivatives}\\
 |\partial_\mu^a\partial_\ph^b G_R|+|\partial_\mu^{a+1}\partial_\ph^b F_R|&\le C_{a,b}R^{-a}\ell_R(t) &&(a,b\ge0,\ a+b\le5),\label{eq:envelope}
\end{align}
for some nonnegative \(\ell_R\), with constants independent of \(R\). Let \(M\in[R,2R]\) be such that, along the chosen sequence,
\[
 \mathcal N_M(1)+\|\mathcal N_M\|_2=o(1),\qquad R^{-1}\|\mathcal N_M\|_\infty=o(1),\qquad
 \int_0^1(1+\mathcal N_M(t))\ell_R(t)\dd t=o(1).
\]
Then solutions starting in \(D_M(2)\) exist up to time one and satisfy \(\mu(t)-\mu_0=o(R)\) uniformly on \([0,1]\). The lifted time-one map is
\begin{equation}\label{eq:map}
 \begin{aligned}
 \mu(1)&=\mu_0+f_R(\mu_0,\ph_0),\\
 \ph(1)&=\ph_0+\alpha_R(\mu_0)+g_R(\mu_0,\ph_0),\qquad
 \alpha_R(\mu_0)=\Phi(\mu_0,1),
 \end{aligned}
\end{equation}
where \(\|f_R\|_{C^4(D_M(2))}+\|g_R\|_{C^4(D_M(2))}=o(1)\).
\end{prop}

\begin{proof}[Proof of Theorem~\ref{th:four} from the two propositions]
Take \(M\) from Proposition~\ref{p:band}. Proposition~\ref{p:frozen} gives \eqref{eq:omega-derivatives} and \eqref{eq:envelope} with \(\ell_R\) from \eqref{eq:time-envelope}.
Write \(\ell_R=\ell_{R,01}+\ell_{R,2}\), separating the terms of degrees zero and one. Then \(\ell_{R,01}\le CR^{-1}(|p_0|+|p_1|)\), whereas
\[
 \|\ell_{R,2}\|_2\le C\sum_{i=2}^n R^{(i-1)/n-1}\|p_i\|_2+CR^{-1/2}B_0(R)+CA(R)=o(1).
\]
Consequently \(\|\ell_R\|_1=o(1)\) and
\begin{equation}\label{eq:hl}
 \int_0^1\mathcal N_M\ell_R\dd t\le\|\mathcal N_M\|_2\|\ell_{R,2}\|_2+
 C\frac{\|\mathcal N_M\|_\infty}{R}(\|p_0\|_1+\|p_1\|_1)=o(1).
\end{equation}
Proposition~\ref{p:period} gives \eqref{eq:map} on this annulus.

For the twist theorem put \(y=\mu_0-M\). In radians the rotation is \(\omega_M+a_M(y)\), where \(\omega_M=2\pi\alpha_R(M)\) and \(a_M(y)=2\pi[\alpha_R(M+y)-\alpha_R(M)]\). By Proposition~\ref{p:frozen}, \(\|a_M\|_{C^4([-2,2])}\le C\) and \(a_M'=2\pi(1+o(1))\). The time-one map also has the intersection property. Along a material closed curve in \((J,\ph)\), Hamilton's equations give
\[
 \frac{\mathrm d}{\mathrm dt}\oint J\,\mathrm d\ph
   =\oint \mathrm d(JK_J-K)=0
\]
for almost every \(t\). Disjoint essential curves would enclose positive area between them, contradicting equality of their action integrals when one is the image of the other. Disjoint compact curves have positive separation, so an essential Jordan curve disjoint from its image would have a smooth approximation with the same property. Conjugacy transfers the intersection property to frequency coordinates. Apply Ortega's theorem \cite[Appendix, Theorem 9]{ortega} on \(-1\le y\le1\), with its constant rotation \(\omega_M\) and twist parameter one. The interval has length two, and the radial and angular errors tend to zero in \(C^4\) by \eqref{eq:map}. This gives an invariant essential curve on every sufficiently large selected annulus.

During one period its frequency stays at \(M+o(R)\), and the curve returns to itself at time one. The scaled coordinate bounds of Proposition~\ref{p:frozen} imply that these moving curves enclose every fixed compact subset of the original phase plane for all sufficiently large \(R\), uniformly in time. Uniqueness keeps each orbit inside such a periodic boundary. Continuation on compact sets gives boundedness for all positive and negative times.
\end{proof}

\subsubsection{Frequency estimates and proof of Proposition~\ref{p:band}}
\begin{lemma}[Fixed-time frequency estimate]\label{l:fixed}
Assume \eqref{eq:omega-derivatives} and \(\partial_\mu\Omega_R\ge1/2\). Let \(\rho\in C_c^\infty((1/2,3))\) equal one on a neighborhood of \([1,2]\). For \(k\in\Z\setminus\{0\}\) let \(b_k(\mu_0,s)\) satisfy \(|\partial_{\mu_0}^j b_k|\le C_jR^{-j}\) for \(0\le j\le2\). For \(a\in L^2(0,1)\) set
\[
 T_{k,t}a(\mu_0)=\rho(\mu_0/R)\int_0^t a(s)b_k(\mu_0,s)\e^{2\pi i k\Phi(\mu_0,s)}\dd s.
\]
Uniformly for \(0\le t\le1\),
\begin{equation}\label{eq:fixed-frequency}
 \|T_{k,t}a\|_{L^2_{\mu_0}}^2\le C|k|^{-1}\int_0^t|a(s)|^2\dd s.
\end{equation}
\end{lemma}
\begin{proof}
For \(\Phi(\mu_0,s)=\mu_0 s\) and \(b_k=1\), the integral is the Fourier transform of \(a\mathbf1_{[0,t]}\) at \(-k\mu_0\), and the estimate follows from Plancherel. For the frozen phase, expand the square on the left of \eqref{eq:fixed-frequency}. The kernel in \(s,s'\in[0,t]\) is
\[
 K(s,s')=\int B(\mu_0)\e^{i\Psi(\mu_0)}\dd\mu_0,\qquad
 \Psi=2\pi k(\Phi(\mu_0,s)-\Phi(\mu_0,s')),
\]
where \(B=\rho^2 b_k(\mu_0,s)\overline{b_k(\mu_0,s')}\) satisfies \(|B^{(j)}|\le C_jR^{-j}\) for \(j\le2\). Writing \(d=|s-s'|\), integration of \(\partial_{\mu_0}\Omega_R\) between \(s'\) and \(s\) gives \(|\Psi'|\ge\pi|k|d\). The next two derivatives are \(O(|k|d/R)\) and \(O(|k|d/R^2)\). The support of \(B\) has length \(O(R)\), so \(|K|\le CR\). For \(d>0\), integrate twice by parts in \(\mu_0\). With \(D=\Psi'\) the resulting amplitude, up to sign, is
\[
 \frac{B''}{D^2}-\frac{3B'D'}{D^3}-\frac{BD''}{D^3}
       +\frac{3B(D')^2}{D^4}=O(R^{-2}(|k|d)^{-2}).
\]
It follows that \(|K(s,s')|\le CR(1+|k|Rd)^{-2}\). Integrating the absolute value of the kernel in either variable gives \(O(|k|^{-1})\). Schur's test applied to the expanded square proves \eqref{eq:fixed-frequency}.
\end{proof}

\begin{lemma}[Low-frequency nonresonance]\label{l:low}
Let \(b\) be a trigonometric polynomial supported on time frequencies \(|m|\le cR\), and let \(\omega,w\) be absolutely continuous on \([0,1]\), with \(c_*R\le\omega\le C_*R\) and \(0<c<c_*\). Write \(\phi_\omega(s)=\int_0^s\omega(\tau)\dd\tau\). For \(k\ne0\) and \(0\le t\le1\),
\[
 \left|\int_0^t w(s)b(s)\e^{2\pi ik\phi_\omega(s)}\dd s\right|
 \le\frac{C\|b\|_\infty}{|k|R}\big[\|w\|_\infty(1+\Var(\omega/R))+\Var(w)\big].
\]
\end{lemma}
\begin{proof}
At a fixed value of \(\omega\), define \(U_k\) by applying the multiplier \((2\pi i(m+k\omega))^{-1}\) to \(b\). Since \(|m+k\omega|\gtrsim |k|R\) on its support,
\[
 (\partial_s+2\pi ik\omega)U_k=b,\qquad
 \|U_k\|_\infty+R\|\partial_\omega U_k\|_\infty\le C(|k|R)^{-1}\|b\|_\infty.
\]
For the norm bound, put \(c_1=(c+c_*)/2\) and insert a smooth cutoff equal to one on \(|m|\le cR\) and supported in \(|m|\le c_1R\). On this larger support \(|m+k\omega|\ge(c_*-c_1)|k|R\). After extracting \((|k|R)^{-1}\), the multiplier has the form \(\sigma(m/R)\), with uniformly bounded derivatives through order two and fixed compact support. Its inverse Fourier transform is bounded by \(C(1+|x|)^{-2}\); the periodized kernel has uniformly bounded \(L^1\) norm. Differentiation in \(\omega\) gives another factor \(O(R^{-1})\) with the same normalized kernel bounds.

Along \(\omega(s)\) one has
\[
 \frac{\mathrm d}{\mathrm ds}\left(\e^{2\pi ik\phi_\omega(s)}U_k(s,\omega(s))\right)
 =\e^{2\pi ik\phi_\omega(s)}\big(b(s)+\partial_\omega U_k(s,\omega(s))\dot\omega(s)\big).
\]
Integration by parts against \(w\) bounds the endpoint terms by \(2\|w\|_\infty\|U_k\|_\infty\). The remaining terms are bounded by \(\Var(w)\|U_k\|_\infty\) and \(\|w\|_\infty\|\partial_\omega U_k\|_\infty\Var(\omega)\), respectively.
\end{proof}

\begin{proof}[Proof of Proposition~\ref{p:band}]
Each radial force is an angular derivative times a factor depending only on the action, so its angular expansion has no constant mode. First consider all terms with coefficients \(e_{i,R}\), whose radial factors are of order \(R^{(i-1)/n}\). Apply Lemma~\ref{l:fixed} to each nonzero angular mode, integrate the resulting inequality over \(0\le t\le1\), and add its value at \(t=1\). The right-hand time integral is proportional to
\[
 \int_0^1\!\int_0^t |a(s)|^2\dd s\dd t+\int_0^1 |a(s)|^2\dd s=\int_0^1(2-s)|a(s)|^2\dd s.
\]
Thus both estimates use the measure \(\dd\nu=\dd t+\delta_1\).

On \(I_M=[M-9,M+9]\), the one-dimensional Sobolev inequality gives
\(\sup_{|\mu_0-M|<8}|w|^2\le C\int_{I_M}(|w|^2+|w'|^2)\dd\mu_0\).
To bound the \(C^6\) norm, the Sobolev estimate uses one additional derivative in \(\mu_0\). The total derivative order can therefore reach seven. To apply Lemma~\ref{l:fixed}, let \(b_k\) be the \(k\)-th angular Fourier coefficient of a normalized amplitude in Proposition~\ref{p:frozen}. Integration by parts in the angle gives, for every \(L\) and \(0\le j\le9\),
\[
 R^j|\partial_{\mu_0}^j b_k|\le C_{j,L}(1+|k|)^{-L}.
\]
After removing \(\e^{2\pi i k(\beta+\Phi)}\) from the differentiated integrand, its amplitude is \((2\pi ik)^b P_a\) for \(a\) frequency and \(b\) angle derivatives, where
\[
 P_0=b_k,\qquad P_{a+1}=\partial_{\mu_0}P_a+2\pi ik(\partial_{\mu_0}\Phi)P_a.
\]
Induction gives
\[
 R^j|\partial_{\mu_0}^j P_a|\le C_{a,j,L}(1+|k|)^{a-L}
 \qquad(a+j\le9).
\]
Indeed, the first term of the recursion uses the estimate with \(j+1\) and gains \(R^{-1}\). For the product use Leibniz's rule and
\(R^h|\partial_{\mu_0}^{h+1}\Phi|\le C_h\), by Proposition~\ref{p:frozen}. Thus for \(a+b\le7\), the two scaled frequency derivatives needed in Lemma~\ref{l:fixed} are bounded by \(C(1+|k|)^{-3}\) on taking \(L=10\), as is the amplitude itself. The resulting estimates sum uniformly in the reference angle.

Let \(\mathcal N_M^{\rm tail}(t)\) be the sum over \(2\le i\le2n\) of the \(C^6(D_M(8))\) norms of the individual tail primitives at time \(t\). This quantity bounds each term and each of its spatial derivatives through order six. For each fixed frequency, the set of centers \(M\) for which \(I_M\) contains that frequency has length at most \(18\). The triangle inequality in \(L^2(\dd M\,\dd\nu)\) therefore gives
\begin{equation}\label{eq:average-centers}
 \left(\frac1R\int_R^{2R}\!\int_{[0,1]}(\mathcal N_M^{\rm tail}(t))^2\dd\nu(t)\dd M\right)^{1/2}
 \le\frac C{\sqrt R}\sum_{i=2}^{2n}R^{(i-1)/n}\|e_{i,R}\|_2=CB_0(R).
\end{equation}
By \eqref{eq:average-centers} some \(M\in[R,2R]\) satisfies \(\|\mathcal N_M^{\rm tail}\|_{L^2(\dd\nu)}\le CB_0(R)\). The sum defining \(\mathcal N_M^{\rm tail}\) already includes every degree and the band norm includes every derivative through order six, so we use this single \(M\) throughout.

The smooth terms admit uniform estimates on every candidate band. For \(|\mu_0-M|\le9\) and \(R\le M\le2R\), Proposition~\ref{p:frozen} gives \(\omega=\Omega_R(\mu_0,\cdot)=\mu_0+o(R)\ge3R/4\) for large \(R\). Thus Lemma~\ref{l:low} applies with \(c=1/2\) and \(c_*=3/4\). On the auxiliary support \(|m|\le5R/8\), its denominator satisfies \(|m+k\omega|\ge |k|R/8\). By the frozen construction, the normalized angular amplitudes and \(\omega/R\) have time variation \(O(A(R))\); the same bounds hold after a fixed number of scaled spatial derivatives. When differentiating the phase, the additional factors \(\partial_{\mu_0}^j\Phi\) have bounded variation since their time derivatives are \(\partial_{\mu_0}^j\Omega_R\). The angular sum is again absolutely convergent. For \(2\le i\le n\) the factor to which the gain \(R^{-1}\) applies is \(R^{(i-1)/n}Q_{i,R}\); for \(n+1\le i\le2n\) it is \(R^{(i-1)/n-1}Q'_{i,R}\). Summation gives \(CA(R)(1+A(R))\).

The degree-zero term is bounded by \(CR^{-1/n}\|p_0\|_1\). For \(p_1\), choose a fixed trigonometric polynomial \(P\) with \(\|p_1-P\|_1<\eps\). The error contributes at most \(C\eps\), while the polynomial contributes \(C(1+A(R))R^{-1}\|P\|_\infty\) for all sufficiently large \(R\). Let \(R\to\infty\) and then \(\eps\downarrow0\). This proves \eqref{eq:l2H}. Finally, integration of the absolute radial bounds, also after six spatial derivatives, yields
\[
 \|\mathcal N_M\|_\infty\le C\left\{\sum_{i=0}^n R^{(i-1)/n}\|p_i\|_1+\sqrt R\,B_0(R)+RA(R)\right\}=o(R).
\]
The largest exponent in the sum is \(1-1/n\).
\end{proof}

\subsubsection{Stability of the flow and proof of Proposition~\ref{p:period}}
\begin{lemma}[Stability of the parameterized flow]\label{lem:odeflow}
Let \(Z'=V(t,\lambda,Z)\), \(Z(0,\lambda)=0\), with \(V\) measurable in time and \(C^{k+1}\) in \((\lambda,Z)\) for \(|Z|\le1\). Suppose
\[
 \int_0^1\|V(t,\cdot,0)\|_{C^k_\lambda}\dd t\le\delta,\qquad
 \int_0^1\|V(t)\|_{C^{k+1}_{\lambda,Z}}\dd t\le K_*.
\]
For \(\delta\le\delta_*(k,K_*)\) the solution exists on \([0,1]\) and satisfies
\[
 \sup_{0\le t\le1}\|Z(t,\cdot)\|_{C^k_\lambda}\le C(k,K_*)\delta.
\]
\end{lemma}
\begin{proof}
Up to first exit from \(|Z|\le1\), Gronwall's inequality gives \(\sup|Z|\le\delta\e^{K_*}<1\). At parameter order \(1\le j\le k\) the only term involving \(D_\lambda^j Z\) is \(V_Z D_\lambda^j Z\). The integral norm of the pure derivative \(D_\lambda^jV(t,\lambda,Z(t))\) is at most \(\delta+K_*\sup|Z|=O_{K_*}(\delta)\), by comparison with \(Z=0\). Every remaining term contains a lower positive-order derivative of \(Z\). Induction and Gronwall give the stated bound. Difference quotients in the integral equation justify parameter differentiation under the integrable derivative bounds.
\end{proof}

\begin{proof}[Proof of Proposition~\ref{p:period}]
Take \(\lambda=(\mu_0,\ph_0)\) and lift the angles. Along the solution of the transformed equations set
\[
 \begin{aligned}
 \delta_\ph(t)&=\ph(t)-\ph_0-\Phi(\mu_0,t),\qquad \beta(t)=\ph_0+\delta_\ph(t),\\
 r_\mu(t)&=\mu(t)-\mu_0-\Delta_{\rm ref}(\mu_0,\beta(t),t).
 \end{aligned}
\]
Both errors start at zero. The choice of \(\beta(t)\) gives \(\beta(t)+\Phi(\mu_0,t)=\ph(t)\), so the partial derivative of \(\Delta_{\rm ref}\) with respect to time at \((\mu_0,\beta(t),t)\) is \(F_R(\mu_0,\ph(t),t)\). Taking total derivatives gives the exact system
\begin{equation}\label{eq:dev}
\begin{aligned}
 \dot\delta_\ph&=\Omega_R(\mu,t)-\Omega_R(\mu_0,t)+G_R(\mu,\ph,t),\\
 \dot r_\mu&=F_R(\mu,\ph,t)-F_R(\mu_0,\ph,t)-\partial_\beta\Delta_{\rm ref}(\mu_0,\beta(t),t)\dot\delta_\ph.
\end{aligned}
\end{equation}
Both radial forces in the second line are evaluated at the same angle, so their difference involves only \(\partial_\mu F_R\).

Write \(Z=(\delta_\ph,r_\mu)\), \(N=\mathcal N_M(t)\), and
\(d=\mu-\mu_0=r_\mu+\Delta_{\rm ref}(\mu_0,\ph_0+\delta_\ph,t)\).
On \(|Z|\le1\) we have \(\|d\|_{C^5_{\lambda,Z}}\le C(1+N)\) and \(\|d|_{Z=0}\|_{C^4_\lambda}\le CN\). Thus \(\mu_s=\mu_0+sd\) lies in the wide annulus for \(0\le s\le1\). All positive-order derivatives through order five of the lifted angle \(\ph=\ph_0+\delta_\ph+\Phi(\mu_0,t)\) are bounded by \eqref{eq:omega-derivatives}. For a smooth \(B(\mu,\ph)\), the chain rule therefore gives
\[
 \|B(\mu_s,\ph)\|_{C^k_{\lambda,Z}}
 \le C_k\sum_{a+b\le k}(1+N)^a\|\partial_\mu^a\partial_\ph^b B\|_\infty,
 \qquad k\le5 .
\]
Indeed each term containing \(\partial_\mu^a\partial_\ph^b B\) has exactly \(a\) differentiated factors from \(\mu_s\) and \(b\) from \(\ph\). One more differentiation either differentiates an existing factor or adds the factor paired with a new outer derivative. Since \((1+N)/R=o(1)\) uniformly in \(t\), \eqref{eq:omega-derivatives} and \eqref{eq:envelope} bound the compositions of \(\partial_\mu\Omega_R\), \(\partial_\mu F_R\), and \(G_R\) by \(C\), \(C\ell_R\), and \(C\ell_R\), respectively.

In this notation the components of the vector field \(V\) in \eqref{eq:dev} are
\[
 V_\ph=d\int_0^1\partial_\mu\Omega_R(\mu_s,t)\dd s+G_R(\mu,\ph,t),\qquad
 V_r=d\int_0^1\partial_\mu F_R(\mu_s,\ph,t)\dd s
       -(\partial_\beta\Delta_{\rm ref}) V_\ph .
\]
The last coefficient has joint \(C^5\) norm at most \(CN\), by the definition of \(\mathcal N_M\). Applying the product rule with the two bounds for \(d\) gives
\begin{equation}\label{eq:vbound}
\begin{aligned}
 \|V(t,\cdot,0)\|_{C^4_\lambda}&\le C(N+\ell_R+N^2+N\ell_R),\\
 \|V(t)\|_{C^5_{\lambda,Z}}&\le C(1+N+\ell_R+N^2+N\ell_R).
\end{aligned}
\end{equation}

The first bound in \eqref{eq:vbound} is \(o(1)\) in \(L^1(0,1)\), since \(\int\mathcal N_M^2=\|\mathcal N_M\|_2^2=o(1)\) and \(\int(1+\mathcal N_M)\ell_R=o(1)\). The second bound in \eqref{eq:vbound} has uniformly bounded time integral. Lemma~\ref{lem:odeflow} with \(k=4\) gives \(\sup_{0\le t\le1}(\|\delta_\ph(t)\|_{C^4}+\|r_\mu(t)\|_{C^4})=o(1)\). In particular, throughout the period \(|\mu(t)-\mu_0|\le\|\mathcal N_M\|_\infty+o(1)=o(R)\). At time one the angular error is \(\delta_\ph(1)\), and
\[
 \mu(1)-\mu_0=\Delta_{\rm ref}(\mu_0,\ph_0+\delta_\ph(1),1)+r_\mu(1).
\]
The \(C^4\) norm of the composition is bounded by \(C\mathcal N_M(1)(1+\|\delta_\ph(1)\|_{C^4})^4=o(1)\). This uses the terminal term in \eqref{eq:l2H} and proves \eqref{eq:map}.
\end{proof}

\subsection{Function spaces and the two integer endpoints}\label{s:endp}

\begin{lemma}[Common scales from Sobolev regularity]\label{l:spaces}
If \(p_i\in H^{\max\{\beta_i,0\}}(\T)\) for \(2\le i\le2n\), then \(A(R)+B_0(R)\to0\) as \(R\to\infty\).
\end{lemma}

\begin{prop}[Low-degree coefficients on the common annulus]\label{p:lp-positive}
Let \(J\) be any subset of the degrees \(2\le i<1+n/2\). Suppose that \(p_i\in L^{q_i}\) for \(i\in J\), and that, after setting these entries to zero, the remaining vector satisfies the hypotheses of Theorem~\ref{th:four} along a sequence \(R\to\infty\). Then the full equation has an invariant curve on a selected annulus at each sufficiently large scale in this sequence. In particular, all its solutions are globally bounded.
\end{prop}
\begin{proof}
Fix \(i\in J\) and write \(r=r_i\), \(\sigma=q_i=1/(1-r)<2\), \(p=p_i\). At scale \(R\) put
\[
 M_R=R^{1/\sigma},\qquad b_R=p\mathbf1_{\{|p|\le M_R\}},\qquad a_R=p-b_R .
\]
We estimate the large values \(a_R\) by absolute integration and the truncated part \(b_R\) by the frequency average. Since \(R^rM_R^{1-\sigma}=R^{2r-1}M_R^{2-\sigma}=1\),
\begin{align*}
 R^r\|a_R\|_1
 &\le \int_{|p|>M_R}|p|^\sigma\dd t \longrightarrow0,\\
 R^{2r-1}\|b_R\|_2^2
 &=\int_{|p|\le M_R}|p|^\sigma
       \left(\frac{|p|}{M_R}\right)^{2-\sigma}\dd t \longrightarrow0 .
\end{align*}
The integrand in the second line tends pointwise to zero and is bounded by \(|p|^\sigma\). The strong \(L^{q_i}\) hypothesis makes this bound integrable, so dominated convergence applies. The frozen coordinates and \(\Phi\) depend only on degrees \(i>n\), hence apply also after restoring the coefficients in \(J\). The spatial \(C^6\) norm of the reference primitive from \(a_R\) is at most \(CR^r\|a_R\|_1\) on every band, uniformly in its terminal time. For \(b_R\), Lemma~\ref{l:fixed} and the spatial derivatives used in \eqref{eq:average-centers} give \(CR^{r-1/2}\|b_R\|_2\) in the normalized \(L^2(\dd M\,\dd\nu/R)\) norm, where \(\dd\nu=\dd t+\delta_1\). Sum these contributions with the original Fourier tails \emph{before} choosing the center \(M\). The estimates for the smooth terms hold on every band. Thus the full primitive has
\[
 \mathcal N_M(1)+\|\mathcal N_M\|_2=o(1),\qquad \|\mathcal N_M\|_\infty=o(R).
\]
In the supremum norm the restored terms contribute at most \(C\sum_{i\in J}R^{r_i}\|p_i\|_1=o(R)\).

The additional envelope \(CR^{r-1}|p|\) in \eqref{eq:time-envelope} has \(L^1\) norm tending to zero. Its product with the full primitive satisfies
\[
 \int_0^1\mathcal N_M R^{r-1}|p|\dd t
 \le \frac{\|\mathcal N_M\|_\infty}{R}\,R^r\|a_R\|_1
 +\|\mathcal N_M\|_2\,R^{-1/2}\bigl(R^{r-1/2}\|b_R\|_2\bigr)=o(1).
\]
For the remaining terms \eqref{eq:hl} applies with the same full primitive. Proposition~\ref{p:period} now gives the \(C^4\) estimate for the time-one map. The twist and intersection arguments in the proof of Theorem~\ref{th:four} yield the invariant curves and global boundedness.
\end{proof}

\begin{proof}[Proof of Theorem~\ref{th:bound}]
Set the entries \(2\le i<1+n/2\) to zero before applying the Fourier test in Lemma~\ref{l:spaces}. The coefficients in degrees zero and one belong to \(L^1\). At \(i=1+n/2\) we have \(q_i=2\) and \(\beta_i=0\), so the endpoint is included in the lemma. For \(0<\beta_i<1\), a dyadic block of a \(C^\gamma\) coefficient has \(L^2\) norm at most \(C2^{-j\gamma}\) on scale \(2^j\), by cancellation of the convolution kernel. Summing gives \(H^{\beta_i}\) for \(\beta_i<\gamma<1\). Applying the same argument to the derivative covers \(\beta_i>1\). At \(\beta_i=1\) a Lipschitz coefficient has derivative in \(L^\infty\subset L^2\), hence belongs to \(H^1\). Lemma~\ref{l:spaces} supplies the common scales for this vector. Proposition~\ref{p:lp-positive} restores all omitted terms simultaneously and proves the result.
\end{proof}

\begin{table}[ht]\centering\small
\caption{Function-space tests for Theorem~\ref{th:four} and Proposition~\ref{p:lp-positive}. Here \(s=\beta_i=(i-1)/n-1/2\).}\label{t:spaces}
\begin{tabularx}{\linewidth}{@{}p{.20\linewidth}p{.24\linewidth}X@{}}
\toprule Coefficient & Degree or exponent & Estimate used \\ \midrule
\(L^1\) & \(i=0,1\) & Negative radial order or polynomial approximation; the mixed term is controlled by \eqref{eq:hl}.\\
\(L^{q_i}\) & \(2\le i<1+n/2\) & Truncation at \(R^{1/q_i}\) gives a vanishing absolute integral and a vanishing frequency average.\\

\(L^2\) & \(2\le i<1+n/2\) & \(R^s\to0\), and \(\|Q_{i,R}\|_\infty\lesssim R^{1/2}\|p_i\|_2\).\\
\(L^2\) & \(i=1+n/2\) & The unweighted tail vanishes; polynomial approximation controls the low modes.\\
\(H^s\) & \(s\ge0\) & Weighted Fourier tails control \(B_0\); splitting off finitely many modes controls \(A\).\\
\(C^\gamma\) or \(C^{1,\gamma-1}\) & \(\gamma>s,\ \gamma\ne1\) & Dyadic summation gives the required Sobolev norm for \(s\ge0\).\\
Lipschitz & \(i=1+3n/2\) & The derivative is in \(L^\infty\subset L^2\); its Fourier tail vanishes.\\
\bottomrule
\end{tabularx}
\end{table}

\begin{proof}[Proof of Lemma~\ref{l:spaces}]
Fix \(i\) and write \(s=\beta_i\). When \(s\ge0\), the weighted Fourier tail gives \(R^s\|e_{i,R}\|_2\to0\). The low-frequency estimates follow from Cauchy-Schwarz with the multipliers \(1\) and \(m\), respectively. For \(i\le n\), \(s<1/2\) and \(\sum_{|m|\le R/2}\langle m\rangle^{-2s}=O(R^{1-2s})\). For \(i>n\), \(s<3/2\) and \(\sum_{|m|\le R/2}|m|^2\langle m\rangle^{-2s}=O(R^{3-2s})\). Put \(j=0\) for \(i\le n\) and \(j=1\) for \(i>n\). For any trigonometric polynomial \(P\) and all sufficiently large \(R\), these estimates give
\[
 R^{r_i-1-j}\|\partial_t^j S_Rp_i\|_\infty
 \le R^{r_i-1-j}\|\partial_t^j P\|_\infty+C\|p_i-P\|_{H^s}.
\]
Since \(r_i-1-j<0\), first let \(R\to\infty\) at fixed \(P\), then approximate \(p_i\) in \(H^s\).

For \(2\le i\le1+n/2\), \(p_i\in L^2\) implies \(\|e_{i,R}\|_2\to0\), and the weight in \(B_0\) is at most one. If \(i<1+n/2\), Table~\ref{t:spaces} gives the corresponding term of \(A(R)\). At the integer endpoint \(i=1+n/2\) we need \(R^{-1/2}\|Q_{i,R}\|_\infty\to0\). For a fixed trigonometric polynomial \(P\),
\[
 R^{-1/2}\|S_Rp_i\|_\infty
 \le R^{-1/2}\|P\|_\infty+C\|p_i-P\|_2
\]
for all sufficiently large \(R\), by Cauchy-Schwarz on the cutoff modes. Approximation gives the assertion. At \(i=1+3n/2\), Lipschitz regularity implies \(p_i\in H^1\) and
\[
 R\|e_{i,R}\|_2\le C
 \left(\sum_{|m|>R/4}|\widehat{p_i'}(m)|^2\right)^{1/2}\longrightarrow0,\qquad
 R^{-1/2}\|Q'_{i,R}\|_\infty\le C R^{-1/2}\|p_i'\|_\infty .
\]
\end{proof}

\subsection{Generic boundedness in the space of continuous coefficients}\label{s:category}

\begin{proof}[Proof of Theorem~\ref{th:generic}]
For \(p=(p_0,\ldots,p_{2n})\in X=C(\T;\R)^{2n+1}\), define
\[
 U_j=\bigcup_{\substack{R\in\mathbb N\\ R\ge j}}
 \{p:A(R;p)+B_0(R;p)<1/j\}.
\]
At fixed \(R\) the truncated coefficients and their derivatives depend continuously on \(p\), as does the \(L^2\) norm of the tail. Thus \(U_j\) is open. Every trigonometric-polynomial vector belongs to \(U_j\): all tails eventually vanish and the negative powers in \(A\) send the fixed low terms to zero. Since polynomial vectors are dense in \(X\), the Baire category theorem gives a dense \(G_\delta\) set \(\bigcap_{j\ge1}U_j\). For each vector in this intersection choose \(R_j\ge j\) with \(A(R_j)+B_0(R_j)<1/j\). Theorem~\ref{th:four} applies along this sequence.
\end{proof}

\section{Single-term perturbations and escaping orbits}\label{sec:neg}
To construct an escaping orbit, we find nested intervals of initial angles whose successive images lie in higher frequency bands. Section~\ref{s:escape-plan} explains the idea, and Proposition~\ref{lem:cross-window} in Section~\ref{s:iterate} gives two conditions on the time-one map that guarantee an escaping orbit. Section~\ref{s:cusp-return} proves escape below the H\"older threshold for a continuous coefficient that is smooth except at \(t=0\). Section~\ref{s:lp-escape} proves the low-degree part of Theorem~\ref{th:escape} using a one-sided power singularity at the weak \(L^{q_i}\) endpoint. For higher degrees, Section~\ref{s:pulses} constructs a critical pulse and deduces the H\"older cases of Theorem~\ref{th:escape} from its return estimate (Proposition~\ref{p:kick}). Section~\ref{s:kick} proves this estimate by comparing the true orbit with a reference orbit during the pulse.

\subsection{Idea of the proof of escape}\label{s:escape-plan}
Start the oscillator at a fixed large frequency and let its initial angle run through one turn. Some angles increase the frequency over one period and others decrease it. Once the pulse has passed, an orbit with larger outgoing frequency also turns faster. We will use this shear to find a subarc whose whole image lies in a higher frequency band and whose angles still cover a full turn. Repeating the same step gives an escaping point on the original energy oval (Section~\ref{s:iterate}). Appendix~\ref{app:curves} extends this to every enclosing Jordan curve with a point of sufficiently large energy.

Write \(r=(i-1)/n\) and \(\beta=r-1/2>0\). For \(1+n/2<i\le n\), a single coefficient \(\chi(t)t^a\cos(t^{-b})\) below critical regularity produces frequency gains and losses of order \(v^e\), \(e>0\), at incoming frequency \(v\). At critical regularity the required gain is of constant order as \(v\to\infty\). We use oscillations at geometrically spaced frequencies in a short pulse. Their large amplitude \(B\) gives gains and losses of order \(B\) in the coordinate \(w=\mathcal F(v)\), with \(\mathcal F'(v)\to1\). The change of coefficient matters: at a positive noninteger critical exponent, a coefficient locally \(C^2\) off a null set yields bounded motion (Appendix~\ref{app:critical-smooth}).

\begin{figure}[htbp]\centering
\begin{tikzpicture}[x=1cm,y=1cm,
  input/.style={draw=black!53,rounded corners=1pt,align=center,inner xsep=5pt,
                inner ysep=4pt,font=\sffamily\footnotesize},
  result/.style={input,draw=inkblue,fill=black!4},
  dep/.style={->,>=stealth,draw=black!70,thin}]
\node[input] (f) at (-4.75,0) {\textbf{Lemma~\ref{l:cusp-spectrum}}\\Fourier decay};
\node[input] (g) at (0,0) {\(s=vt\)\\Power integral};
\node[input] (h) at (4.75,0) {\textbf{Lemmas~\ref{l:normal}, \ref{l:response}}\\Averaging and resonance};
\node[result] (oscillating) at (-4.75,-1.20) {\textbf{Proposition~\ref{p:cusp}}\\\(\chi(t)t^a\cos(t^{-b})\)};
\node[result] (power) at (0,-1.20) {\textbf{Proposition~\ref{p:lp-return}}\\Power singularity};
\node[result] (pulse) at (4.75,-1.20) {\textbf{Proposition~\ref{p:kick}}\\Critical pulse};
\node[result] (arc) at (0,-2.64) {\textbf{Proposition~\ref{lem:cross-window}}\\A full turn in the next annulus};
\node[input] (global) at (4.75,-2.64) {\textbf{Lemma~\ref{p:cont}}\\Continuation};
\node[result] (end) at (0,-3.88) {An escaping point on the initial oval};
\draw[dep] (f)--(oscillating); \draw[dep] (g)--(power); \draw[dep] (h)--(pulse);
\draw[dep] (oscillating)--(arc); \draw[dep] (power)--(arc); \draw[dep] (pulse)--(arc);
\draw[dep] (arc)--node[left,font=\sffamily\scriptsize]{Nested intervals}(end); \draw[dep] (global)--(end);
\end{tikzpicture}
\caption{Each time-one map satisfies the sign and shear estimates of Proposition~\ref{lem:cross-window}, which selects an escaping initial angle by nested intervals. The left column treats the oscillating coefficient from Section~\ref{s:strategy}. The power singularity and the critical pulse give the Lebesgue and H\"older cases of Theorem~\ref{th:escape}, respectively.}\label{fig:escape-proof}
\end{figure}
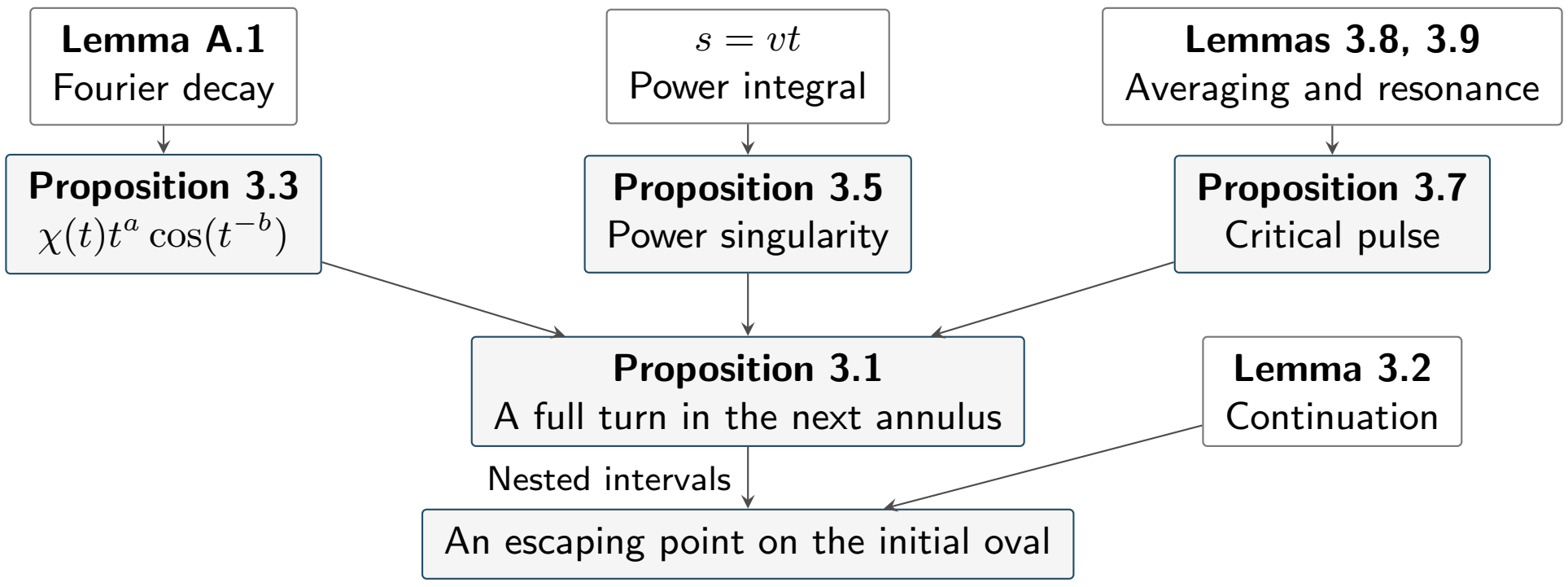

For \(2\le i\le1+n/2\) a one-sided power singularity gives the two signs even in weak \(L^{q_i}\), with a frequency increment of constant order (Section~\ref{s:lp-escape}). The two initial angles may depend on the center of the annulus. At one angle the frequency must increase throughout the annulus, and at the other it must decrease throughout the annulus. Figure~\ref{fig:escape-proof} shows where each return estimate enters the argument.

\subsection{Selecting an escaping initial angle}\label{s:iterate}

Write \(v\) for the free frequency and lift the angle \(u\) to \(\R\), so that one full turn has length one. Let \(P(w,u)=(w_1,u_1)\) be the lifted time-one map. We use \(w=v\) in Sections~\ref{s:cusp-return} and~\ref{s:lp-escape}. For the critical pulse, \(w=\mathcal F(v)\) is increasing and \(\mathcal F(v)/v\to1\). Fix a sufficiently large \(N\). For an initial angle \(x\in[0,1]\), write
\[
 (R_i(x),\Theta_i(x))=P^i(N,x),\qquad m_i=N+12i .
\]

\begin{definition}[Interval of level \(i\)]
For an integer \(i\ge0\), a closed interval \(I\subseteq[0,1]\) on which \(P^i(N,\cdot)\) is defined has \emph{level \(i\)} if
\[
 |R_i(x)-m_i|<2\quad(x\in I),\qquad
 \max_{x\in I}\Theta_i(x)-\min_{x\in I}\Theta_i(x)\ge1 .
\]
\end{definition}

\begin{prop}[An escaping orbit for the time-one map]\label{lem:cross-window}
Suppose the lifted time-one map \(P(w,u)=(w_1,u_1)\) is continuous and satisfies the following conditions.
\begin{enumerate}\renewcommand{\labelenumi}{\textup{(\alph{enumi})}}\setlength{\itemsep}{1pt}
\item For every sufficiently large \(m\), there are angles \(a_m,b_m\in\T\) such that, for every \(|w-m|\le2\),
\[
 w_1-w<-30\quad(u=a_m\bmod1),\qquad w_1-w>30\quad(u=b_m\bmod1).
\]
\item For all sufficiently large \(w\) and all \(u\in\R\), \(|u_1-u-w_1|\le1/8\).
\end{enumerate}
Then, for each sufficiently large \(N\) and every \(i\ge0\), every interval of level \(i\) contains an interval of level \(i+1\). In particular, the initial oval \(w=N\) contains a point with initial angle \(x_*\) whose return frequencies \(W_j=R_j(x_*)\) satisfy
\begin{equation}\label{eq:arc-iterate}
 |W_j-(N+12j)|<2,\qquad 8<W_{j+1}-W_j<16\qquad(j\ge0).
\end{equation}
\end{prop}

To obtain the energy growth in Theorem~\ref{th:escape}, observe that \(w/v\to1\) and \eqref{eq:arc-iterate} give \(v(j)\asymp N+j\). Each construction also gives \(v(t)\asymp v(j)\) for \(j\le t\le j+1\), uniformly in \(j\). Hence \(v=c_n E^{n/(2n+2)}\) gives \(E(t)\asymp t^{2+2/n}\) as \(t\to+\infty\). Lemma~\ref{p:cont} gives continuation in negative time.

\begin{proof}[Proof of Proposition~\ref{lem:cross-window}]
Let \(I\) have level \(i\). By continuity, we may shorten \(I\) until the range of \(\Theta_i\) has length one. This range contains representatives of both \(a_{m_i}\) and \(b_{m_i}\). Follow the arc between the corresponding points, orienting it from \(a_{m_i}\) to \(b_{m_i}\). By \textup{(a)}, \(R_{i+1}\) starts below \(m_{i+1}-7/4\) and ends above \(m_{i+1}+7/4\). Stop when \(R_{i+1}\) first reaches the upper value. Take the subarc from its last previous visit to the lower value up to this point. On the closed interval between these hits, \(|R_{i+1}-m_{i+1}|\le7/4<2\). From the lower hit to the upper hit, \(R_{i+1}\) increases by \(7/2\) and the endpoint values of \(\Theta_i\) differ by at most one. By \textup{(b)}, \(\Theta_{i+1}\) increases by at least \(7/2-1-2(1/8)=9/4>1\). Thus this interval has level \(i+1\).

Since \(P^0(N,x)=(N,x)\), the interval \(I_0=[0,1]\) has level zero. Iteration gives nested closed intervals \(I_0\supseteq I_1\supseteq\cdots\), with \(I_j\) of level \(j\). For any \(x_*\in\bigcap_{j\ge0}I_j\), the definition of level gives \(|W_j-(N+12j)|<2\) for every \(j\). Since \(m_{j+1}-m_j=12\), the increment bounds in \eqref{eq:arc-iterate} follow.
\end{proof}

\begin{lemma}[Continuation for the constructed coefficients]\label{p:cont}
For a single degree \(i\), all trajectories extend to \(\R\) if \(p\in C^\sigma\), \(0<\sigma\le1\), with \(\sigma\ge (i-n-1)/n\). Here \(\sigma=1\) denotes Lipschitz regularity. For \(i\le n+1\), \(p\in L^1(\T)\) suffices for continuation.
\end{lemma}

The Hölder assertion follows from Lai's continuation theorem \cite[Theorem~1]{lai}.
For \(i\le n+1\) and \(p\in L^1(\T)\), the inequality
\( |\dot E|=|p(t)x^i\dot x|\le C|p(t)|(1+E) \)
gives continuation in both time directions by Gronwall's inequality.

\subsection{Escape for a continuous coefficient smooth except at zero}\label{s:cusp-return}

Start with the example from Section~\ref{s:strategy}. For \(n=16,\ i=15\), the critical exponent is \(3/8\). The coefficient \(p(t)=\chi(t)t^{1/32}\cos(t^{-1/2})\) has H\"older exponent \(1/48\). Its radial response has size \(v^{1/48}\), so its magnitude eventually exceeds any fixed band width. We first prove escape for this family in the free frequency coordinate.

Fix \(1+n/2<i\le n\), so \(r=(i-1)/n<1\). For the general coefficient \(p(t)=\chi(t)t^a\cos(t^{-b})\), put \(\delta=(1+b)^{-1}\) and \(s=a\delta+(1+\delta)/2\). Its terminal Fourier response has order \(v^{-s}\) by Lemma~\ref{l:cusp-spectrum}. Assume
\[
  0<e:=r-s<\delta,\qquad 0<a<b+1 .
\]
To make the absolute error in the return decay as a power of \(v\), choose the parameters so that \(2e<\delta\). For an assigned \(0<\gamma<r-1/2\), choose \(\delta\) strictly between \(r-1/2-\gamma\) and \(2(r-1/2-\gamma)\), and take \(a=\gamma/\delta,\ b=1/\delta-1\). Then \(a\delta=\gamma\) is the exact H\"older exponent, and \(e=r-1/2-\gamma-\delta/2\) satisfies \(0<2e<\delta\). 

We work directly with \eqref{eq:single}. At incoming frequency \(v\) and angle \(u\), set
\[
 \Delta_t(v,u)=v^r\int_0^t p(s)f(u+vs)\dd s,\qquad \Delta=\Delta_1 .
\]

\begin{prop}[Time-one map for \(p(t)=\chi(t)t^a\cos(t^{-b})\)]\label{p:cusp}
If \(2e<d<\delta\), set \(\eta=\min\{d-2e,1-r\}>0\). Uniformly in the incoming angle, the lifted return satisfies
\[
 v_1-v=\Delta(v,u)+O(v^{-\eta}),\qquad u_1=u+v_1+O(v^{-\eta}).
\] For each large \(m\) there are two angles at which the frequency increments are respectively \(\ge c m^e\) and \(\le-cm^e\) throughout \(|v-m|\le2\).
\end{prop}

\begin{figure}[!ht]\centering
\begin{tikzpicture}[x=1.32cm,y=1.32cm,font=\small,line join=round,line cap=round]
\begin{scope}
\draw[black!50,thin] (0,0) circle (.744);
\draw[inkblue,line width=2.3pt] (87.16994589:.744) arc[start angle=87.16994589,end angle=89.95009681,radius=.744];
\node[anchor=west,font=\footnotesize,text=inkblue] at (.26,1.07) {input arc};
\draw[->,inkblue,thin] (.28,.97)--(.046,.80);
\node at (0,-1.60) {initial circle \(v=8\)};
\end{scope}
\begin{scope}[shift={(3.46,0)}]
\foreach \rr in {.85095,1.00905}{\draw[black!52,densely dashed,thin] (0,0) circle (\rr);}
\draw[inkblue,line width=1.35pt] plot coordinates {
(-0.6896,0.4985) (-0.7230,0.4506) (-0.7531,0.4006) (-0.7796,0.3486) (-0.8031,0.2935) (-0.8221,0.2384)
(-0.8374,0.1822) (-0.8489,0.1252) (-0.8565,0.0659) (-0.8600,0.0079) (-0.8595,-0.0518) (-0.8551,-0.1097)
(-0.8465,-0.1686) (-0.8342,-0.2253) (-0.8177,-0.2824) (-0.7973,-0.3383) (-0.7732,-0.3925) (-0.7462,-0.4436)
(-0.7151,-0.4940) (-0.6806,-0.5422) (-0.6429,-0.5878) (-0.6023,-0.6308) (-0.5589,-0.6708) (-0.5129,-0.7078)
(-0.4646,-0.7416) (-0.4142,-0.7720) (-0.3619,-0.7990) (-0.3080,-0.8223) (-0.2513,-0.8424) (-0.1949,-0.8583)
(-0.1361,-0.8705) (-0.0782,-0.8786) (-0.0184,-0.8829) (0.0399,-0.8832) (0.0980,-0.8796) (0.1557,-0.8722)
(0.2142,-0.8607) (0.2703,-0.8458) (0.3266,-0.8268) (0.3800,-0.8047) (0.4332,-0.7785) (0.4831,-0.7497)
(0.5322,-0.7169) (0.5790,-0.6809) (0.6232,-0.6420) (0.6647,-0.6004) (0.7034,-0.5562) (0.7390,-0.5097)
(0.7722,-0.4597) (0.8012,-0.4091) (0.8275,-0.3554) (0.8496,-0.3016) (0.8686,-0.2451) (0.8835,-0.1891)
(0.8949,-0.1309) (0.9025,-0.0722) (0.9063,-0.0132) (0.9062,0.0457) (0.9023,0.1044) (0.8946,0.1627)
(0.8829,0.2216) (0.8677,0.2780) (0.8485,0.3346) (0.8257,0.3898) (0.7995,0.4432) (0.7683,0.4971)
(0.7328,0.5498) (0.6938,0.5998) (0.6516,0.6468) (0.6064,0.6907) (0.5573,0.7322) (0.5067,0.7693)
(0.4527,0.8035) (0.3966,0.8337) (0.3387,0.8600) (0.2793,0.8821) (0.2187,0.9001) (0.1572,0.9138)
(0.0938,0.9235) (0.0300,0.9288) (-0.0337,0.9297) (-0.0972,0.9263) (-0.1614,0.9183) (-0.2234,0.9062)
(-0.2855,0.8897) (-0.3461,0.8690) (-0.4049,0.8443) (-0.4617,0.8158) (-0.5163,0.7836) (-0.5683,0.7480)
(-0.6187,0.7082) (-0.6661,0.6653) (-0.7102,0.6194) (-0.7511,0.5709) (-0.7891,0.5188) (-0.8234,0.4645)
(-0.8538,0.4083) (-0.8802,0.3504) (-0.9026,0.2911) (-0.9209,0.2308) (-0.9351,0.1696) (-0.9452,0.1079)
(-0.9512,0.0447) (-0.9531,-0.0184) (-0.9507,-0.0825) (-0.9440,-0.1460) (-0.9332,-0.2085) (-0.9184,-0.2699)
(-0.8992,-0.3311) (-0.8761,-0.3905) (-0.8493,-0.4479) (-0.8189,-0.5031) (-0.7845,-0.5569) (-0.7468,-0.6080)
(-0.7061,-0.6563) (-0.6618,-0.7024) (-0.6147,-0.7451) (-0.5653,-0.7845) (-0.5128,-0.8209) (-0.4583,-0.8536)
(-0.4022,-0.8825) (-0.3437,-0.9080) (-0.2840,-0.9294) (-0.2224,-0.9470) (-0.1602,-0.9605) (-0.0966,-0.9699)
(-0.0330,-0.9751) (0.0303,-0.9761) (0.0942,-0.9730) (0.1593,-0.9655) (0.2243,-0.9535) (0.2889,-0.9371)
(0.3516,-0.9164) (0.4132,-0.8915) (0.4724,-0.8627) (0.5299,-0.8298) (0.5846,-0.7934) (0.6370,-0.7533)
(0.6869,-0.7095) (0.7339,-0.6623) (0.7771,-0.6125) (0.8171,-0.5598) (0.8536,-0.5043) (0.8864,-0.4463)
(0.9149,-0.3870) (0.9398,-0.3249) (0.9603,-0.2621) (0.9765,-0.1981) (0.9884,-0.1330) (0.9960,-0.0674)
(0.9993,-0.0006) (0.9981,0.0654) (0.9926,0.1318) (0.9826,0.1975) (0.9684,0.2621) (0.9497,0.3262)
(0.9270,0.3885) (0.9001,0.4496) (0.8694,0.5083) (0.8348,0.5650) (0.7965,0.6195)
};
\draw[ochre,line width=2.4pt] plot coordinates {
(-0.0427,-0.8816) (-0.0203,-0.8828) (0.0020,-0.8834)
};
\fill[ochre] (-0.0203,-0.8828) circle (1.4pt);
\node at (0,-1.60) {first image \(\Gamma_1\)};
\end{scope}
\begin{scope}[shift={(7.12,0)}]
\foreach \rr in {1.03695,1.19505}{\draw[black!50,densely dashed,thin] (0,0) circle (\rr);}
\draw[black!40,thin] plot coordinates {
(-0.8087,-0.2649) (-0.7897,-0.3184) (-0.7672,-0.3705) (-0.7412,-0.4210) (-0.7103,-0.4722) (-0.6777,-0.5187)
(-0.6401,-0.5652) (-0.6016,-0.6068) (-0.5580,-0.6478) (-0.5142,-0.6837) (-0.4681,-0.7166) (-0.4200,-0.7464)
(-0.3672,-0.7743) (-0.3155,-0.7973) (-0.2594,-0.8178) (-0.2051,-0.8336) (-0.1468,-0.8463) (-0.0909,-0.8546)
(-0.0315,-0.8594) (0.0250,-0.8601) (0.0845,-0.8568) (0.1405,-0.8499) (0.1990,-0.8387) (0.2536,-0.8243)
(0.3100,-0.8054) (0.3620,-0.7838) (0.4154,-0.7575) (0.4641,-0.7293) (0.5134,-0.6961) (0.5578,-0.6616)
(0.6022,-0.6222) (0.6417,-0.5821) (0.6804,-0.5372) (0.7383,-0.4559) (0.7865,-0.3686) (0.8243,-0.2766)
(0.8512,-0.1813) (0.8670,-0.0847) (0.8718,0.0160) (0.8649,0.1159) (0.8472,0.2092) (0.8609,0.1261)
(0.8671,0.0474) (0.8658,-0.0393) (0.8574,-0.1157) (0.8419,-0.1924) (0.8207,-0.2643) (0.7894,-0.3430)
(0.7550,-0.4102) (0.7108,-0.4801) (0.6548,-0.5514) (0.6041,-0.6046) (0.5451,-0.6564) (0.4772,-0.7055)
(0.4267,-0.7359) (0.3429,-0.7766) (0.2816,-0.7996) (0.1817,-0.8261) (0.1101,-0.8373) (0.0347,-0.8424)
(-0.0438,-0.8405) (-0.1250,-0.8308) (-0.2080,-0.8124) (-0.2919,-0.7845) (-0.3337,-0.7667) (-0.4166,-0.7231)
(-0.4571,-0.6971) (-0.5355,-0.6364) (-0.5729,-0.6018) (-0.6426,-0.5236) (-0.6745,-0.4801) (-0.7039,-0.4339)
(-0.7307,-0.3848) (-0.7545,-0.3332) (-0.7751,-0.2790) (-0.7920,-0.2225) (-0.8050,-0.1640) (-0.8139,-0.1035)
(-0.8182,-0.0415) (-0.8178,0.0217) (-0.8124,0.0859) (-0.8017,0.1505) (-0.7855,0.2151) (-0.7638,0.2792)
(-0.7362,0.3423) (-0.7028,0.4039) (-0.6635,0.4633) (-0.6184,0.5199) (-0.5675,0.5731) (-0.5110,0.6221)
(-0.4493,0.6664) (-0.3825,0.7052) (-0.3112,0.7378) (-0.2358,0.7637) (-0.1570,0.7821) (-0.0755,0.7926)
(0.0079,0.7946) (0.0923,0.7876) (0.1768,0.7714) (0.2601,0.7456) (0.3413,0.7103) (0.4190,0.6653)
(0.4921,0.6110) (0.5593,0.5476) (0.6193,0.4757) (0.6709,0.3961) (0.7130,0.3095) (0.7443,0.2172)
(0.7640,0.1204) (0.7712,0.0207) (0.7653,-0.0805) (0.7458,-0.1811) (0.7126,-0.2795) (0.6658,-0.3735)
(0.6058,-0.4611) (0.5332,-0.5404) (0.4492,-0.6093) (0.3552,-0.6660) (0.2528,-0.7089) (0.1442,-0.7364)
(0.0315,-0.7475) (-0.0826,-0.7412) (-0.1954,-0.7174) (-0.3041,-0.6759) (-0.4057,-0.6174) (-0.4975,-0.5428)
(-0.5768,-0.4538) (-0.6410,-0.3524) (-0.6879,-0.2411) (-0.7160,-0.1228) (-0.7239,-0.0008) (-0.7111,0.1215)
(-0.6774,0.2404) (-0.6236,0.3522) (-0.5511,0.4533) (-0.4617,0.5406) (-0.3582,0.6110) (-0.2438,0.6622)
(-0.1219,0.6923) (0.0035,0.7003) (0.1281,0.6857) (0.2480,0.6491) (0.3592,0.5917) (0.4579,0.5155)
(0.5409,0.4231) (0.6057,0.3179) (0.6503,0.2034) (0.6735,0.0837) (0.6750,-0.0371) (0.6552,-0.1552)
(0.6154,-0.2666) (0.5575,-0.3681) (0.4840,-0.4567) (0.3979,-0.5302) (0.3024,-0.5871) (0.2008,-0.6265)
(0.0966,-0.6483) (-0.0071,-0.6530) (-0.1074,-0.6418) (-0.2019,-0.6162) (-0.2884,-0.5783) (-0.3656,-0.5303)
(-0.4325,-0.4746) (-0.4887,-0.4135) (-0.5342,-0.3493) (-0.5695,-0.2843) (-0.5955,-0.2202) (-0.6131,-0.1587)
(-0.6238,-0.1012) (-0.6288,-0.0487) (-0.6274,0.0382) (-0.6122,0.1315) (-0.6247,0.0608) (-0.6290,-0.0314)
(-0.6244,-0.0926) (-0.6114,-0.1634) (-0.5867,-0.2424) (-0.5464,-0.3273) (-0.4869,-0.4144) (-0.4050,-0.4982)
(-0.2987,-0.5716) (-0.1681,-0.6260) (-0.0163,-0.6515) (0.1498,-0.6381) (0.3188,-0.5773) (0.4746,-0.4640)
(0.5977,-0.2989) (0.6670,-0.0907) (0.6632,0.1422) (0.5736,0.3719) (0.3971,0.5633) (0.1486,0.6790)
(-0.1393,0.6872) (-0.4179,0.5710) (-0.6297,0.3370) (-0.7207,0.0203) (-0.6556,-0.3166) (-0.4323,-0.5949)
(-0.0905,-0.7373) (0.2905,-0.6920) (0.6077,-0.4536) (0.7628,-0.0743) (0.6946,0.3427) (0.4069,0.6689)
(-0.0231,0.7911) (-0.4610,0.6539) (-0.7560,0.2875) (-0.7947,-0.1924) (-0.5485,-0.6185) (-0.0931,-0.8305)
(0.4107,-0.7383) (0.7730,-0.3633) (0.8481,0.1616) (0.5961,0.6374) (0.1048,0.8758) (-0.4393,0.7757)
(-0.8224,0.3677) (-0.8893,-0.1939) (-0.6077,-0.6902) (-0.0827,-0.9252) (0.4835,-0.8040) (0.8721,-0.3705)
(0.9332,0.2109) (0.6433,0.7205) (0.1111,0.9686) (-0.4673,0.8659) (-0.8838,0.4524) (-0.9941,-0.1226)
(-0.7655,-0.6595) (-0.2809,-0.9795) (0.2962,-0.9838) (0.7815,-0.6796) (1.0301,-0.1692) (0.9769,0.3901)
(0.6488,0.8380) (0.1466,1.0573) (-0.3904,1.0016) (-0.8267,0.6985) (-1.0641,0.2338) (-1.0606,-0.2780)
(-0.8323,-0.7242) (-0.4408,-1.0186) (0.0272,-1.1159) (0.4815,-1.0139) (0.8465,-0.7462) (1.0723,-0.3695)
(1.1386,0.0505) (1.0520,0.4522) (0.8393,0.7864) (0.5394,1.0214) (0.1948,1.1433) (-0.1548,1.1539)
(-0.4769,1.0667) (-0.7486,0.9024) (-0.9565,0.6846) (-1.0960,0.4367) (-1.1695,0.1792) (-1.1841,-0.0714)
(-1.1499,-0.3031) (-1.0781,-0.5082) (-0.9797,-0.6830) (-0.8651,-0.8267) (-0.7428,-0.9407) (-0.6200,-1.0280)
(-0.5020,-1.0923) (-0.3929,-1.1376) (-0.2954,-1.1680) (-0.2111,-1.1872) (-0.0854,-1.2043) (-0.0059,-1.2083)
(-0.0912,-1.2037) (-0.1439,-1.1979) (-0.2079,-1.1876) (-0.2823,-1.1712) (-0.3660,-1.1466) (-0.4573,-1.1120)
(-0.5545,-1.0654) (-0.6551,-1.0049) (-0.7565,-0.9289) (-0.8553,-0.8364) (-0.9480,-0.7266) (-1.0309,-0.5996)
(-1.0997,-0.4562) (-1.1505,-0.2981) (-1.1794,-0.1278) (-1.1830,0.0511) (-1.1583,0.2342) (-1.1034,0.4163)
(-1.0174,0.5916) (-0.9005,0.7537) (-0.7545,0.8964) (-0.5826,1.0135) (-0.3892,1.0995) (-0.1802,1.1495)
(0.0373,1.1602) (0.2556,1.1294) (0.4661,1.0568) (0.6605,0.9440) (0.8304,0.7944) (0.9685,0.6131)
(1.0684,0.4069) (1.1253,0.1841) (1.1363,-0.0464) (1.1004,-0.2748) (1.0188,-0.4915) (0.8947,-0.6870)
(0.7335,-0.8530) (0.5419,-0.9823) (0.3285,-1.0695) (0.1023,-1.1111) (-0.1268,-1.1054) (-0.3489,-1.0533)
(-0.5548,-0.9574) (-0.7358,-0.8224) (-0.8847,-0.6544) (-0.9959,-0.4611) (-1.0653,-0.2508) (-1.0909,-0.0325)
(-1.0726,0.1847) (-1.0121,0.3922) (-0.9127,0.5820) (-0.7793,0.7471) (-0.6179,0.8817) (-0.4354,0.9815)
(-0.2392,1.0438) (-0.0369,1.0674) (0.1639,1.0525) (0.3561,1.0010) (0.5333,0.9157) (0.6899,0.8007)
(0.8213,0.6609) (0.9241,0.5017) (0.9959,0.3290) (1.0356,0.1488) (1.0431,-0.0331) (1.0194,-0.2110)
(0.9665,-0.3800) (0.8869,-0.5354) (0.7841,-0.6733) (0.6617,-0.7907) (0.5239,-0.8852) (0.3750,-0.9552)
(0.2193,-1.0001) (0.0609,-1.0197) (-0.0962,-1.0146) (-0.2482,-0.9862) (-0.3919,-0.9359) (-0.5244,-0.8660)
(-0.6434,-0.7789) (-0.7468,-0.6772) (-0.8332,-0.5637) (-0.9017,-0.4413) (-0.9518,-0.3127) (-0.9833,-0.1808)
(-0.9966,-0.0481) (-0.9924,0.0830) (-0.9714,0.2102) (-0.9349,0.3315) (-0.8843,0.4452) (-0.8211,0.5499)
(-0.7468,0.6444) (-0.6632,0.7278) (-0.5719,0.7993) (-0.4746,0.8587) (-0.3730,0.9056) (-0.2686,0.9401)
(-0.1630,0.9623) (-0.0576,0.9727) (0.0465,0.9717) (0.1479,0.9599) (0.2458,0.9380) (0.3392,0.9068)
(0.4272,0.8671) (0.5094,0.8198) (0.5852,0.7657) (0.6541,0.7058) (0.7159,0.6409) (0.7704,0.5719)
(0.8176,0.4996) (0.8573,0.4248) (0.8897,0.3484) (0.9149,0.2709) (0.9332,0.1931) (0.9446,0.1155)
(0.9497,0.0388) (0.9486,-0.0366) (0.9417,-0.1102) (0.9293,-0.1817) (0.9120,-0.2506) (0.8900,-0.3168)
(0.8637,-0.3799) (0.8336,-0.4398) (0.8000,-0.4963) (0.7633,-0.5492) (0.7240,-0.5986) (0.6822,-0.6443)
(0.6385,-0.6864) (0.5930,-0.7247) (0.5462,-0.7595) (0.4983,-0.7906) (0.4004,-0.8424) (0.3013,-0.8809)
(0.2518,-0.8954) (0.1538,-0.9157) (0.1057,-0.9217) (0.0117,-0.9261) (-0.0338,-0.9248) (-0.1217,-0.9159)
(-0.1639,-0.9086) (-0.2445,-0.8888) (-0.2829,-0.8767) (-0.3554,-0.8484) (-0.4540,-0.7979) (-0.5128,-0.7600)
(-0.5663,-0.7196) (-0.6146,-0.6773) (-0.6580,-0.6338) (-0.6966,-0.5895) (-0.7464,-0.5225) (-0.7746,-0.4781)
(-0.8100,-0.4124) (-0.8295,-0.3696) (-0.8533,-0.3075) (-0.8713,-0.2481) (-0.8843,-0.1917) (-0.8954,-0.1216)
(-0.9006,-0.0574) (-0.9014,0.0009) (-0.8988,0.0536) (-0.8924,0.1118) (-0.8816,0.1716) (-0.8674,0.2288)
(-0.8491,0.2856) (-0.8269,0.3411) (-0.8033,0.3895) (-0.8338,0.3186) (-0.8565,0.2530) (-0.8745,0.1836)
(-0.8867,0.1154) (-0.8936,0.0449) (-0.8949,-0.0266) (-0.8905,-0.0984) (-0.8808,-0.1667) (-0.8659,-0.2341)
(-0.8449,-0.3029) (-0.8185,-0.3698) (-0.7869,-0.4343) (-0.7502,-0.4960) (-0.7088,-0.5546) (-0.6629,-0.6096)
(-0.6129,-0.6607) (-0.5590,-0.7076) (-0.5016,-0.7501) (-0.4411,-0.7878) (-0.3779,-0.8206) (-0.3124,-0.8484)
(-0.2450,-0.8708) (-0.1762,-0.8879) (-0.1033,-0.8999) (-0.0328,-0.9058) (0.0408,-0.9061) (0.1112,-0.9007)
(0.1838,-0.8894) (0.2523,-0.8730) (0.3220,-0.8504) (0.3869,-0.8236) (0.4520,-0.7904) (0.5141,-0.7522)
(0.5729,-0.7092) (0.6280,-0.6617) (0.6791,-0.6100) (0.7259,-0.5545) (0.7680,-0.4956) (0.8053,-0.4336)
(0.8387,-0.3664) (0.8654,-0.2996) (0.8875,-0.2284) (0.9036,-0.1562) (0.9137,-0.0840) (0.9181,-0.0103)
(0.9166,0.0622) (0.9091,0.1350) (0.8962,0.2033) (0.9101,0.1057) (0.9142,0.0093) (0.9085,-0.0848)
(0.8924,-0.1814) (0.8683,-0.2692) (0.8360,-0.3530) (0.7895,-0.4436) (0.7374,-0.5228) (0.6706,-0.6034)
(0.6050,-0.6670) (0.5274,-0.7278) (0.4608,-0.7701) (0.4122,-0.7961) (0.3602,-0.8199) (0.2757,-0.8504)
(0.1838,-0.8732) (0.0848,-0.8865) (-0.0204,-0.8885) (-0.0935,-0.8825) (-0.2062,-0.8611) (-0.2825,-0.8377)
(-0.3589,-0.8064) (-0.3969,-0.7876) (-0.4716,-0.7435) (-0.5439,-0.6904) (-0.6125,-0.6281) (-0.6760,-0.5565)
(-0.7330,-0.4757) (-0.7819,-0.3862) (-0.8028,-0.3383) (-0.8364,-0.2368) (-0.8488,-0.1834) (-0.8578,-0.1286)
(-0.8634,-0.0724) (-0.8653,-0.0151) (-0.8633,0.0431) (-0.8573,0.1019) (-0.8471,0.1610) (-0.8326,0.2201)
(-0.8136,0.2789) (-0.7901,0.3371) (-0.7620,0.3941) (-0.7292,0.4498) (-0.6917,0.5035) (-0.6496,0.5550)
(-0.6030,0.6036) (-0.5519,0.6491) (-0.4965,0.6909) (-0.4371,0.7285) (-0.3738,0.7614) (-0.3071,0.7893)
(-0.2372,0.8117) (-0.1648,0.8281) (-0.0901,0.8381) (-0.0138,0.8415) (0.0635,0.8378) (0.1411,0.8269)
(0.2183,0.8084) (0.2945,0.7824) (0.3686,0.7486) (0.4401,0.7072) (0.5078,0.6583) (0.5711,0.6022)
(0.6290,0.5390) (0.6807,0.4693) (0.7252,0.3937) (0.7618,0.3128) (0.7898,0.2274) (0.8085,0.1384)
(0.8172,0.0469) (0.8156,-0.0461) (0.8031,-0.1393) (0.7797,-0.2315) (0.7453,-0.3212) (0.7000,-0.4071)
(0.6441,-0.4878) (0.5781,-0.5618) (0.5027,-0.6278) (0.4189,-0.6843) (0.3277,-0.7303) (0.2304,-0.7645)
(0.1286,-0.7861) (0.0239,-0.7942) (-0.0818,-0.7883) (-0.1868,-0.7681) (-0.2888,-0.7337) (-0.3860,-0.6852)
(-0.4762,-0.6232) (-0.5575,-0.5487) (-0.6279,-0.4628) (-0.6858,-0.3671) (-0.7297,-0.2634) (-0.7581,-0.1537)
(-0.7703,-0.0403) (-0.7655,0.0742) (-0.7436,0.1874) (-0.7047,0.2966) (-0.6495,0.3990) (-0.5790,0.4923)
(-0.4947,0.5739) (-0.3984,0.6417) (-0.2925,0.6939) (-0.1793,0.7289) (-0.0619,0.7457) (0.0570,0.7437)
(0.1741,0.7228) (0.2864,0.6834) (0.3911,0.6266) (0.4851,0.5538) (0.5661,0.4668) (0.6319,0.3681)
(0.6808,0.2604) (0.7116,0.1465) (0.7235,0.0297) (0.7164,-0.0870) (0.6907,-0.2004) (0.6475,-0.3075)
(0.5881,-0.4056) (0.5145,-0.4922) (0.4288,-0.5654) (0.3337,-0.6236) (0.2320,-0.6657) (0.1263,-0.6912)
(0.0194,-0.7000) (-0.0858,-0.6927) (-0.1870,-0.6702) (-0.2820,-0.6337) (-0.3689,-0.5848) (-0.4461,-0.5255)
(-0.5127,-0.4577) (-0.5678,-0.3835) (-0.6114,-0.3051) (-0.6433,-0.2243) (-0.6642,-0.1432) (-0.6747,-0.0633)
(-0.6758,0.0138) (-0.6687,0.0870) (-0.6546,0.1554) (-0.6349,0.2181) (-0.6109,0.2749) (-0.5840,0.3255)
(-0.5556,0.3698) (-0.4987,0.4404) (-0.4485,0.4892) (-0.3916,0.5337) (-0.4409,0.4955) (-0.4959,0.4428)
(-0.5287,0.4049) (-0.5632,0.3577) (-0.5975,0.3002) (-0.6291,0.2314) (-0.6550,0.1509) (-0.6716,0.0586)
(-0.6749,-0.0444) (-0.6607,-0.1560) (-0.6245,-0.2728) (-0.5627,-0.3895) (-0.4724,-0.4993) (-0.3529,-0.5936)
(-0.2059,-0.6628) (-0.0362,-0.6968) (0.1470,-0.6860) (0.3308,-0.6233) (0.4985,-0.5055) (0.6310,-0.3350)
(0.7087,-0.1220) (0.7147,0.1157) (0.6382,0.3524) (0.4783,0.5572) (0.2465,0.6975) (-0.0315,0.7447)
(-0.3175,0.6808) (-0.5650,0.5041) (-0.7267,0.2336) (-0.7644,-0.0902) (-0.6589,-0.4102) (-0.4187,-0.6614)
(-0.0825,-0.7853) (0.2840,-0.7442) (0.6000,-0.5345) (0.7874,-0.1932) (0.7917,0.2062) (0.5994,0.5676)
(0.2478,0.7953) (-0.1797,0.8213) (-0.5717,0.6269) (-0.8176,0.2544) (-0.8407,-0.2000) (-0.6239,-0.6095)
(-0.2199,-0.8523) (0.2591,-0.8497) (0.6723,-0.5930) (0.8919,-0.1512) (0.8445,0.3466) (0.5368,0.7486)
(0.0570,0.9277) (-0.4498,0.8228) (-0.8264,0.4605) (-0.9530,-0.0513) (-0.7861,-0.5557) (-0.3734,-0.8963)
(0.1603,-0.9660) (0.6524,-0.7412) (0.9529,-0.2886) (0.9706,0.2562) (0.6999,0.7308) (0.2211,0.9957)
(-0.3259,0.9749) (-0.7846,0.6764) (-1.0269,0.1866) (-0.9890,-0.3574) (-0.6850,-0.8079) (-0.1999,-1.0479)
(0.3378,-1.0199) (0.7920,-0.7368) (1.0539,-0.2745) (1.0668,0.2524) (0.8355,0.7206) (0.4198,1.0279)
(-0.0841,1.1140) (-0.5680,0.9698) (-0.9359,0.6340) (-1.1226,0.1798) (-1.1023,-0.3031) (-0.8894,-0.7280)
(-0.5305,-1.0264) (-0.0918,-1.1576) (0.3544,-1.1119) (0.7427,-0.9073) (1.0235,-0.5832) (1.1678,-0.1904)
(1.1683,0.2174) (1.0364,0.5915) (0.7976,0.8940) (0.4858,1.1002) (0.1376,1.1993) (-0.2122,1.1927)
(-0.5343,1.0918) (-0.8067,0.9145) (-1.0155,0.6820) (-1.1540,0.4164) (-1.2225,0.1381) (-1.2261,-0.1354)
(-1.1734,-0.3905) (-1.0751,-0.6172) (-0.9423,-0.8098) (-0.7860,-0.9656) (-0.6163,-1.0846) (-0.4416,-1.1691)
(-0.2690,-1.2227) (-0.1036,-1.2496) (0.0507,-1.2546) (0.1915,-1.2427) (0.3175,-1.2181) (0.4283,-1.1852)
(0.5239,-1.1474) (0.6051,-1.1079) (0.6728,-1.0693) (0.7714,-1.0021) (0.8481,-0.9396) (0.7903,-0.9875)
(0.7112,-1.0445) (0.6581,-1.0778) (0.5954,-1.1127) (0.5230,-1.1475) (0.4406,-1.1805) (0.3482,-1.2097)
(0.2463,-1.2332) (0.1353,-1.2489) (0.0161,-1.2547) (-0.1099,-1.2485) (-0.2411,-1.2283) (-0.3755,-1.1923)
(-0.5105,-1.1392) (-0.6433,-1.0677) (-0.7708,-0.9773) (-0.8895,-0.8678) (-0.9958,-0.7400) (-1.0864,-0.5950)
(-1.1575,-0.4348) (-1.2062,-0.2622) (-1.2295,-0.0805) (-1.2253,0.1062) (-1.1920,0.2933) (-1.1290,0.4759)
(-1.0365,0.6488) (-0.9158,0.8066) (-0.7693,0.9442) (-0.6002,1.0569) (-0.4128,1.1405) (-0.2122,1.1916)
(-0.0043,1.2078) (0.2046,1.1877) (0.4081,1.1312) (0.5994,1.0395) (0.7722,0.9150) (0.9206,0.7613)
(1.0395,0.5831) (1.1248,0.3862) (1.1733,0.1769) (1.1832,-0.0377) (1.1542,-0.2506) (1.0872,-0.4545)
(0.9845,-0.6427) (0.8496,-0.8087) (0.6872,-0.9472) (0.5029,-1.0536) (0.3031,-1.1247) (0.0946,-1.1582)
(-0.1157,-1.1536) (-0.3206,-1.1114) (-0.5137,-1.0334) (-0.6886,-0.9227) (-0.8401,-0.7833) (-0.9636,-0.6203)
(-1.0556,-0.4393) (-1.1138,-0.2462) (-1.1371,-0.0474) (-1.1254,0.1509) (-1.0798,0.3427) (-1.0025,0.5221)
(-0.8964,0.6843) (-0.7654,0.8247) (-0.6139,0.9399) (-0.4469,1.0271) (-0.2693,1.0847) (-0.0864,1.1118)
(0.0966,1.1085) (0.2747,1.0758) (0.4434,1.0153) (0.5985,0.9294) (0.7365,0.8212) (0.8544,0.6940)
(0.9498,0.5516) (1.0213,0.3980) (1.0678,0.2371) (1.0891,0.0729) (1.0855,-0.0906) (1.0580,-0.2498)
(1.0079,-0.4013) (0.9372,-0.5421) (0.8480,-0.6697) (0.7429,-0.7817) (0.6246,-0.8766) (0.4959,-0.9530)
(0.3596,-1.0101) (0.2188,-1.0476) (0.0761,-1.0654) (-0.0658,-1.0641) (-0.2044,-1.0444) (-0.3373,-1.0073)
(-0.4627,-0.9541) (-0.5786,-0.8863) (-0.6835,-0.8057) (-0.7764,-0.7139) (-0.8561,-0.6129) (-0.9220,-0.5046)
(-0.9738,-0.3908) (-1.0112,-0.2734) (-1.0343,-0.1542) (-1.0435,-0.0349) (-1.0391,0.0829) (-1.0217,0.1977)
(-0.9923,0.3083) (-0.9515,0.4134) (-0.9004,0.5120) (-0.8401,0.6032) (-0.7716,0.6863) (-0.6960,0.7608)
(-0.6145,0.8261) (-0.5282,0.8821) (-0.4381,0.9284) (-0.3454,0.9652) (-0.2511,0.9925) (-0.1561,1.0103)
(-0.0613,1.0191) (0.0324,1.0190) (0.1242,1.0106) (0.2134,0.9942) (0.2995,0.9703) (0.3819,0.9396)
(0.4600,0.9024) (0.5335,0.8595) (0.6021,0.8114) (0.6654,0.7587) (0.7234,0.7019) (0.7757,0.6417)
(0.8224,0.5786) (0.8635,0.5131) (0.8988,0.4459) (0.9284,0.3773) (0.9526,0.3078) (0.9712,0.2379)
(0.9846,0.1681) (0.9929,0.0986) (0.9963,0.0299) (0.9950,-0.0378) (0.9893,-0.1041) (0.9793,-0.1688)
(0.9654,-0.2316) (0.9477,-0.2924) (0.9266,-0.3509) (0.9023,-0.4071) (0.8751,-0.4608) (0.8452,-0.5118)
(0.7784,-0.6057) (0.7420,-0.6485) (0.6642,-0.7257) (0.5814,-0.7915) (0.5386,-0.8203) (0.4511,-0.8697)
(0.4068,-0.8905) (0.3177,-0.9245) (0.2732,-0.9378) (0.1849,-0.9577) (0.1413,-0.9644) (0.0558,-0.9717)
(0.0140,-0.9726) (-0.0673,-0.9691) (-0.1828,-0.9522) (-0.2550,-0.9342) (-0.3232,-0.9116) (-0.3872,-0.8852)
(-0.4469,-0.8553) (-0.5025,-0.8227) (-0.5538,-0.7879) (-0.6010,-0.7512) (-0.6443,-0.7132) (-0.6838,-0.6741)
(-0.7363,-0.6144) (-0.7669,-0.5743) (-0.8071,-0.5142) (-0.8407,-0.4548) (-0.8685,-0.3967) (-0.8910,-0.3403)
(-0.9139,-0.2683) (-0.9265,-0.2170) (-0.9382,-0.1524) (-0.9460,-0.0780) (-0.9480,-0.0107) (-0.9449,0.0611)
(-0.9346,0.1425) (-0.9188,0.2167) (-0.8982,0.2861) (-0.8720,0.3541) (-0.8427,0.4145) (-0.8763,0.3375)
(-0.9016,0.2641) (-0.9211,0.1879) (-0.9339,0.1121) (-0.9406,0.0340) (-0.9408,-0.0449) (-0.9343,-0.1238)
(-0.9213,-0.2017) (-0.9018,-0.2782) (-0.8760,-0.3527) (-0.8442,-0.4245) (-0.8067,-0.4933) (-0.7637,-0.5586)
(-0.7139,-0.6219) (-0.6609,-0.6788) (-0.6016,-0.7327) (-0.5403,-0.7797) (-0.4733,-0.8228) (-0.4032,-0.8601)
(-0.3303,-0.8912) (-0.2554,-0.9162) (-0.1789,-0.9348) (-0.1013,-0.9469) (-0.0207,-0.9527) (0.0573,-0.9518)
(0.1372,-0.9443) (0.2160,-0.9300) (0.2931,-0.9094) (0.3679,-0.8824) (0.4400,-0.8494) (0.5089,-0.8108)
(0.5742,-0.7667) (0.6262,-0.7255) (0.6768,-0.6793) (0.7238,-0.6298) (0.7671,-0.5772) (0.8064,-0.5218)
(0.8416,-0.4640) (0.8725,-0.4040) (0.8999,-0.3401) (0.9219,-0.2770) (0.9398,-0.2107) (0.9528,-0.1440)
(0.9611,-0.0756) (0.9646,-0.0067) (0.9631,0.0622) (0.9565,0.1311) (0.9454,0.1943) (0.9576,0.0977)
(0.9608,0.0036) (0.9549,-0.0896) (0.9402,-0.1812) (0.9174,-0.2686) (0.8856,-0.3557) (0.8460,-0.4384)
(0.7926,-0.5257) (0.7336,-0.6028) (0.6737,-0.6670) (0.6028,-0.7296) (0.5200,-0.7888) (0.4447,-0.8319)
(0.3610,-0.8699) (0.2689,-0.9009) (0.1686,-0.9232) (0.0608,-0.9347) (-0.0245,-0.9350) (-0.1128,-0.9270)
(-0.2036,-0.9098) (-0.2956,-0.8825) (-0.3879,-0.8443) (-0.4788,-0.7943) (-0.5378,-0.7541) (-0.6226,-0.6832)
(-0.6758,-0.6289) (-0.7488,-0.5366) (-0.7918,-0.4681) (-0.8295,-0.3943) (-0.8461,-0.3555) (-0.8743,-0.2743)
(-0.8952,-0.1888) (-0.9079,-0.0996) (-0.9118,-0.0073) (-0.9102,0.0396) (-0.8995,0.1346) (-0.8782,0.2300)
(-0.8635,0.2776) (-0.8256,0.3714) (-0.7763,0.4625) (-0.7473,0.5064) (-0.6807,0.5902) (-0.6028,0.6671)
(-0.5597,0.7024) (-0.5141,0.7353) (-0.4660,0.7656) (-0.4155,0.7930) (-0.3627,0.8174) (-0.3079,0.8385)
(-0.2513,0.8562) (-0.1929,0.8701) (-0.1332,0.8802) (-0.0722,0.8863) (-0.0104,0.8881) (0.0521,0.8856)
(0.1149,0.8785) (0.1776,0.8669) (0.2400,0.8506) (0.3016,0.8296) (0.3621,0.8038) (0.4210,0.7733)
(0.4781,0.7380) (0.5328,0.6981) (0.5847,0.6536) (0.6335,0.6047) (0.6787,0.5517) (0.7198,0.4946)
(0.7566,0.4338) (0.7886,0.3697) (0.8154,0.3025) (0.8367,0.2326) (0.8521,0.1606) (0.8615,0.0869)
(0.8644,0.0119) (0.8609,-0.0637) (0.8505,-0.1393) (0.8334,-0.2144) (0.8094,-0.2882) (0.7785,-0.3602)
(0.7409,-0.4296) (0.6966,-0.4957) (0.6460,-0.5580) (0.5892,-0.6157) (0.5268,-0.6681) (0.4590,-0.7146)
(0.3865,-0.7546) (0.3098,-0.7876) (0.2297,-0.8130) (0.1468,-0.8305) (0.0620,-0.8395) (-0.0240,-0.8400)
(-0.1101,-0.8315) (-0.1954,-0.8141) (-0.2791,-0.7876) (-0.3600,-0.7523) (-0.4373,-0.7083) (-0.5098,-0.6560)
(-0.5767,-0.5958) (-0.6370,-0.5283) (-0.6898,-0.4541) (-0.7344,-0.3741) (-0.7700,-0.2892) (-0.7960,-0.2003)
(-0.8119,-0.1086) (-0.8173,-0.0152) (-0.8119,0.0787) (-0.7956,0.1718) (-0.7686,0.2627) (-0.7309,0.3503)
(-0.6829,0.4331) (-0.6253,0.5100) (-0.5587,0.5797) (-0.4839,0.6412) (-0.4020,0.6934) (-0.3142,0.7354)
(-0.2216,0.7665) (-0.1256,0.7860) (-0.0277,0.7937) (0.0705,0.7891) (0.1676,0.7724) (0.2621,0.7437)
(0.3523,0.7034) (0.4368,0.6520) (0.5143,0.5903) (0.5833,0.5193) (0.6428,0.4401) (0.6918,0.3541)
(0.7294,0.2626) (0.7551,0.1671) (0.7683,0.0693) (0.7690,-0.0293) (0.7570,-0.1269) (0.7328,-0.2220)
(0.6967,-0.3129) (0.6495,-0.3982) (0.5920,-0.4764) (0.5253,-0.5465) (0.4507,-0.6071) (0.3694,-0.6576)
(0.2828,-0.6971) (0.1926,-0.7253) (0.1002,-0.7418) (0.0072,-0.7467) (-0.0849,-0.7400) (-0.1747,-0.7222)
(-0.2608,-0.6938) (-0.3419,-0.6555) (-0.4170,-0.6083) (-0.4851,-0.5532) (-0.5454,-0.4912) (-0.5973,-0.4236)
(-0.6404,-0.3515) (-0.6745,-0.2762) (-0.6994,-0.1989) (-0.7154,-0.1207) (-0.7226,-0.0428) (-0.7215,0.0337)
(-0.7126,0.1081) (-0.6965,0.1794) (-0.6739,0.2469) (-0.6456,0.3102) (-0.6124,0.3687) (-0.5752,0.4221)
(-0.5347,0.4703) (-0.4918,0.5132) (-0.4473,0.5509) (-0.4019,0.5834) (-0.3564,0.6109) (-0.3113,0.6339)
(-0.2672,0.6526) (-0.1841,0.6788) (-0.1104,0.6929) (-0.0225,0.6994) (0.0556,0.6957) (0.0079,0.6988)
(-0.0431,0.6985) (-0.1133,0.6921) (-0.2021,0.6735) (-0.2528,0.6573) (-0.3070,0.6352) (-0.3640,0.6059)
(-0.4226,0.5684) (-0.4814,0.5216) (-0.5389,0.4645) (-0.5928,0.3966) (-0.6408,0.3174) (-0.6803,0.2271)
(-0.7081,0.1262) (-0.7214,0.0162) (-0.7169,-0.1006) (-0.6919,-0.2213) (-0.6440,-0.3417) (-0.5717,-0.4568)
(-0.4746,-0.5608) (-0.3535,-0.6474) (-0.2112,-0.7100) (-0.0524,-0.7421) (0.1163,-0.7382) (0.2860,-0.6941)
(0.4464,-0.6080) (0.5859,-0.4809) (0.6927,-0.3170) (0.7555,-0.1247) (0.7651,0.0842) (0.7157,0.2944)
(0.6059,0.4882) (0.4401,0.6470) (0.2288,0.7529) (-0.0112,0.7914) (-0.2582,0.7531) (-0.4866,0.6362)
(-0.6702,0.4474) (-0.7849,0.2029) (-0.8126,-0.0724) (-0.7439,-0.3472) (-0.5813,-0.5871) (-0.3398,-0.7588)
(-0.0470,-0.8355) (0.2601,-0.8011) (0.5392,-0.6543) (0.7484,-0.4102) (0.8533,-0.0998) (0.8329,0.2332)
(0.6843,0.5384) (0.4251,0.7666) (0.0921,0.8777) (-0.2634,0.8486) (-0.5830,0.6785) (-0.8115,0.3908)
(-0.9063,0.0304) (-0.8463,-0.3425) (-0.6370,-0.6627) (-0.3108,-0.8717) (0.0770,-0.9285) (0.4578,-0.8187)
(0.7620,-0.5578) (0.9315,-0.1902) (0.9318,0.2185) (0.7592,0.5932) (0.4425,0.8631) (0.0384,0.9756)
(-0.3786,0.9069) (-0.7304,0.6671) (-0.9497,0.2990) (-0.9936,-0.1299) (-0.8519,-0.5396) (-0.5495,-0.8532)
(-0.1414,-1.0114) (0.2971,-0.9838) (0.6852,-0.7744) (0.9514,-0.4211) (1.0466,0.0119) (0.9537,0.4464)
(0.6894,0.8043) (0.3010,1.0221) (-0.1427,1.0622) (-0.5644,0.9183) (-0.8916,0.6165) (-1.0699,0.2091)
(-1.0707,-0.2349) (-0.8959,-0.6419) (-0.5760,-0.9466) (-0.1639,-1.1019) (0.2745,-1.0857) (0.6714,-0.9034)
(0.9680,-0.5856) (1.1224,-0.1819) (1.1154,0.2478) (0.9518,0.6421) (0.6580,0.9476) (0.2768,1.1255)
(-0.1392,1.1560) (-0.5359,1.0396) (-0.8647,0.7953) (-1.0879,0.4568) (-1.1831,0.0672) (-1.1440,-0.3275)
(-0.9800,-0.6835) (-0.7136,-0.9642) (-0.3766,-1.1439) (-0.0057,-1.2089) (0.3620,-1.1582) (0.6925,-1.0019)
(0.9579,-0.7592) (1.1390,-0.4553) (1.2251,-0.1185) (1.2146,0.2227) (1.1140,0.5421) (0.9357,0.8179)
(0.6971,1.0335) (0.4177,1.1785) (0.1179,1.2484) (-0.1829,1.2442) (-0.4672,1.1712) (-0.7210,1.0386)
(-0.9333,0.8578) (-1.0971,0.6413) (-1.2087,0.4022) (-1.2676,0.1528) (-1.2761,-0.0956) (-1.2383,-0.3335)
(-1.1601,-0.5529) (-1.0481,-0.7482) (-0.9093,-0.9153) (-0.7509,-1.0521) (-0.5797,-1.1578) (-0.4017,-1.2333)
(-0.2224,-1.2800) (-0.0463,-1.3003) (0.1229,-1.2973) (0.2825,-1.2740) (0.4304,-1.2337) (0.5653,-1.1798)
(0.6866,-1.1154) (0.7941,-1.0435) (0.8881,-0.9665) (0.9693,-0.8870) (1.0385,-0.8068) (1.0966,-0.7278)
(1.1449,-0.6513) (1.1843,-0.5785) (1.2162,-0.5103) (1.2613,-0.3904) (1.2880,-0.2952) (1.3119,-0.1691)
(1.2929,-0.2735) (1.2722,-0.3539) (1.2389,-0.4537) (1.1884,-0.5696) (1.1554,-0.6322) (1.1165,-0.6971)
(1.0710,-0.7635) (1.0187,-0.8305) (0.9590,-0.8973) (0.8916,-0.9628) (0.8165,-1.0259) (0.7333,-1.0854)
(0.6424,-1.1402) (0.5438,-1.1890) (0.4379,-1.2306) (0.3254,-1.2636) (0.2069,-1.2869) (0.0835,-1.2993)
(-0.0438,-1.2998) (-0.1735,-1.2874) (-0.3042,-1.2614) (-0.4341,-1.2211) (-0.5615,-1.1662) (-0.6845,-1.0966)
(-0.8011,-1.0124) (-0.9093,-0.9142) (-1.0070,-0.8025) (-1.0923,-0.6786) (-1.1634,-0.5437) (-1.2185,-0.3995)
(-1.2563,-0.2480) (-1.2754,-0.0913) (-1.2750,0.0682) (-1.2544,0.2278) (-1.2135,0.3848) (-1.1523,0.5365)
(-1.0715,0.6802) (-0.9721,0.8130) (-0.8554,0.9323) (-0.7232,1.0358) (-0.5778,1.1212) (-0.4215,1.1866)
(-0.2572,1.2307) (-0.0878,1.2521) (0.0834,1.2504) (0.2532,1.2253) (0.4183,1.1770) (0.5755,1.1063)
(0.7217,1.0145) (0.8538,0.9032) (0.9693,0.7746) (1.0659,0.6311) (1.1415,0.4757) (1.1947,0.3112)
(1.2244,0.1411) (1.2300,-0.0313) (1.2115,-0.2025) (1.1693,-0.3692) (1.1043,-0.5281) (1.0180,-0.6760)
(0.9122,-0.8100) (0.7890,-0.9277) (0.6511,-1.0267) (0.5012,-1.1054) (0.3424,-1.1622) (0.1779,-1.1964)
(0.0109,-1.2074) (-0.1553,-1.1954) (-0.3175,-1.1607) (-0.4728,-1.1044) (-0.6181,-1.0277) (-0.7510,-0.9324)
(-0.8691,-0.8205) (-0.9704,-0.6943) (-1.0532,-0.5564) (-1.1165,-0.4095) (-1.1592,-0.2563) (-1.1810,-0.0997)
(-1.1818,0.0573) (-1.1620,0.2121) (-1.1223,0.3620) (-1.0638,0.5044) (-0.9877,0.6371) (-0.8958,0.7580)
(-0.7898,0.8653) (-0.6718,0.9574) (-0.5440,1.0332) (-0.4087,1.0918) (-0.2682,1.1326) (-0.1247,1.1554)
(0.0192,1.1601) (0.1616,1.1471) (0.3001,1.1170) (0.4328,1.0706) (0.5579,1.0090) (0.6737,0.9334)
(0.7787,0.8454) (0.8718,0.7463) (0.9518,0.6380) (1.0181,0.5221) (1.0700,0.4003) (1.1071,0.2745)
(1.1295,0.1465) (1.1371,0.0180) (1.1303,-0.1094) (1.1095,-0.2341) (1.0754,-0.3545) (1.0286,-0.4694)
(0.9702,-0.5774) (0.9011,-0.6776) (0.8224,-0.7688) (0.7354,-0.8504) (0.6411,-0.9216) (0.5410,-0.9819)
(0.4361,-1.0311) (0.3279,-1.0688) (0.2175,-1.0951) (0.1062,-1.1099) (-0.0049,-1.1135) (-0.1147,-1.1061)
(-0.2221,-1.0881) (-0.3262,-1.0601) (-0.4260,-1.0225) (-0.5207,-0.9760) (-0.6097,-0.9214) (-0.6922,-0.8593)
(-0.7679,-0.7905) (-0.8361,-0.7158) (-0.8965,-0.6361) (-0.9490,-0.5522) (-0.9932,-0.4649) (-1.0291,-0.3750)
(-1.0567,-0.2832) (-1.0759,-0.1905) (-1.0870,-0.0975) (-1.0901,-0.0049) (-1.0854,0.0866) (-1.0732,0.1764)
(-1.0538,0.2639) (-1.0277,0.3485) (-0.9951,0.4298) (-0.9565,0.5074) (-0.9124,0.5808) (-0.8632,0.6497)
(-0.8094,0.7138) (-0.7515,0.7730) (-0.6900,0.8269) (-0.6253,0.8754) (-0.5579,0.9185) (-0.4884,0.9560)
(-0.4172,0.9880) (-0.3446,1.0145) (-0.2712,1.0354) (-0.1974,1.0509) (-0.1236,1.0610) (-0.0501,1.0660)
(0.0227,1.0659) (0.0945,1.0609) (0.1650,1.0513) (0.2338,1.0371) (0.3007,1.0187) (0.3656,0.9962)
(0.4281,0.9700) (0.4881,0.9401) (0.5454,0.9070) (0.5999,0.8708) (0.6514,0.8318) (0.6998,0.7902)
(0.7452,0.7464) (0.7873,0.7004) (0.8262,0.6527) (0.8618,0.6034) (0.8941,0.5527) (0.9489,0.4483)
(0.9714,0.3949) (1.0069,0.2869) (1.0301,0.1784) (1.0372,0.1244) (1.0429,0.0176) (1.0380,-0.0865)
(1.0317,-0.1373) (1.0122,-0.2359) (0.9992,-0.2835) (0.9672,-0.3748) (0.9483,-0.4184) (0.9057,-0.5012)
(0.8821,-0.5404) (0.8309,-0.6141) (0.8035,-0.6485) (0.7455,-0.7125) (0.7152,-0.7421) (0.6522,-0.7964)
(0.5869,-0.8443) (0.5197,-0.8859) (0.4169,-0.9368) (0.3478,-0.9634) (0.2788,-0.9844) (0.2103,-1.0002)
(0.1427,-1.0111) (0.0762,-1.0172) (0.0113,-1.0191) (-0.0520,-1.0168) (-0.1134,-1.0109) (-0.1727,-1.0015)
(-0.2576,-0.9818) (-0.3113,-0.9652) (-0.3873,-0.9359) (-0.4350,-0.9139) (-0.5020,-0.8775) (-0.5635,-0.8380)
(-0.6198,-0.7959) (-0.6709,-0.7520) (-0.7170,-0.7067) (-0.7713,-0.6450) (-0.8178,-0.5828) (-0.8573,-0.5209)
(-0.8903,-0.4598) (-0.9235,-0.3856) (-0.9488,-0.3143) (-0.9705,-0.2334) (-0.9844,-0.1580) (-0.9926,-0.0775)
(-0.9945,-0.0047) (-0.9901,0.0776) (-0.9795,0.1553) (-0.9630,0.2316) (-0.9409,0.3049) (-0.9126,0.3773)
(-0.8807,0.4422) (-0.9236,0.3438) (-0.9545,0.2478) (-0.9759,0.1464) (-0.9866,0.0446) (-0.9866,-0.0583)
(-0.9761,-0.1603) (-0.9546,-0.2619) (-0.9230,-0.3598) (-0.8809,-0.4549) (-0.8296,-0.5443) (-0.7687,-0.6286)
(-0.7000,-0.7053) (-0.6231,-0.7751) (-0.5402,-0.8360) (-0.4507,-0.8882) (-0.3557,-0.9312) (-0.2577,-0.9637)
(-0.1562,-0.9861) (-0.0542,-0.9977) (0.0491,-0.9987) (0.1525,-0.9890) (0.2530,-0.9689) (0.3530,-0.9380)
(0.4479,-0.8974) (0.5385,-0.8470) (0.6235,-0.7875) (0.7021,-0.7194) (0.7732,-0.6436) (0.8362,-0.5607)
(0.8902,-0.4719) (0.9347,-0.3782) (0.9691,-0.2810)
};
\draw[ochre,line width=1.7pt] plot coordinates {
(0.8370,-0.6121) (0.8695,-0.5664) (0.9135,-0.4949) (0.9395,-0.4454) (0.9734,-0.3688) (0.9925,-0.3164)
(1.0158,-0.2362) (1.0277,-0.1819) (1.0401,-0.0995) (1.0447,-0.0442) (1.0461,0.0389) (1.0434,0.0941)
(1.0338,0.1764) (1.0239,0.2307) (1.0037,0.3108) (0.9773,0.3890) (0.9449,0.4647) (0.9202,0.5136)
(0.8784,0.5843) (0.8476,0.6294) (0.7972,0.6939) (0.7609,0.7345) (0.7028,0.7918) (0.6407,0.8444)
(0.5748,0.8919) (0.5290,0.9206) (0.4578,0.9593) (0.4089,0.9819) (0.3337,1.0111) (0.2825,1.0274)
(0.2045,1.0468) (0.1254,1.0604) (0.0457,1.0679) (-0.0075,1.0696) (-0.0872,1.0671) (-0.1663,1.0588)
(-0.2444,1.0447) (-0.2957,1.0321) (-0.3712,1.0085) (-0.4446,0.9796) (-0.5154,0.9455) (-0.5611,0.9199)
(-0.6271,0.8776) (-0.6896,0.8308) (-0.7485,0.7797) (-0.7855,0.7434) (-0.8376,0.6859) (-0.8853,0.6249)
(-0.9284,0.5609) (-0.9545,0.5167) (-0.9896,0.4483) (-1.0197,0.3779) (-1.0447,0.3057) (-1.0585,0.2568)
(-1.0748,0.1825) (-1.0859,0.1075) (-1.0918,0.0322) (-1.0928,-0.0181) (-1.0900,-0.0932) (-1.0820,-0.1678)
(-1.0690,-0.2414) (-1.0511,-0.3137) (-1.0285,-0.3844) (-1.0011,-0.4533) (-0.9693,-0.5199) (-0.9333,-0.5840)
(-0.8932,-0.6454) (-0.8492,-0.7037) (-0.8017,-0.7589) (-0.7507,-0.8106) (-0.6967,-0.8587) (-0.6399,-0.9030)
(-0.5602,-0.9560) (-0.4979,-0.9910) (-0.4336,-1.0217) (-0.3678,-1.0482) (-0.2780,-1.0768) (-0.2096,-1.0932)
(-0.1405,-1.1051) (-0.0711,-1.1127) (0.0215,-1.1160) (0.0906,-1.1134) (0.1592,-1.1066) (0.2270,-1.0956)
(0.3156,-1.0747) (0.3805,-1.0544) (0.4645,-1.0215) (0.5253,-0.9926) (0.6032,-0.9487) (0.6588,-0.9120)
(0.7292,-0.8584) (0.7788,-0.8148) (0.8405,-0.7527) (0.8833,-0.7034) (0.9355,-0.6343) (0.9710,-0.5802)
(1.0131,-0.5055) (1.0408,-0.4479) (1.0724,-0.3692) (1.0921,-0.3091) (1.1130,-0.2279) (1.1246,-0.1665)
(1.1349,-0.0842) (1.1390,-0.0020) (1.1373,0.0798) (1.1322,0.1406) (1.1204,0.2206) (1.1032,0.2990)
(1.0806,0.3754) (1.0531,0.4496) (1.0207,0.5212) (0.9837,0.5899) (0.9425,0.6555) (0.8973,0.7176)
(0.8485,0.7762) (0.7963,0.8311) (0.7410,0.8819) (0.6830,0.9288) (0.6226,0.9714) (0.5601,1.0098)
(0.4958,1.0439) (0.4301,1.0737) (0.3632,1.0991) (0.2954,1.1201) (0.2099,1.1404) (0.1412,1.1518)
(0.0554,1.1602) (-0.0128,1.1623) (-0.0972,1.1594) (-0.1638,1.1527) (-0.2454,1.1392) (-0.3250,1.1202)
(-0.4021,1.0960) (-0.4764,1.0669) (-0.5478,1.0332) (-0.6158,0.9953) (-0.6804,0.9535) (-0.7414,0.9081)
(-0.7985,0.8596) (-0.8518,0.8082) (-0.9104,0.7432) (-0.9549,0.6868) (-1.0028,0.6167) (-1.0449,0.5446)
(-1.0812,0.4710) (-1.1118,0.3964) (-1.1368,0.3213) (-1.1564,0.2460) (-1.1708,0.1711) (-1.1802,0.0967)
(-1.1852,0.0113) (-1.1846,-0.0605) (-1.1786,-0.1422) (-1.1673,-0.2213) (-1.1512,-0.2977) (-1.1308,-0.3709)
(-1.1025,-0.4506) (-1.0699,-0.5258) (-1.0333,-0.5964) (-0.9936,-0.6622) (-0.9457,-0.7306)
};
\node at (0,-1.60) {second image \(P(\Gamma_1)\)};
\end{scope}
\draw[->] (1.09,0)--(2.18,0) node[midway,above] {\(P\)};
\draw[->] (4.69,0)--(5.53,0) node[midway,above] {\(P\)};
\end{tikzpicture}
\caption{Two iterates of the Duffing time-one map in polar coordinates \((v,2\pi u)\), with \(n=16\), \(i=15\) and the rescaled coefficient \(p_{15}\) of Appendix~\ref{app:cusp}. The blue arc on \(v=8\) maps to \(\Gamma_1\) in \(10\pm0.85\). Its next image is gray, with the image of the orange subarc highlighted in \(12\pm0.85\). The selected images span \(1.704822\) and \(1.705176\) turns, respectively. Proposition~\ref{lem:cross-window} uses wider bands at high frequency.}\label{fig:window-crossing}
\end{figure}
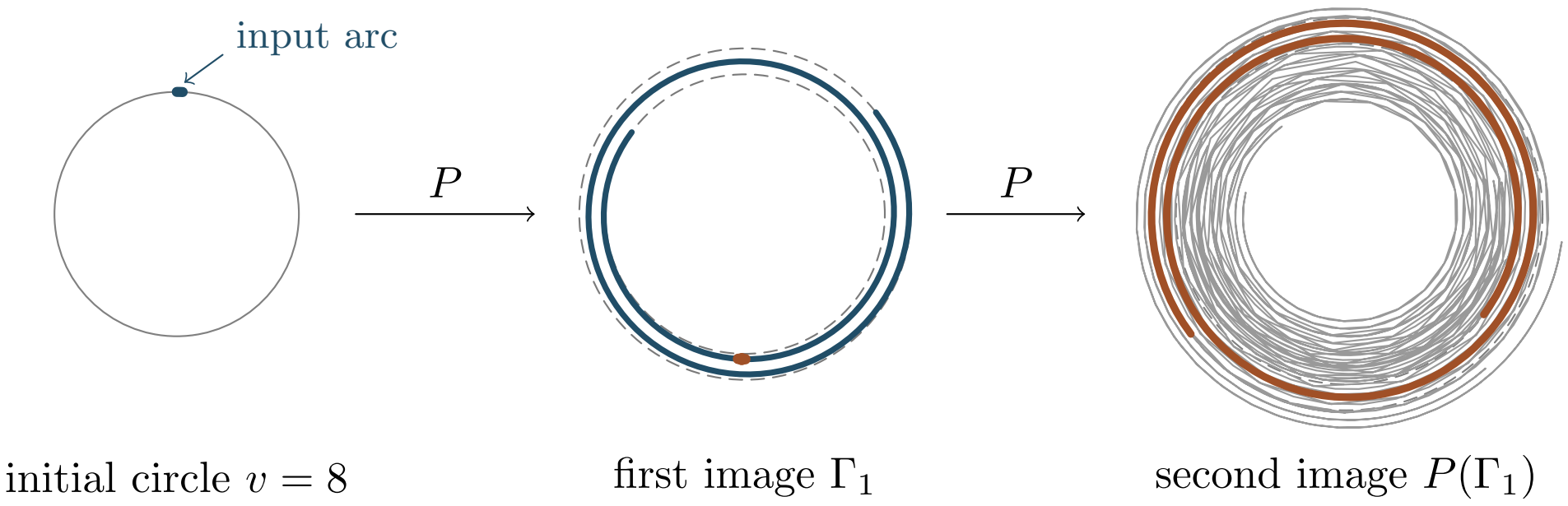

Take \(w=v\). Since \(m^e\to\infty\), the two signed increments in Proposition~\ref{p:cusp} give condition \textup{(a)} of Proposition~\ref{lem:cross-window} on the whole input band. The angular error is \(O(v^{-\eta})\), which gives \textup{(b)}. Thus the selected orbit satisfies \eqref{eq:arc-iterate}. Here \(|\dot\mu|\le C\mu^r\), \(r<1\), keeps the free frequency comparable to \(v\) between returns, and Lemma~\ref{p:cont} gives continuation. Figure~\ref{fig:window-crossing} follows an arc of the example through two returns.

\begin{lemma}[Opposite signs from one Fourier coefficient]\label{lem:two-signs}
If a continuous real periodic function \(P\) of mean zero has \(|\widehat P(k)|\ge L\) for some \(k\ne0\), then \(\max P\ge L/2\) and \(\min P\le-L/2\).
\end{lemma}
\begin{proof}
The circle has length one and \(L\le\int|P|=2\int P_+=2\int P_-\), where \(P_\pm\ge0\). Moreover \(\int P_+\le\max P\) and \(\int P_-\le-\min P\), which proves both inequalities.
\end{proof}

\begin{proof}[Proof of Proposition~\ref{p:cusp}]
The truncated estimate \eqref{eq:cusp-trunc} of Lemma~\ref{l:cusp-spectrum} and the smoothness and zero mean of \(f\) give \(\sup_t\|\Delta_t\|_{C^1_u}\le C v^e\). By \eqref{eq:cusp-main} any fixed nonzero Fourier coefficient \(f_k\) supplies \(|\widehat \Delta(k)|\ge c v^e\) at large \(v\). Lemma~\ref{lem:two-signs} gives extrema of opposite signs and size at least \(c'v^e\). Differentiating the terminal integral in \(v\) inserts the time factor \(s\); differentiating the prefactor costs \(1/v\). The time-moment estimate of Lemma~\ref{l:cusp-spectrum}, summed against the Fourier coefficients of \(f\), therefore gives
\[
 \|\partial_v\Delta(v,\cdot)\|_\infty
 \le C\big(v^{e-1}+v^{e-\delta}+v^{r-1}\big)=o(1).
\]

Split the period at \(T=v^{-d}\). On the first interval we compare the radial increment with \(\Delta_T\). On the second, the phase is nonstationary and the remaining increment is small. On \([0,1]\), \(\mu\asymp v\) for large \(v\) by \(|\dot\mu|\le C\mu^r\) and \(r<1\). For \(t\le T\), write \(\psi=\theta-vt\) and \(X=\sup_{t\le T}|\mu(t)-v|\). Then \(\int_0^T|\dot\psi|\dd t\le T(X+Cv^{r-1})\). Differentiating \(\Delta_t(v,\psi(t))\) along the perturbed orbit and using \(|\mu^r-v^r|\le Cv^{r-1}X\) gives
\[
 X\le Cv^e+Cv^{r-1}TX+Cv^e T(X+Cv^{r-1}).
\]
Since \(T(v^{r-1}+v^e)=o(1)\), the coefficient of \(X\) on the right is at most \(1/2\) for large \(v\). Hence \(X=O(v^e)\) and \(\sup_{t\le T}|\psi(t)-u|\le T(X+Cv^{r-1})=o(1)\). In the same chain rule the radial prefactor error is \(O(v^{r-1}TX)\), and the angular errors (including replacement of \(\psi(T)\) by \(u\)) are \(O(v^e T(X+v^{r-1}))\). Thus \(\mu(T)-v=\Delta_T(v,u)+O(v^{2e-d})\), uniformly in \(u\).

On \([T,1]\), \(\dot\theta\asymp v\) and \(|p'|\le C(1+T^{-b-1})=o(v)\). Differentiating the angular equation in \eqref{eq:single} therefore gives \(|\ddot\theta|\le Cv^r\). Put \(A=\mu^r\chi(t)t^a\) and \(\Psi=2\pi k\theta(t)\pm t^{-b}\). For \(k\ne0\), \(|\Psi'|\ge c|k|v\). On any subinterval \(J\subset[T,1]\), integration by parts gives
\[
 \left|\int_J A\e^{i\Psi}\dd t\right|
 \le C\frac{\|A\|_\infty+\|A'\|_1}{|k|v}
     +C\frac{\|A\|_\infty\|\Psi''\|_1}{(|k|v)^2}
 \le \frac C{|k|}(v^{r-1}+v^{2r-2}).
\]
Here \(\|A\|_\infty\le Cv^r\), \(\|A'\|_1\le C(v^r+v^{2r-1})\) by \(|\dot\mu|\le Cv^r\), and \(\|\Psi''\|_1\le C(|k|v^r+T^{-b-1})\). Summing against \(|f_k|\) gives \(o(1)\) uniformly in \(J\). The same bound with \(\mu=v\), \(\theta=u+vt\) controls the reference integral and proves the radial estimate.

For the angular estimate, the contribution of \(\mu-v_1\) is \(O(Tv^e)\) on the first interval and \(O(v^{r-1})\) on the second interval. The direct angular perturbation is \(O(v^{r-1})\). The initial angles realizing the two signs of \(\Delta(m,\cdot)\) work throughout \(|v-m|\le2\) at large \(m\), by the estimate on \(\partial_v\Delta\).
\end{proof}

For the numerical example, \(\delta=2/3\) and \(e=1/48\). Taking \(d=1/3\) gives \(\eta=1/8\). More generally the crossing argument only needs \(0<e<\delta\): choose \(e<d<\delta\) in the same estimates. Then the frequency error is \(O(v^{2e-d}+v^{r-1})=o(v^e)\), while the angle error is \(O(v^{e-d}+v^{r-1})=o(1)\).

\subsection{Escape below the low-degree integrability threshold}\label{s:lp-escape}
Fix \(2\le i\le1+n/2\), let \(r=(i-1)/n\) and \(q_i=(1-r)^{-1}\). For \(B>0\) and \(0<\delta<1/2\), extend the following coefficient periodically from \([0,1)\):
\begin{equation}\label{eq:lp-pulse}
 p(t)=B t^{r-1}\quad(0<t<\delta),\qquad p(t)=0\quad(t=0\ \text{or}\ \delta\le t<1).
\end{equation}
The Carath\'eodory flow is independent of the value assigned at \(t=0\). At incoming frequency \(v\), the window \(0<t<1/v\) contributes a radial factor \(v^r\int_0^{1/v}p(t)\dd t=B/r\) once \(v>1/\delta\). To determine the sign of the increment, we must also account for the angular dependence of the radial force.

\begin{prop}[Time-one map for the one-sided power singularity]\label{p:lp-return}
For fixed \(B,\delta\), the free frequency and the lifted angle satisfy, uniformly in \(u\) as \(v\to\infty\),
\begin{equation}\label{eq:lp-return}
 v_1=v+B G_r(u)+o(1),\qquad u_1=u+v_1+o(1),\qquad
 G_r(u)=\int_0^\infty s^{r-1} f(u+s)\dd s .
\end{equation}
The continuous periodic function \(G_r\) takes both positive and negative values.
\end{prop}

\begin{proof}[Proof of the low-degree case of Theorem~\ref{th:escape}]
Choose \(B\) with \(B\max G_r>32\) and \(B\min G_r<-32\). The angles attaining the minimum and maximum of \(G_r\) then give condition \textup{(a)} of Proposition~\ref{lem:cross-window} on every sufficiently high band. With \(w=v\), the uniform angular estimate in \eqref{eq:lp-return} gives \textup{(b)}. The proposition now gives \eqref{eq:arc-iterate}. The bound \(|\frac{\dd}{\dd t}\mu^{1-r}|\le C|p(t)|\) gives \(\mu/v\to1\) uniformly within each period. Lemma~\ref{p:cont} gives global continuation, hence an escaping point on every sufficiently large energy oval.

For \(\lambda\ge B\delta^{-1/q_i}\), the distribution function of \eqref{eq:lp-pulse} is \(|\{|p|>\lambda\}|=(B/\lambda)^{q_i}\). Thus \(p\in L^{q_i,\infty}\setminus L^{q_i}\). For \(1\le s<q_i\),
\[
 \|p\|_s=B(1-s/q_i)^{-1/s}\delta^{1/s-1/q_i}.
\]
Shrinking \(\delta\) at this fixed \(B\) makes the norm arbitrarily small. The limiting function \(G_r\) is independent of \(\delta\), although the required starting frequency may increase.
\end{proof}

\begin{proof}[Proof of Proposition~\ref{p:lp-return}]
Equation~\eqref{eq:single} gives \(|(\mu^{1-r})'|\le C|p(t)|\), so \(\mu/v\to1\) uniformly over one period. Fix \(H>1\) and put \(T=H/v\), with \(v>H/\delta\). We first take the high-frequency limit on this window and then let \(H\to\infty\). For \(0\le s\le H\) the radial equation gives \(|\mu(s/v)-v|\le C_B H^r\). Integrating the angular equation then gives \(\theta(s/v)=u+s+O_{B,H}(v^{-1})\). Changing variables in the radial equation yields
\[
 \mu(T)-v=B\int_0^H s^{r-1}f(u+s)\dd s+o_{B,H}(1)
\]
uniformly in the initial angle.

Let \(F\) be a bounded periodic primitive of \(f\). On \(T<t<\delta\) we have
\[
 \mu^r p f(\theta)=\mu^{r-1}p\,\frac{\dd}{\dd t}F(\theta)
                    -\mu^{2r-2}p^2 f(\theta)g(\theta).
\]
Integrate up to any \(t\le\delta\) by parts. The endpoints and the derivative of \(p\) contribute at most \(C v^{r-1}p(T)\), since \(p\) is positive and decreasing there. The derivative of \(\mu^{r-1}\) and the last term cost at most \(C v^{2r-2}\int_T^\delta p^2\). Using \(\int_T^\delta p^2\le p(T)\|p\|_1\) and free rotation after \(\delta\) gives
\[
 \sup_{T\le t\le1}|\mu(t)-\mu(T)|\le C_B H^{r-1}.
\]
Likewise \(\int_H^\infty s^{r-1}f(u+s)\dd s=O(H^{r-1})\) uniformly, by integration against \(F\). Since \(r<1\), both tails vanish as \(H\to\infty\), which gives the radial limit. For the angular estimate, \(\int_0^T|\mu-v_1|\dd t=o_{B,H}(1)\) and \(\int_T^1|\mu-v_1|\dd t\le 2C_B H^{r-1}\). The direct angular perturbation contributes \(O(v^{r-1}\|p\|_1)=o(1)\). This proves the shear formula.

Uniform convergence gives \(G_r\) mean zero. For \(k\ne0\), integrating first with the damping factor \(\exp(-\epsilon s)\) and then letting \(\epsilon\downarrow0\) gives
\[
 \widehat G_r(k)=\Gamma(r)(2\pi|k|)^{-r}
       \exp\!\bigl(i\,\operatorname{sgn}(k)\pi r/2\bigr)\widehat f(k).
\]
The bounded primitive controls the damped tails by \(O(H^{r-1})\) uniformly in \(\epsilon\). Since some \(\widehat f(k)\ne0\), the two signs follow.
\end{proof}

\subsection{The critical pulse and the H\"older cases of Theorem~\ref{th:escape}}\label{s:pulses}

Now fix \(1+n/2<i\le 2n\), \(r=(i-1)/n\) and \(\beta=r-1/2\). At a positive noninteger critical exponent we need a signed increment that stays large on every sufficiently high band. We arrange one resonant block at each incoming frequency. At \(\beta=1\) the same construction gives a coefficient in every \(C^\gamma\), \(0<\gamma<1\).

In \eqref{eq:single} choose positive harmonics \(k_1<k_2\) with \(f_{k_1}f_{k_2}\ne0\). Such a pair exists: otherwise \(X^{i+1}\) would be a constant plus a single sinusoid, whereas its zero at a simple zero of the displacement on the unperturbed oval has order \(i+1>2\). Set \(A=(k_2/k_1)^2>1\), \(N_j=A^j\), \(j\ge1\). During a pulse \(0<t<\tau<1/8\) let
\[
 \phi(t)=t+(A-1)t^2/(2\tau).
\]
Fix a real \(\chi\in C_c^\infty((0,1))\) such that \(\chi(s)=1\) whenever \(A^{1/8}\le 1+(A-1)s\le A^{7/8}\). For an amplitude \(B>0\), put
\begin{equation}\label{eq:pulse}
 p(t)=\frac{B}{\sqrt{\tau}}\,\chi(t/\tau)
              \sum_{j\ge1}N_j^{-\beta}\cos(2\pi N_j\phi(t)).
\end{equation}
Extend by zero up to time one and then by periodicity. The \(N_j\) need not be integers since each pulse vanishes near the time-period endpoints.

\begin{lemma}[Regularity and resonance of the pulse]\label{l:pulse}
For fixed \(B,\tau\), the coefficient \eqref{eq:pulse} belongs to \(C^\beta\) when \(\beta\ne1\), with \(C^\beta=C^{1,\beta-1}\) above one. At \(\beta=1\) its modulus of continuity is \(O(|h|\log(2/|h|))\). For each sufficiently large \(v\) there exist \(k\in\{k_1,k_2\}\) and a block \(N=N_j\) such that \(kv/N\in[A^{1/4},A^{3/4}]\).
\end{lemma}

The block amplitude, the width of the stationary phase region and the radial factor give
\begin{equation}\label{eq:balance}
 \frac B{\sqrt{\tau}}N_j^{-\beta}\sqrt{\frac{\tau}{N_j}}v^r
 \asymp B\qquad (N_j\asymp v).
\end{equation}

\begin{prop}[Critical return estimate]\label{p:kick}
Let \((v,u)\) and \((v_1,u_1)\) denote the free frequency and lifted angle at times zero and one for the pulse \eqref{eq:pulse}. There is a function \(\mathcal F\), with \(\mathcal F(v)/v\to1\) and \(\mathcal F'(v)\to1\), such that, for \(w=\mathcal F(v)\) and \(w_1=\mathcal F(v_1)\),

\begin{equation}\label{eq:kick}
 w_1=w+B G_v(u)+d_1,\qquad u_1=u+w_1+d_2 .
\end{equation}
Fix \(B>0\), choose \(\tau\) sufficiently small, and then take \(v\) large. The extrema and norms below are in the incoming angle \(u\):
\begin{align*}
 \max G_v&\ge c,\quad \min G_v\le-c,\quad \|G_v\|_{C^1}\le C,\\
 \limsup_{v\to\infty}\sup_{|h|\le 6}\|G_{v+h}-G_v\|_\infty
  &\le C\tau,\quad
 \limsup_{v\to\infty}\|d_1\|_\infty\le CB^2\tau,\quad
 \limsup_{v\to\infty}\|d_2\|_\infty\le CB\tau .
\end{align*}
The constants in these limiting bounds are independent of \(B,\tau\). The high-frequency cutoff for their validity may depend on both. During the pulse the frequency in the averaged coordinates stays within \(CB+o(1)\) of \(v\), and the physical free frequency is comparable to \(v\) throughout the period.
\end{prop}

\begin{proof}[Proof of the H\"older cases of Theorem~\ref{th:escape}]
Lemma~\ref{l:pulse} gives the required regularity, including all \(C^\gamma\), \(0<\gamma<1\), when \(\beta=1\). Put \(v_m=\mathcal F^{-1}(m)\) for a large annulus center \(m\). Since \(\mathcal F'\ge2/3\) on a high-frequency half-line, \(|w-m|\le2\) implies \(|v-v_m|\le3\). The averaging coordinates agree with the free ones near \(t=0\) for every \(v\), so fixing \(u\) fixes the same physical initial angle. Proposition~\ref{p:kick}, applied at \(v\) to the true return and at \(v_m\) to the variation of \(G\), gives
\[
 \limsup_{m\to\infty}\;\sup_{\substack{|w-m|\le2\\ u\in\T}}
 \big|w_1-w-BG_{v_m}(u)\big|\le C(B^2+B)\tau .
\]
The two terms bound \(d_1\) and \(B(G_v-G_{v_m})\), respectively. The supremum of the absolute shear error over the same band has limit superior at most \(CB\tau\).

Choose \(B\) with \(Bc/2>32\). Then choose \(\tau\) sufficiently small for Proposition~\ref{p:kick} and such that \(C(B^2+B)\tau<Bc/4\) and \(CB\tau<1/16\). For all sufficiently large \(m\) the two errors are then less than \(Bc/2\) and \(1/8\), respectively. Choose \(a_m,b_m\) at a minimum and a maximum of \(G_{v_m}\), with lifts \(a_m<b_m<a_m+1\). Throughout \(|w-m|\le2\) we have
\[
 w_1-w<-Bc/2<-30\quad(u=a_m),\qquad
 w_1-w>Bc/2>30\quad(u=b_m).
\]
Thus the angles chosen at the center satisfy condition \textup{(a)} of Proposition~\ref{lem:cross-window} throughout the input band. The uniform shear bound above gives \textup{(b)}.

By \eqref{eq:arc-iterate} the selected orbit has \(W_j\to\infty\). Since \(\mathcal F(v)/v\to1\), its incoming free frequencies also tend to infinity. Proposition~\ref{p:kick} keeps the physical frequency comparable to the incoming value throughout each period, so \(E(t)\to\infty\) as \(t\to+\infty\).

It remains to extend the orbit in negative time. For \(i\le n+1\) use the integrable-coefficient case of Lemma~\ref{p:cont}. For \(i>n+1\) that lemma requires \(\sigma\ge r-1=\beta-1/2\). Take \(\sigma=\beta\) if \(\beta<1\), any \(1/2<\sigma<1\) if \(\beta=1\), and \(\sigma=1\) if \(\beta>1\).
\end{proof}

\begin{proof}[Proof of Lemma~\ref{l:pulse}]
For \(0<\beta\le1\), the block at \(N_j\) has supremum norm \(O_{B,\tau}(N_j^{-\beta})\) and first derivative \(O_{B,\tau}(N_j^{1-\beta})\). For \(0<|h|<1/2\), splitting the first difference at \(N_j=|h|^{-1}\) gives
\[
 |p(t+h)-p(t)|\le C_{B,\tau}
 \left(|h|\sum_{N_j\le|h|^{-1}}N_j^{1-\beta}
       +\sum_{N_j>|h|^{-1}}N_j^{-\beta}\right).
\]
For \(\beta<1\) both terms are \(O(|h|^\beta)\). At \(\beta=1\) the first sum counts \(O(\log(2/|h|))\) blocks. For \(1<\beta<3/2\), the differentiated series converges uniformly; the same estimate for its first difference, with exponent \(\beta-1\), gives \(p\in C^{1,\beta-1}\).

For a fixed incoming frequency \(v\), a harmonic of the oscillator samples the phase difference \(kvt-N_j\phi(t)\). Its derivative vanishes when \(kv/N_j=\phi'(t)\). The fractional parts of \(\log_A(k_1v)\) and \(\log_A(k_2v)\) differ by \(1/2\). One of the two thus lies in the middle half of the unit interval. For that harmonic, the corresponding integer \(j\) is uniquely determined by \(kv/N_j\in[A^{1/4},A^{3/4}]\), and the stationary point is uniformly interior to the plateau of \(\chi\). This choice of the two harmonics and the block ratio thus gives an interior stationary point for every large \(v\). The other blocks at the selected harmonic are nonstationary on the support.
\end{proof}

\subsection{The time-one map of the critical pulse}\label{s:kick}

To verify the conditions of Proposition~\ref{lem:cross-window} for the critical pulse, we need two estimates for the reference orbit. Control of the reference integral up to each time in the pulse bounds the error along the perturbed orbit. Comparing the responses at the end of the pulse at nearby incoming frequencies lets us use the same two angles throughout the annulus. In the coordinates of Lemma~\ref{l:normal}, Lemma~\ref{l:response} obtains both signs from the stationary term in Lemma~\ref{l:block} and the zero-mean argument of Lemma~\ref{lem:two-signs}. At fixed \(v\), differentiation in the action controls the error along a perturbed orbit. Differentiation of the full terminal response with respect to \(v\) compares neighboring incoming frequencies. All limits below take \(v\to\infty\) with \(B,\tau\) fixed.

Choose \(b_0\in C_c^\infty([0,\infty))\) equal to one on \([0,1]\) and zero on \([2,\infty)\). Split the series in \eqref{eq:pulse} using \(b_0(N_j/\Lambda)\) and \(1-b_0(N_j/\Lambda)\), with \(\Lambda=v^{3/4}\), and call the resulting coefficients \(p_L,p_H\). Put
\[
 \epsilon=v^{r-2},\quad a=\Lambda/v,\quad
 L_\beta=1+\sum_{N_j\le2\Lambda}N_j^{1-\beta},\quad d=\epsilon L_\beta .
\]
The geometric sum \(L_\beta\) is comparable to \(\Lambda^{1-\beta}\), \(1+\log\Lambda\), or \(1\), according as \(\beta<1,\ \beta=1,\ \beta>1\). In particular \(d=o(1)\): for \(\beta<1\), the exponent of \(v\) is \(r-2+3(3/2-r)/4=r/4-7/8<0\); the other cases follow from \(r<2\).

Let \(J_v\) be the free action at frequency \(v\), and use \(y=I/J_v\) and Hamiltonian \(H/J_v\). The scaled free Hamiltonian is \(v h_0(y)\), where \(h_0'(1)=1\) and \(h_0''>0\) on a fixed neighborhood of \(1\). The full scaled Hamiltonian before any transformation is
\begin{equation}\label{eq:r2scaled}
 v\{h_0(y)+\epsilon p_L D(y,\theta)\}
       +v^{r-1}p_H D(y,\theta).
\end{equation}
The smooth function \(D\) includes the constant from \(J_v\) and is independent of \(v\). All coordinates below agree with the free ones outside the pulse.

On a compact action interval, \(U=O_m(b)\) means that
\[
 \sup_{j+\ell+|\alpha|\le m}
 \big\|v^j\Lambda^{-\ell}\partial_v^j\partial_t^\ell
               \partial_{y,\theta}^{\alpha}U\big\|_\infty\le C_m b .
\]
For the transformed high coefficient we use no positive time derivatives of \(p_H\). In the other estimates a fixed \(m\) is arbitrary and constants may depend on \(B,\tau,m\).

\begin{lemma}[Averaging with an incoming frequency parameter]\label{l:normal}
On a fixed smaller shell there are canonical coordinates, equal to the original ones outside the pulse, in which the Hamiltonian is
\[
 E_4(y,t)+V_4(y,\theta,t)+v^{r-1}p_H(t)D_v(y,\theta,t).
\]
Here \(D_v\) is the transform of \(D\). At each fixed derivative order the following bounds hold.
\begin{align}
 V_4&=O_m(d/v),&
 E_4-vh_0&=O_m(v\epsilon+d),&
 \partial_t(E_4-vh_0)&=O_m(vd+\Lambda d),\label{eq:r2avg}\\
 D_v-D&=O_m(\epsilon+d/v),&
 \partial_t(D_v-D)&=O_m(d+\Lambda d/v).\label{eq:r2amp}
\end{align}
\end{lemma}

In the final coordinates set \(\mu=v h_0'(y)\). The frequency at the incoming point \(y=1\) is \(v\). For this orbit define
\[
 \Omega_v(\mu,t)=\partial_y E_4(y,t),\qquad
 \Phi(v,t)=\int_0^t\Omega_v(v,s)\dd s,\qquad
 \mathcal F(v)=\Phi(v,1).
\]
At the incoming action, \(\Omega_v(v,t)=E_{4,y}(1,t)\). Differentiating \eqref{eq:r2avg} in Lemma~\ref{l:normal} gives
\begin{align}
 \partial_\mu\Omega_v&=1+O(\epsilon+d/v),&
 \frac{\mathrm d}{\mathrm dv}\Omega_v(v,t)&=1+O(\epsilon+d/v),\label{eq:r2omega}\\
 \Omega_v(v,t)-v&=O(v\epsilon+d),&
 \partial_t\Omega_v(v,t)&=o(v).\nonumber
\end{align}
In the first derivative \(v\) is held fixed and \(\partial_\mu=(v h_0'')^{-1}\partial_y\); in the second \(y=1\) is held fixed. In particular \(\mathcal F'=1+o(1)\). The bound \(\mathcal F(v)-v=O(v\epsilon+d)\) allows a growing phase shift when \(r>1\). Passing to \(w=\mathcal F(v)\) incorporates this shift in the twist and changes bounded frequency increments by a factor \(1+o(1)\). On the pulse \(\sup|\partial_v\Phi|+\int_0^\tau|\partial_t\partial_v\Phi|\dd t\le C\tau\), with \(C\) absolute for all sufficiently large \(v\).

Write \(y=(h_0')^{-1}(\mu/v)\) on this shell. The high-frequency radial force is \(F_H(\mu,\theta,t)=v^r p_H(t) f_v(y,\theta,t)\), where \(f_v=-h_0''\,\partial_\theta D_v\). Its angular mean is zero. Denote the remaining radial force by \(R_\mu\) and the full angular perturbation after subtracting \(\Omega_v\) by \(R_\theta\). Then \(R_\mu=O(d)\), and the low-frequency part of \(R_\theta\) is \(O(d/v)\). The high-frequency part of the angular perturbation and \(\partial_\mu F_H\) are bounded pointwise by
\begin{equation}\label{eq:r2small}
 C_{B,\tau}v^{r-1}\Lambda^{-\beta}
 =C_{B,\tau}v^{r/4-5/8}=o(1).
\end{equation}
Define at \(y=1\)
\[
 \Delta_{\rm H}(v,u,t)=v^r\int_0^t p_H(s)f_v(1,u+\Phi(v,s),s)\dd s,
 \qquad G_v(u)=\Delta_{\rm H}(v,u,\tau)/B .
\]

\begin{lemma}[Signed response of the reference orbit]\label{l:response}
For fixed \(B>0\) and sufficiently short \(\tau\), the following estimates hold as \(v\to\infty\), with limiting constants independent of \(B,\tau\). 
\begin{align}
 \sup_{t\le\tau}\|\Delta_{\rm H}(v,\cdot,t)\|_{C^1}&\le CB+o(1),&
 \sup_{t\le\tau}\|\partial_v \Delta_{\rm H}(v,\cdot,t)\|_\infty
        &\le CB\tau+o(1),\label{eq:r2primitive}\\
 \max G_v&\ge c,&\min G_v&\le-c .\nonumber
\end{align}
\end{lemma}

\begin{proof}[Proof of Proposition~\ref{p:kick} from the two lemmas]
Use the coordinates of Lemma~\ref{l:normal}. On \(0\le t\le\tau\), set
\[
 \psi(t)=\theta(t)-\Phi(v,t),\qquad
 r_\mu(t)=\mu(t)-v-\Delta_{\rm H}(v,\psi(t),t),\qquad
 X_t=\sup_{s\le t}|\mu(s)-v|.
\]
The angular error is \(\psi(t)-u\), and \(r_\mu\) is the radial error after subtracting the reference integral. Both start at zero. We estimate them in terms of the largest frequency excursion \(X_t\). At fixed \(\psi\), the time derivative of \(\Delta_{\rm H}\) is \(F_H(v,\psi+\Phi(v,t),t)\). Along the perturbed orbit \(\psi+\Phi=\theta\), so the exact error equations are
\begin{equation}\label{eq:pulse-orbit-error}
\begin{aligned}
 \dot\psi&=\Omega_v(\mu,t)-\Omega_v(v,t)+R_\theta,\\
 \dot r_\mu&=F_H(\mu,\theta,t)-F_H(v,\theta,t)+R_\mu
       -\partial_u\Delta_{\rm H}(v,\psi,t)\,\dot\psi .
\end{aligned}
\end{equation}
Both radial forces are evaluated at the actual angle. Up to the first exit from the shell, put \(P_t=\int_0^t|\dot\psi(s)|\dd s\). By \eqref{eq:r2omega} and \eqref{eq:r2small}, \(P_t\le 2\tau X_t+o(1)\). Integrating the second equation in \eqref{eq:pulse-orbit-error} and using \eqref{eq:r2primitive} gives
\[
 \sup_{s\le t}|r_\mu(s)|\le o(1)(1+X_t)+(CB+o(1))P_t .
\]
The first two radial terms use \(\|\partial_\mu F_H\|_\infty+\|R_\mu\|_\infty=o(1)\). Substituting the bound for \(P_t\) and using \(X_t\le CB+o(1)+\sup_{s\le t}|r_\mu(s)|\) gives
\[
 \bigl(1-2CB\tau-o(1)\bigr)X_t\le CB+o(1).
\]
Choose \(\tau\) with \(2CB\tau<1/4\), then \(v\) large enough that the factor on the left exceeds \(1/2\). Thus \(X_t\le C'B+o(1)\) uniformly in the initial angle. The shell boundary is at distance comparable to \(v\), so the bound holds up to \(t=\tau\). The coordinate changes displace the scaled action by \(O(\epsilon+d/v)=o(1)\), and the physical free frequency stays comparable to \(v\).

At \(t=\tau\) the coordinates are free again. Now \(P_\tau\le CB\tau+o(1)\). The chain-rule term in \(r_\mu\) and the error from replacing \(\psi(\tau)\) by \(u\) in the terminal primitive are each bounded by \((CB+o(1))P_\tau\). Hence
\[
 |v_1-v-BG_v(u)|\le 2(CB+o(1))P_\tau+o(1)
                  \le C'B^2\tau+o(1).
\]
Write \(e_{\mathcal F}=\mathcal F(v_1)-\mathcal F(v)-(v_1-v)\). By \(\mathcal F'=1+o(1)\) and \(|v_1-v|\le X_\tau=O(B)+o(1)\), we have \(e_{\mathcal F}=o(1)\) uniformly in \(u\). Free rotation over the remaining time \(1-\tau\) gives the exact identity
\[
 u_1-u-w_1=\psi(\tau)-u-\tau(v_1-v)-e_{\mathcal F} .
\]
Thus the change to \(w\) contributes only \(e_{\mathcal F}\) to the radial error, and the shear error is bounded by \(P_\tau+\tau X_\tau+|e_{\mathcal F}|\le CB\tau+o(1)\).

Finally, the estimate at \(t=\tau\) for \(\partial_v\Delta_{\rm H}\) in Lemma~\ref{l:response} gives
\[
 \sup_{|h|\le6}\|G_{v+h}-G_v\|_\infty
 \le \frac6B\sup_{|z-v|\le6}\|\partial_z\Delta_{\rm H}(z,\cdot,\tau)\|_\infty
 \le C\tau+o(1).
\]
Here \(B,\tau\) are already fixed. The estimate compares the full responses even when the resonant block changes between the two frequencies.

\end{proof}

\subsubsection{Averaging the low-frequency Hamiltonian}
\begin{proof}[Proof of Lemma~\ref{l:normal}]
Product estimates follow from Leibniz's rule. The geometric sum and the smooth cutoff give
\[
 p_L=O_m(1),\qquad \partial_t p_L=O_m(L_\beta),\qquad
 |v^j\partial_v^j p_H|\le C_j\Lambda^{-\beta}.
\]
Indeed a block with \(\ell\) time derivatives costs at most \(C_\ell N_j^\ell\); any positive number of cutoff derivatives in \(v\), multiplied by the corresponding power of \(v\), costs a bounded factor supported on \(N_j\asymp\Lambda\). This includes derivatives of the moving splitting scale.

Freeze \(\zeta=\epsilon p_L\) in \(h_0+\zeta D\), using the one-dimensional action construction preceding \eqref{eq:K}, now on a fixed interval about \(y=1\). More explicitly, solve for the action on each energy oval as a graph over \(\theta\), invert its angular mean and integrate the zero-mean difference in \(\theta\). The energy graph has derivative in action bounded away from zero, so the resulting generating correction \(W(y,\theta,\zeta)\) and the new energy \(h(y,\zeta)\) are smooth on a common slightly smaller interval. At \(\zeta=0\) one has \(W=0,\ h=h_0\). Substitution of \(\zeta(v,t)\) adds \(W_\zeta\epsilon\partial_t p_L\) composed with the inverse angle map. Denote the low-frequency Hamiltonian by \(E_0(y,t)+V_0(y,\theta,t)\). The chain rule gives, with the same bounds after parameter differentiation in the above norm,
\[
 E_0-vh_0=O_m(v\epsilon),\qquad
 \partial_t(E_0-vh_0)=O_m(vd),\qquad V_0=O_m(d).
\]
The frozen canonical map differs from the identity by \(O_m(\epsilon)\), and its ordinary time derivative is \(O_m(d)\).

Each averaging step absorbs the angular mean into the integrable part and reduces the remainder from order \(b\) to order \(ab\), where \(a=\Lambda/v\). Since \(a^4=v^{-1}\), four steps reduce the initial remainder of order \(d\) to order \(d/v\). To prove the one-step estimate, write the low-frequency Hamiltonian as \(E(y,t)+V(y,\theta,t)\), with \(E=O_m(v)\), \(E_y\ge c_0v\), and \(V=O_m(b)\), \(b\le C d\). In this paragraph old and new angular variables are denoted by \(\theta,\Theta\), respectively. Define a zero-mean periodic \(S(Y,\theta,t)\) by
\[
 S_\theta=-\frac{V(Y,\theta,t)-\langle V\rangle(Y,t)}{E_y(Y,t)}.
\]
Use \(Y\theta+S\) as a type-two generating function, so \(y=Y+S_\theta\) and \(\Theta=\theta+S_Y\). Integration in \(\theta\) is bounded at each fixed derivative order. For the denominator \(H=E_y\), differentiating \(H H^{-1}=1\) gives, for \(|\alpha|>0\),
\[
 \partial^\alpha H^{-1}
 =-H^{-1}\sum_{0<\gamma\le\alpha}\binom{\alpha}{\gamma}
       (\partial^\gamma H)\partial^{\alpha-\gamma}H^{-1}.
\]
Here derivatives act on \((v,t,Y,\theta)\). The weight \(v^{\alpha_v}\Lambda^{-\alpha_t}\) splits between the two factors. Since \(H=O_{m-1}(v)\) and \(H\ge c_0v\), induction on \(|\alpha|\) gives \(H^{-1}=O_{m-1}(v^{-1})\), and hence \(S=O_{m-1}(b/v)\). The inverse angle map exists for large \(v\). Its Jacobian denominator is \(1+S_{Y\theta}\), and implicit differentiation gives displacement \(O_{m-2}(b/v)\), with ordinary time derivative \(O_{m-3}(\Lambda b/v)\). We may take all suprema on a slightly smaller fixed action interval. After four such restrictions the interval still contains \(1\).

Write \(s=S_\theta(Y,\theta,t)\). Before composing with the inverse angle, the new remainder after subtracting \(E(Y,t)+\langle V\rangle(Y,t)\) is exactly
\begin{equation}\label{eq:r2step}
 s^2\int_0^1(1-\xi)E_{yy}(Y+\xi s,t)\dd\xi
 +s\int_0^1V_y(Y+\xi s,\theta,t)\dd\xi+S_t .
\end{equation}
For each \(m\ge4\), the first two terms after composition are \(O_{m-3}(b^2/v)\) and the third is \(O_{m-3}(\Lambda b/v)\). Indeed each differentiation of the composed coordinates introduces a bounded factor in the weighted norm, by the chain rule and the inverse-angle estimate; a time derivative costs \(\Lambda\), and a \(v\) derivative gains \(v^{-1}\). Thus the new remainder is \(O_{m-3}(ab)\). There is no regularity loss in \(p_H\) because these transformations are computed from the low-frequency Hamiltonian alone.

To keep track of derivative orders, fix \(m\ge4\), put \(m_j=m+3(4-j)\), and start with \(V_0=O_{m_0}(d)\). With \(E_{j+1}=E_j+\langle V_j\rangle\), formula \eqref{eq:r2step} gives the induction
\[
 V_j=O_{m_j}(da^j)
 \ \Longrightarrow\
 V_{j+1}=O_{m_j-3}\!\left(\frac{(da^j)^2+\Lambda da^j}{v}\right)
       =O_{m_{j+1}}(da^{j+1}),\qquad 0\le j<4 .
\]
Here \(da^j\le\Lambda\) for large \(v\). The four mean terms change \(E_{0,y}\) by \(O(d\sum_{j=0}^3a^j)=o(v)\), so the lower bound for \(E_y\) persists at every step. Thus \(V_4=O_m(da^4)=O_m(d/v)\).

Summing the four angular means gives the bounds on \(E_4\) in \eqref{eq:r2avg}. For \eqref{eq:r2amp}, composing the five maps adds \(O_m(\epsilon+\sum_j da^j/v)\) to the displacement. Differentiating the composition once in time adds \(O_m(d+\sum_j\Lambda da^j/v)\). These estimates apply also after \(v\partial_v\) and after any fixed number of angular derivatives. At times where the pulse vanishes in a neighborhood, all five changes are the identity and \(E_4=vh_0\). Thus different choices of the incoming parameter use the same physical coordinates at the two ends of the period.
\end{proof}

\subsubsection{Frequency estimates for the reference displacement}
\begin{proof}[Proof of Lemma~\ref{l:response}]
Let \(f_{v,k}(t)\) be the \(k\)th Fourier coefficient of \(\theta\mapsto f_v(1,\theta,t)\). Use the amplitude norm
\(\|b\|_*=\|b\|_\infty+\int_0^\tau|b'(s)|\dd s\).
At \(y=1\), the free angular factor is \(f=-h_0''(1)D_\theta(1,\cdot)\). By \eqref{eq:r2amp} and angular integration by parts, for each fixed \(l\),
\[
 \|f_{v,k}-f_k\|_*+\|v\partial_v f_{v,k}\|_*
 \le o_{B,\tau}(1)(1+|k|)^{-l}.
\]
Indeed the ordinary time derivative costs \(O(d+\Lambda d/v)=o(1)\), also after \(v\partial_v\). Thus the limiting amplitude bounds depend only on \(f\) and the fixed cutoff, since \(\|\chi(\cdot/\tau)\|_* = \|\chi\|_\infty+\|\chi'\|_1\).

Fix \(k\ne0\) and write \(N=N_j\). Integration by parts extends the bounds of Lemma~\ref{l:block} to a variable amplitude, with its \(\|\cdot\|_*\) norm as an additional factor, uniformly in the upper endpoint. For the difference phase the three ranges give the following bounds, with the decaying angular coefficient omitted:
\[
\begin{array}{ll}
 \Lambda<N\le |k|v/(2A):&
 C_{B,\tau}\dfrac{v^{r-1}}{|k|}\displaystyle\sum_{N>\Lambda}N^{-\beta}
 \ \le C_{B,\tau}\dfrac{v^{r-1}\Lambda^{-\beta}}{|k|},\\[5pt]
 |k|v/(2A)<N<2|k|v:&
 \dfrac{CB}{\sqrt\tau}\,v^r N^{-\beta}\sqrt{\dfrac{\tau}{N}}
 \ \le CB|k|^{-r}\quad\text{per block},\\[5pt]
 N\ge 2|k|v:&
 C_{B,\tau}\,v^r\displaystyle\sum_{N\ge2|k|v}N^{-\beta-1}
 \ \le C_{B,\tau}\,v^r(|k|v)^{-\beta-1}.
\end{array}
\]
All sums are over the geometric sequence. The first bound tends to zero by \eqref{eq:r2small}, and the last uses \(r-\beta-1=-1/2\). The middle range contains a uniformly bounded number of blocks, and its estimate uses \(r=\beta+1/2\). The sum phase satisfies the nonstationary estimate in all three ranges. Summation against the angular coefficients gives the first bound of \eqref{eq:r2primitive}; one angle derivative contributes \(2\pi ik\), absorbed by the same Fourier decay.

For the parameter derivative, differentiate the full sum defining \(\Delta_{\rm H}\). On compact \(v\)-intervals this is justified by \(\sum_jN_j^{-\beta}<\infty\) and the rapid angular Fourier decay. The prefactor and differentiated amplitude cost \(O_{B,\tau}(v^{-1})\) times the preceding bounds. Differentiating \(1-b_0(N/\Lambda)\) costs \(O(v^{-1})\) on \(\Lambda\le N\le2\Lambda\), in the first range for all large \(v\). These terms tend to zero. Only differentiation of the phase can contribute in the limit. It inserts \(2\pi i k\partial_v\Phi\), with \(\|\partial_v\Phi\|_*\le4\tau\) since \(|\partial_t\partial_v\Phi|\le2\) and \(\partial_v\Phi(v,0)=0\). In the middle range the sum is therefore bounded by \(CB\tau+o(1)\), after absorbing the extra \(|k|\) in the angular decay. The other two ranges still tend to zero. This proves \eqref{eq:r2primitive} for every truncation time.

For the lower bound, project \(G_v\) onto the harmonic \(k\in\{k_1,k_2\}\) selected by Lemma~\ref{l:pulse}, and denote its selected block by \(N\). The ratio \(kv/N\) lies in \([A^{1/4},A^{3/4}]\). Since \(\Omega_v(v,t)/v\to1\) uniformly, the stationary point for the actual reference phase lies on the plateau \(\chi=1\). Every other block \(N'\) at this harmonic has \(kv/N'\le A^{-1/4}\) or \(kv/N'\ge A^{5/4}\). This fixed gap from \([1,A]\) persists for the perturbed phase. The nonstationary terms from the finitely many comparable blocks are \(O_{B,\tau}(v^{-1/2})\), and the two outer ranges tend to zero by the preceding sums. Lemma~\ref{l:block} at \(t=\tau\), with the factor \(1/2\) from the cosine, now gives
\[
 |\widehat G_v(k)|=\frac{|f_k|}{2\sqrt{A-1}}(v/N)^r+o_{B,\tau}(1).
\]
The remainder is uniform over both choices of \(k\) and the indicated compact interval of ratios. The leading term is at least
\[
 L=\min_{k\in\{k_1,k_2\}}\frac{|f_k|}{2\sqrt{A-1}}
               \left(\frac{A^{1/4}}{k}\right)^r>0 .
\]
Thus \(|\widehat G_v(k)|\ge L/2\) for all sufficiently large \(v\). Since \(f_v\) is a real angular derivative times an action factor, \(G_v\) is real and has mean zero. Lemma~\ref{lem:two-signs} gives \(\max G_v\ge c\) and \(\min G_v\le-c\) with \(c=L/4\), independent of \(B\) and \(\tau\).

\end{proof}

\section{Regularity thresholds and alternative sufficient conditions}
\subsection{The classification in the Lebesgue, H\"older and Lipschitz scales}
Table~\ref{t:class} summarizes Theorems~\ref{th:bound} and~\ref{th:escape}. If the coefficient in each degree satisfies the condition in the middle column, every solution is bounded. Each example in the last column has only one nonzero coefficient.

\begin{table}[htbp]\centering\small
\caption{Boundedness and escape by degree, \(0\le i\le2n\). Escape means \(E(t)\to\infty\) as \(t\to+\infty\) along a global solution.}\label{t:class}
\renewcommand{\arraystretch}{1.23}
\begin{tabularx}{\linewidth}{@{}>{\raggedright\arraybackslash}p{.255\linewidth}>{\raggedright\arraybackslash}p{.335\linewidth}>{\raggedright\arraybackslash}X@{}}
\toprule Degree \(i\) & Sufficient for boundedness & At the boundary \\ \midrule
\(i=0,1\) & \(L^1\) & Bounded for integrable coefficients.\\
\(2\le i\le 1+n/2\) & \(L^{q_i}\), \(q_i=n/(n+1-i)\) & Bounded in strong \(L^{q_i}\). Escape in weak \(L^{q_i}\) and every lower \(L^s\), \(s\ge1\).\\
\(1+n/2<i\le n\) & \(C^\gamma\), \(\gamma>(i-1)/n-1/2\) & Escape in \(C^{(i-1)/n-1/2}\).\\
\(n+1\le i<1+3n/2\) & \(C^\gamma\), \(\gamma>(i-1)/n-1/2\) & Escape in the critical class, in particular in \(C^{1/2}\) for \(i=n+1\).\\
\(i=1+3n/2\) (even \(n\)) & Lipschitz (hence \(C^1\) suffices) & Bounded at Lipschitz. Escape in every \(C^\gamma\), \(0<\gamma<1\).\\
\(1+3n/2<i\le2n\) & \(C^{1,\alpha}\), \(\alpha>(i-1)/n-3/2\) & Escape in \(C^{1,(i-1)/n-3/2}\).\\
\bottomrule
\end{tabularx}
\end{table}

\subsection{Coefficients of bounded variation}
The following sufficient conditions allow jumps in the time coefficients through degree \(n\). All spaces here are periodic, so variation includes the jump across the end of a period if there is one.

\begin{prop}[Boundedness for coefficients of bounded variation]\label{p:bv}
Every solution of \eqref{eq:duff} is bounded under the simultaneous assumptions
\[
\begin{aligned}
&p_0,p_1\in L^1,\qquad p_i\in BV &&(2\le i\le n),\\
&p_{n+1}\in W^{1,1},\qquad
  p_i\in W^{1,1},\quad p_i'\in BV &&(n+2\le i\le2n).
\end{aligned}
\]
\end{prop}

\begin{proof}
We verify \(A(R)+B_0(R)\to0\) directly. The convolution operators \(S_R\) are uniformly bounded on \(L^\infty\), and the multiplier of \(1-S_R\) vanishes for \(|m|\le R/4\).

For \(2\le i\le n\), integration against the finite measure \(\mathrm d p_i\) gives \(|\widehat p_i(m)|\le C_i/|m|\) for \(m\ne0\). Hence \(\|p_i-S_Rp_i\|_2=O(R^{-1/2})\). Since \(p_i\) is bounded, its contributions to both \(A(R)\) and \(B_0(R)\) are \(O(R^{r_i-1})=o(1)\).

At \(i=n+1\) we have \(r_i=1\). Write \(p=p_{n+1}\). Since \(p'\in L^1\), the Riemann-Lebesgue lemma gives \(\widehat{p'}(m)=o(1)\), hence \(\widehat p(m)=o(|m|^{-1})\). Consequently
\[
 R^{1/2}\|p-S_Rp\|_2=o(1),\qquad
 R^{-1}\|(S_Rp)'\|_\infty\le \frac{C}{R}\sum_{|m|\le R/2}|\widehat{p'}(m)|=o(1).
\]

For \(n+2\le i\le2n\), applying the finite-measure estimate to \(p_i'\in BV\) gives \(|\widehat p_i(m)|\le C_i|m|^{-2}\). Thus \(\|p_i-S_Rp_i\|_2=O(R^{-3/2})\), while \(\|(S_Rp_i)'\|_\infty\le C\|p_i'\|_\infty\). Both weighted terms are \(O(R^{r_i-2})=o(1)\). Theorem~\ref{th:four} now applies, with \(p_0,p_1\in L^1\).
\end{proof}

\subsection{Generic boundedness and frequency valleys}\label{s:outlook}
In the uniform topology every neighborhood of a continuous coefficient vector contains vectors with arbitrarily high common scales, by Section~\ref{s:category}. The resulting dense \(G_\delta\) set consists of equations with bounded solutions. The continuous single-term examples of Theorem~\ref{th:escape} lie in its complement.

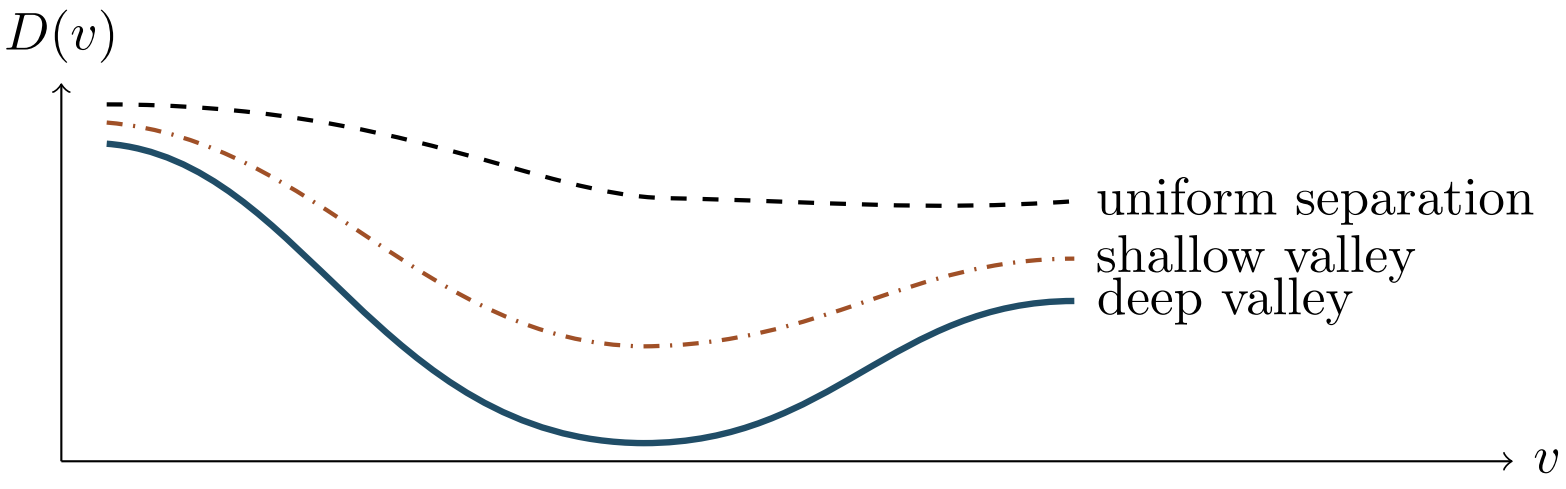
\begin{figure}[!ht]\centering
\begin{tikzpicture}[x=1cm,y=1cm,font=\small]
\draw[->] (0,0)--(9.6,0) node[right] {\(v\)};\draw[->] (0,0)--(0,2.5) node[above] {\(D(v)\)};
\draw[inkblue,very thick] (.3,2.1).. controls (1.6,2.0) and (2.1,.13)..(3.85,.12).. controls (5.1,.12) and (5.5,1.06)..(6.7,1.06) node[right,black] {deep valley};
\draw[ochre,dash dot,thick] (.3,2.24).. controls (1.7,2.12) and (2.4,.78)..(3.85,.76).. controls (5.05,.77) and (5.6,1.34)..(6.7,1.34) node[right,black] {shallow valley};
\draw[black,dashed,thick] (.3,2.36).. controls (2.25,2.36) and (3.15,1.76)..(4,1.74).. controls (5.05,1.72) and (5.7,1.65)..(6.7,1.72) node[right] {uniform separation};
\end{tikzpicture}
\caption{Three schematic profiles of \(D(v)\). The depth measures the largest radial change on a circle. To obtain a barrier we also control the derivatives of the return on an annulus. To continue escape we also control the outgoing angle.}\label{fig:valleys}
\end{figure}

On a free-frequency circle define \(D(v)=\max_{u\in\T}|v_1(v,u)-v|\), the largest absolute one-period frequency change. Figure~\ref{fig:valleys} sketches how it can vary with the input frequency. On a band where the return map satisfies the twist and smallness estimates of Section~\ref{s:map}, the intersection property gives an invariant curve by Ortega's theorem. Between integer times, trajectories starting inside this curve stay inside its image under the flow. In the escaping examples the frequency change takes opposite signs of sufficient size at different angles on every high band. The shear then produces a subarc that crosses into the next band.

The size of \(D(v)\) alone decides neither question. A radial estimate gives no control of the derivatives needed by the invariant-curve theorem. A positive radial increment gives no information about the angle at the next return. Appendix~\ref{app:amplitude} makes the distinction concrete for a single pulse shape: all sufficiently small amplitudes yield boundedness, and a suitably chosen large amplitude yields escape. The behavior at intermediate amplitudes remains open.

\appendix
\numberwithin{equation}{section}
\section{Oscillatory integrals for the two pulse families}\label{sec:app}
\subsection{A coefficient that oscillates near zero}\label{app:cusp}
Let \(b>0\), \(0<a<b+1\), and choose a real smooth cutoff \(\chi\) on \([0,1]\) equal to one near zero and zero near one. Put \(p(0)=0\), \(p(t)=\chi(t)t^a\cos(t^{-b})\) for \(t>0\), and extend periodically. Write
\[
 \delta=(b+1)^{-1},\qquad s=a\delta+(1+\delta)/2,
 \qquad J_t(\xi)=\int_0^t p(u)\e^{2\pi i\xi u}\dd u .
\]

\begin{lemma}[H\"older regularity and Fourier decay]\label{l:cusp-spectrum}
The coefficient has exact H\"older exponent \(a\delta\). If \(s<1\) and \(\xi\to+\infty\), then
\begin{align}
 \sup_{0\le t\le1}|J_t(\xi)|&\le C\xi^{-s},\label{eq:cusp-trunc}\\
 J_1(\xi)&=C_{a,b}\xi^{-s}
 \exp\{iD_b\xi^{1-\delta}+i\pi/4\}+o(\xi^{-s}),
 \qquad C_{a,b},D_b>0 .\label{eq:cusp-main}
\end{align} With one additional time factor its terminal integral satisfies \(\left|\int_0^1 u p(u)\e^{2\pi i\xi u}\dd u\right|\le C(\xi^{-s-\delta}+\xi^{-1})\) for \(s<1\), \(\xi\ge1\).
\end{lemma}

\begin{proof}
For a step \(h>0\) split at \(t\asymp h^\delta\). Below that scale use the amplitude; above it use \(|p'(t)|\lesssim t^{a-b-1}+1\). Both estimates are \(O(h^{a\delta})\), also across the periodic endpoint. Consecutive extrema of the cosine occur at points separated by a distance comparable to \(t^{b+1}\), and the values of the coefficient at those points differ by order \(t^a\). This proves sharpness.

For the exponential with phase \(2\pi\xi u+u^{-b}\), set \(u_*= (b/(2\pi\xi))^\delta\), \(u=u_*v\) and \(\lambda=u_*^{-b}\). The phase becomes \(\lambda(bv+v^{-b})\), with stationary point at \(v=1\) and second derivative \(\lambda b(b+1)\) there. On a fixed neighborhood of \(1\), the second derivative bound is uniform in the truncation endpoint. When the integration interval contains this neighborhood, rescaling by \(\sqrt\lambda\) in the quadratic coordinate gives the leading factor
\[
  \tfrac12 u_*^{a+1}
  \sqrt{\frac{2\pi}{\lambda b(b+1)}}\,
  \exp\{i\lambda(b+1)+i\pi/4\}.
\]
Its modulus is a positive multiple of \(\xi^{-s}\). Outside that neighborhood, split at constant multiples of \(u_*\). Integration by parts on the lower interval costs \(O(u_*^{a+1}/\lambda)\); on the upper interval the phase derivative is comparable to \(\xi\), giving \(O(\xi^{-1})\) using bounded variation of \(\chi(u)u^a\) and monotonicity of the reciprocal derivative. The phase with the opposite sign of \(u^{-b}\) is nonstationary and has the same upper bound. These bounds allow arbitrary truncation and are smaller than the full stationary contribution since \(s<1\).

Inserting one factor \(u\) in the amplitude gains \(u_*\asymp\xi^{-\delta}\) at the stationary point. The nonstationary integration by parts still contributes \(O(\xi^{-1})\).
\end{proof}

In particular, for any proposed gain \(1/2+\varepsilon\) choose \(a>0\) fixed and then \(b\) with \((a+1/2)/(b+1)<\min(\varepsilon,1/2)\). By \eqref{eq:cusp-main} even along a subsequence the full-period Fourier response of this coefficient cannot have the proposed decay.

For \(n=16,i=15\), the coefficient in Section~\ref{s:strategy} has \(a=1/32\), \(b=1/2\), \(a\delta=1/48\) and \(s=41/48\). At the critical exponent \(3/8\) we use the pulse \eqref{eq:pulse}.

Figure~\ref{fig:window-crossing} uses a rescaled version of this coefficient. Put \(\tau=1/512\), \(s=t/\tau\) and \(\rho(y)=\exp(-1/y)\) for \(y>0\), zero otherwise. On \(0<s<1\) take
\[
 p_{15}(t)=300\,\chi(s)s^{1/32}\cos\!\bigl(1/(4\sqrt{s})\bigr),\qquad
 \chi(s)=\frac{\rho(1-s)}{\rho(1-s)+\rho(s-1/2)} .
\]
Set \(p_{15}=0\) elsewhere on one period. Measure \(u\) from \(x=0,\ \dot x>0\). We computed the curves on the pulse by fourth-order Runge-Kutta after absorbing the pulse primitive into the velocity, then used exact free rotation for the remaining \(1-\tau\). Direct integration of the forced equation by DOP853 gives the same two angle spans to six decimal places. The two nested intervals on the initial circle are approximately \([0.24213874,0.24986138]\) and \([0.24329052,0.24331867]\).

\subsection{Geometric frequency blocks}\label{app:blocks}
For \(\phi\) and \(\chi\) in \eqref{eq:pulse} consider
\[
 I_{k,N}(t)=\int_0^t \chi(s/\tau)
 \exp\{2\pi i[k\Phi(v,s)-N\phi(s)]\}\dd s,\qquad 0\le t\le\tau .
\]
We describe positive \(k,N\); conjugation treats the other resonant sign. In the free case \(\Phi(v,s)=vs\). For the reference phase in Section~\ref{s:kick} the estimates use
\(\partial_s\Phi=v+o(v)\) and \(\partial_s^2\Phi=o(v)\) uniformly for fixed \(B,\tau\). All asymptotics below first send \(v\) to infinity with these parameters fixed.

\begin{lemma}[Truncated block estimates and the terminal stationary term]\label{l:block}
For \(N\asymp kv\), \(\sup_{t\le\tau}|I_{k,N}(t)|\le C\sqrt{\tau/N}\). If \(N\le kv/(2A)\) or \(N\ge2kv\), the bound is \(C/(kv+N)\). The same nonstationary bound holds for the sum phase at all scales. If \(kv/N\in[A^{1/4},A^{3/4}]\), let \(s_*\) denote the unique stationary point. Then
\[
 I_{k,N}(\tau)=
 \sqrt{\frac{\tau}{N(A-1)}}\,
 \exp\{2\pi i[k\Phi(v,s_*)-N\phi(s_*)]-i\pi/4\}
 +o\big(\sqrt{\tau/N}\big).
\]
\end{lemma}

\begin{proof}
When \(N\asymp kv\), the second derivative of the difference phase is
\[
   -N(A-1)/\tau+k\partial_s^2\Phi .
\]
It has fixed sign and magnitude comparable to \(N/\tau\). The second derivative test gives \(\sup_t |I_{k,N}(t)|\le C_A\sqrt{\tau/N}\); a smooth amplitude of bounded variation contributes its supremum plus variation. If \(kv/N\in[A^{1/4},A^{3/4}]\), the critical point \(s_*\) stays in the interior of the plateau, uniformly for large \(v\). With \(z=(s-s_*)\sqrt{N/\tau}\), Taylor's formula with integral remainder gives, after subtracting the stationary value of the phase \(k\Phi-N\phi\),
\[
 -\tfrac12(A-1)z^2+O\!\left(\frac{k\tau}{N}
                   \|\partial_s^2\Phi\|_\infty z^2\right).
\]
The error is \(o(1)\) on each fixed \(|z|\le L\), uniformly for \(kv/N\in[A^{1/4},A^{3/4}]\), since \(\|\partial_s^2\Phi\|_\infty=o(v)\). Outside that interval monotonicity of the first derivative and integration by parts give \(O(L^{-1}\sqrt{\tau/N})\). Taking \(L\to\infty\) recovers the displayed Fresnel factor. An amplitude converging uniformly to a constant, with vanishing variation of its difference from that constant, multiplies the leading term by that constant.

When \(N\le kv/(2A)\) or \(N\ge 2kv\), the first derivative is separated from zero by a multiple of \(kv+N\) and its total variation is \(O(kv+N)\). Integration by parts bounds each truncated integral by \(C/(kv+N)\). The sum phase \(k\Phi+N\phi\) satisfies this estimate at every scale. There are only boundedly many geometric blocks between the two nonstationary ranges. For a selected mode with \(kv/N_j\in[A^{1/4},A^{3/4}]\), the neighboring blocks are separated from resonance by a fixed fraction of \(kv\) on the support of \(\chi\), and the same first derivative estimate applies.
\end{proof}

\section{Critical coefficients smooth off a null set}\label{app:critical-smooth}
\begin{prop}[Boundedness at a noninteger critical exponent]\label{p:critical-smooth}
Let \(1+n/2<i\le2n\), \(\beta=(i-1)/n-1/2\ne1\), and \(p_i\in C^\beta(\T)\), with \(C^\beta=C^{1,\beta-1}\) for \(\beta>1\). If \(p_i\) is locally \(C^2\) on an open set of full measure, all solutions of the single-term equation are bounded. The same conclusion holds for the full polynomial when each remaining coefficient satisfies the corresponding hypothesis of Theorem~\ref{th:bound}.
\end{prop}

\begin{lemma}[Second differences and Fourier tails]\label{l:tail}
Let \(0<\beta<2\), \(p\in L^2(\T)\), and \(D_h^2p(t)=p(t+h)-2p(t)+p(t-h)\). If \(\|D_h^2p\|_2\le L|h|^\beta\), then \(R^\beta\|p-S_Rp\|_2\le C L\). If also \(\|D_h^2p\|_2=o(|h|^\beta)\), then \(R^\beta\|p-S_Rp\|_2\to0\).
\end{lemma}

\begin{proof}[Proof of Proposition~\ref{p:critical-smooth}]
Put \(p=p_i\). The global regularity gives \(|D_h^2p(t)|\le C|h|^\beta\); for \(\beta>1\) integrate the first difference of \(p'\). At each point of local \(C^2\) regularity, \(|h|^{-\beta}D_h^2p(t)=O_t(|h|^{2-\beta})\to0\). These points have full measure. The global bound gives an integrable majorant for the squared quotient, so
\[
 |h|^{-2\beta}\|D_h^2p\|_2^2
 =\int_\T \frac{|D_h^2p(t)|^2}{|h|^{2\beta}}\dd t\longrightarrow0 .
\] Lemma~\ref{l:tail} gives the required vanishing tail.

In \eqref{eq:A}, a low-degree term tends to zero because \(\|Q_{i,R}\|_\infty=O(1)\) and \((i-1)/n<1\) for \(i\le n\). For \(i\ge n+1\) and \(\beta<1\), subtract \(p(t)\) under convolution with the derivative kernel, whose integral is zero. This gives \(\|Q'_{i,R}\|_\infty\le C R^{1-\beta}\); its weighted contribution is \(O(R^{-1/2})\). For \(\beta>1\) convolve \(p'\) itself: the contribution is \(O(R^{\beta-3/2})\). Theorem~\ref{th:four} gives boundedness for the single-term equation. For the full polynomial first omit the terms of degrees \(2\le k<1+n/2\). The estimates above and Section~\ref{s:endp} give \(A(R)+B_0(R)\to0\) for the remaining vector. At each of these scales, Proposition~\ref{p:lp-positive} includes the omitted terms in the average before selecting a common annulus.
\end{proof}

The proof only needs \(D_h^2p_i(t)=o(|h|^\beta)\) for almost every \(t\), together with the global \(C^\beta\) bound. At a positive noninteger threshold, if a single-term equation with a coefficient in the critical H\"older class has an escaping solution, then the coefficient fails to be locally \(C^2\) on a set of positive measure.

\begin{proof}[Proof of Lemma~\ref{l:tail}]
Let \(K\) be the inverse Fourier transform of the even smooth cutoff \(\chi_0\) used in \eqref{eq:A} and \eqref{eq:B}, with the convention \(\exp(2\pi i t\xi)\), and let \(\lambda=R/2\). The kernel has integral one. Periodicity of \(p\) and evenness of \(K\) give the exact formula
\begin{equation}
 S_Rp-p=\tfrac12\int_{\R}K(y)D_{y/\lambda}^2p\,\dd y .
\end{equation}
Take the \(L^2\) norm and multiply by \(\lambda^\beta\). The integrand is bounded by \(L|K(y)|\,|y|^\beta\), which is integrable. Under the little-oh hypothesis it tends to zero for every fixed \(y\), so dominated convergence proves the second assertion.
\end{proof}

\section{Escaping points on enclosing Jordan curves}\label{app:curves}

\begin{prop}[An escaping point on an enclosing curve]\label{p:jordan}
For the escaping coefficients of Section~\ref{sec:neg}, every Jordan curve enclosing the origin whose maximum energy is sufficiently large contains an escaping initial point. The hypothesis imposes no lower bound on the minimum energy along the curve. The energy threshold may depend on the coefficient. For the critical pulse choose \(\tau\) sufficiently small after fixing the large amplitude \(B\).
\end{prop}

Write \(P\) for the time-one map in the original coordinates, \(K(w,u)\) for its outgoing frequency and \(u_1\) for its lifted angle. At high frequency we use the coordinate \(w\) of Section~\ref{s:iterate}; extend it increasingly to zero as a function of the free frequency. The disks \(\{w\le M\}\) are then energy disks at the period section. Lemma~\ref{p:cont} gives global existence in both time directions, and uniqueness makes \(P\) a homeomorphism of the plane fixing the origin; its inverse is obtained by reversing time. The spatial derivative of the Hamiltonian field is integrable in time on compact sets. The determinant of the variational flow therefore satisfies Liouville's formula almost everywhere. The spatial divergence vanishes, so \(P\) preserves physical area \(\dd x\,\dd\dot x\).

\begin{lemma}[Radial comparison at a common phase]\label{l:compare}
There is \(w_*\) such that, for every sufficiently large \(s\), one can choose an angle \(\alpha_s\) with
\begin{equation}\label{eq:curve-compare}
 K(x,\alpha_s)<s-6\qquad(w_*\le x\le s).
\end{equation}
\end{lemma}
\begin{lemma}[The maximum on the preceding curve]\label{l:outer}
There exists \(M_*\) with the following property. If a Jordan curve \(\Gamma\) encloses the origin and contains no escaping point, then
\[M=\max_{P\Gamma}w\ge M_*\quad\Longrightarrow\quad \max_\Gamma w>M+1.\]
\end{lemma}

\begin{proof}[Proof of Proposition~\ref{p:jordan}]
Suppose \(\Gamma\) contains no escaping point. Write \(M_j=\max_{P^j\Gamma}w\). Lemma~\ref{l:outer} gives \(M_j\ge M_*\Rightarrow M_{j-1}>M_j+1\). If \(M_j\ge M_*\), iterating this implication backwards gives \(M_0>M_j+j\), which is impossible for large \(j\). Thus \(M_j<M_*\) for all sufficiently large \(j\).

Write \(D=\{w\le M_*\}\) and \(L=\bigcap_{j\ge0}P^{-j}D\). Because \(P\) is a homeomorphism, it carries the bounded Jordan interior of each curve onto the bounded Jordan interior of its image. Once all subsequent image curves lie in \(D\), their interiors also lie in \(D\), so the interior of \(\Gamma\) is contained in \(P^{-J}L\) for some finite \(J\).

By definition \(L\subset P^{-J}L=\bigcap_{j\ge J}P^{-j}D\). Since \(L\subset D\) has finite area, area preservation gives \(\operatorname{area}(P^{-J}L)=\operatorname{area}(L)\), and hence \(\operatorname{area}(P^{-J}L\setminus L)=0\). If \(\max_\Gamma w>M_*\), continuity of \(w\) and the Jordan interior property provide a nonempty open subset of the interior of \(\Gamma\) outside \(D\). This subset would be contained in \(P^{-J}L\setminus L\), contradicting the zero-area conclusion. The asserted escaping point therefore lies on \(\Gamma\) itself.
\end{proof}

\begin{proof}[Proof of Lemma~\ref{l:compare}]
For the power singularity choose \(\alpha_s\) at a minimum of \(G_r\). The choice of \(B\) in Section~\ref{s:lp-escape} and \eqref{eq:lp-return} give \(K(x,\alpha_s)<x-30\) for all sufficiently large \(x\).

For the critical pulse, a unit change in \(w\) costs at most two in \(v\) since \(\mathcal F'=1+o(1)\). Proposition~\ref{p:kick} gives, uniformly for \(0\le h\le1\) and \(u\in\T\),
\[
 |K(w+h,u)-K(w,u)-h|\le C(B+B^2)\tau+o(1)\le\tfrac12.
\]
Here we fix \(B\), choose \(\tau\) sufficiently small, and then take \(w_*\) sufficiently large. Each whole unit step from \(x\) to \(s\) gains at least \(1/2\), and the last partial step loses at most \(1/2\). Hence \(K(x,u)\le K(s,u)+1/2\). Use the downward sign angle at \(s\), where \(K(s,\alpha_s)<s-30\).

For the coefficient of Section~\ref{s:cusp-return}, \(w=v\). The estimates there give, for \(0<e<\delta\) and uniformly in \(u\),
\[
 K(x,u)=x+\Delta(x,u)+o(x^e),\qquad
 |K(x,u)-x|\le Cx^e,\qquad \|\partial_x\Delta(x,\cdot)\|_\infty=o(1).
\]
Choose \(\alpha_s\) with \(\Delta(s,\alpha_s)\le-cs^e\). If \(w_*\le x\le s\) and \(K(x,\alpha_s)\ge s-6\), the displacement bound gives \(0\le s-x\le 6+Cs^e\). Since \(e<\delta<1\), this implies \(x\ge s/2\) for large \(s\), and
\[
 |\Delta(x,\alpha_s)-\Delta(s,\alpha_s)|
 \le (6+Cs^e)\sup_{s/2\le z\le s}\|\partial_z\Delta(z,\cdot)\|_\infty=o(s^e).
\]
Consequently \(K(x,\alpha_s)\le s-cs^e+o(s^e)<s-6\), a contradiction. When \(2e<\delta\), the radial remainder is even \(o(1)\), and the mean-value estimate for \(\Delta\) also gives the unit-step bound used above for the critical pulse.
\end{proof}
\begin{proof}[Proof of Lemma~\ref{l:outer}]
Suppose an enclosing curve \(\Gamma\) contains no escaping point. Its image \(\Gamma'=P\Gamma\) has the same property. We show that if \(M=\max_{\Gamma'}w\) is large then \(\max_\Gamma w>M+1\). The interval construction in the proof of Proposition~\ref{lem:cross-window} applies to any initial arc in \([M-4,M]\) whose lifted angle spans a turn. The sign bounds hold on this closed band at \(N=M-2\), and the selected image lies strictly inside the next band. Iteration therefore gives an escaping point on the arc. If \(\Gamma'\) lies in \([M-4,M]\), its angle winds around the origin, giving a contradiction. Otherwise follow \(\Gamma'\) from an outermost point to its first hit of \(M-4\). This arc stays in the same band, so its lifted angle has oscillation less than one. Along the inverse image of this arc the shear identity \(u=u_1-w_1+O(1/8)\) shows that the old endpoint angles differ in modulus by at least \(4-1-1/4>1\). Every preimage here is at high frequency once \(M\) is large, since the image of the compact disk \(w\le w_*\) is bounded.

Take \(s=M+2\) and choose \(\alpha_s\) from Lemma~\ref{l:compare}. The preimage arc contains a point \((x,\alpha_s)\) modulo one. Its outgoing frequency is at least \(M-4=s-6\). By \eqref{eq:curve-compare} this forces \(x>s=M+2\), as required.
\end{proof}

\section{Small and large amplitudes of the critical pulse}\label{app:amplitude}

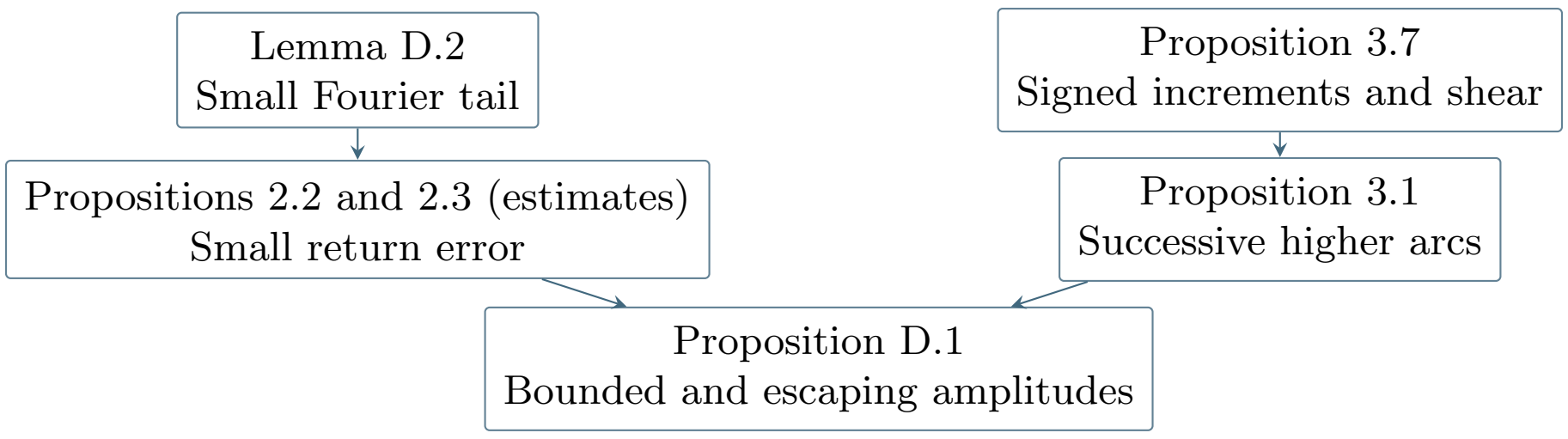
\begin{figure}[htbp]\centering
\begin{tikzpicture}[x=1cm,y=1cm]
\node[proofbox] (scale) at (-3.55,0) {Lemma~\ref{l:pulse-scales}\\Small Fourier tail};
\node[proofbox] (kick) at (3.55,0) {Proposition~\ref{p:kick}\\Signed increments and shear};
\node[proofbox] (inv) at (-3.55,-1.15) {Propositions~\ref{p:band} and~\ref{p:period} (estimates)\\Small return error};
\node[proofbox] (cross) at (3.55,-1.15) {Proposition~\ref{lem:cross-window}\\Successive higher arcs};
\node[proofbox] (main) at (0,-2.3) {Proposition~\ref{p:amplitude}\\Bounded and escaping amplitudes};
\draw[proofedge] (scale) -- (inv);
\draw[proofedge] (kick) -- (cross);
\draw[proofedge] (inv) -- (main);
\draw[proofedge] (cross) -- (main);
\end{tikzpicture}
\caption{Two uses of the critical pulse. A small return error yields enclosing invariant curves. A large signed increment with a small shear error yields nested escaping arcs. The pulse length in the second branch is chosen after the amplitude.}\label{fig:amplitudes}
\end{figure}

Figure~\ref{fig:amplitudes} shows where the size of the amplitude enters each argument.

\begin{prop}[Two amplitude regimes for one pulse shape]\label{p:amplitude}
For each pulse length \(0<\tau<1/8\) in \eqref{eq:pulse}, write \(p_B=Bp_*\) with this length fixed. There exists \(b_*(\tau)>0\) such that all solutions are globally bounded for \(|B|\le b_*(\tau)\). Given a sufficiently large \(B_L\), one can choose \(\tau\) so that this same family has an escaping solution at \(B=B_L\).
\end{prop}

\begin{lemma}[Fourier bounds at fixed pulse length]\label{l:pulse-scales}
For \(p_B=Bp_*\) and fixed \(\tau\), \(B_0(R)\le C_\tau |B|\) and \(A(R)=o(1)\) uniformly for \(|B|\le1\).
\end{lemma}

\begin{proof}[Proof of Proposition~\ref{p:amplitude}]
By Lemma~\ref{l:pulse-scales} and Proposition~\ref{p:band}, one can select a band with \(\mathcal N_M(1)+\|\mathcal N_M\|_2\le C_\tau|B|+o(1)\) and \(\|\mathcal N_M\|_\infty=o(R)\). The pulse has degree at least two, so \(\|\ell_R\|_2=o(1)\). In the proof of Proposition~\ref{p:period}, \eqref{eq:vbound} gives a uniform \(K_*\) for \(|B|\le1\) and \(\delta\le C_\tau(|B|+B^2)+o(1)\). Lemma~\ref{lem:odeflow} and the terminal estimate give \(\|f_R\|_{C^4}+\|g_R\|_{C^4}\le C_\tau\!\left(|B|+B^2\right)+o(1)\). Choose \(b_*(\tau)\) so that this is below the threshold of the invariant-curve theorem used in Section~\ref{s:map}. The resulting curves enclose every initial point.

For escape, first choose \(B_L\) with \(cB_L/2>32\), then choose \(\tau\) as in the proof of Theorem~\ref{th:escape}. This fixes one shape with boundedness for \(|B|\le b_*(\tau)\) and escape at \(B=B_L\). For a prescribed compact interval of large amplitudes, choose a common pulse length using the lower endpoint for the sign condition and the upper endpoint for the error bounds. The initial frequency may depend on \(B\).
\end{proof}

\Needspace{16\baselineskip}
\begin{proof}[Proof of Lemma~\ref{l:pulse-scales}]
Write \(P_N\) for the block at \(N=N_j\) in \(p_*\). For \(0<\beta\le1\), \(\|P_N\|_\infty\le C_\tau N^{-\beta}\) and \(\|P_N''\|_\infty\le C_\tau N^{2-\beta}\). Since the frequencies form a geometric progression,
\[
 \|D_h^2p_*\|_\infty\le C_\tau\left(
 |h|^2\sum_{N_j\le |h|^{-1}}N_j^{2-\beta}
 +\sum_{N_j>|h|^{-1}}N_j^{-\beta}\right)\le C_\tau|h|^\beta .
\]
For \(1<\beta<3/2\), Lemma~\ref{l:pulse} gives \(p_*'\in C^{\beta-1}\). Hence
\[
 D_h^2p_*(t)=h\int_0^1\bigl(p_*'(t+uh)-p_*'(t-uh)\bigr)\dd u,
 \qquad \|D_h^2p_*\|_\infty\le
 \frac{2^{\beta-1}}{\beta}[p_*']_{C^{\beta-1}}|h|^\beta .
\]
Multiplying by \(|B|\) and applying Lemma~\ref{l:tail} gives \(B_0(R)\le C_\tau |B|\) in both cases. The low-mode estimates in the proof of Proposition~\ref{p:critical-smooth} give \(A(R)=o(1)\) for \(\beta\ne1\). At \(\beta=1\), use \(p_*\in C^\gamma\), \(1/2<\gamma<1\), to bound \(R^{-1/2}\|(S_Rp_B)'\|_\infty\le C_\tau |B|R^{1/2-\gamma}\to0\).
\end{proof}

The radial gain is of order \(B\) and its error is bounded by \(CB^2\tau+o(1)\). Relative to the gain this bound grows like \(B\tau\), as does the angular error bound. At fixed \(\tau\) the estimates therefore leave open whether escape persists for every larger \(B\), and whether a single amplitude separates boundedness from escape.

\end{document}